\documentclass[11pt,a4paper]{article}
\usepackage{times,enumerate}
\usepackage[english]{babel}
\usepackage[T1]{fontenc}
\usepackage{a4wide,amsfonts,amsmath,amssymb,amsthm,mathtools,mathrsfs,esint}
\usepackage[hidelinks]{hyperref}
\usepackage{microtype}
\theoremstyle{plain}
\newtheorem{theorem}{Theorem}[section]
\newtheorem{lemma}[theorem]{Lemma}
\newtheorem{proposition}[theorem]{Proposition}
\newtheorem{corollary}[theorem]{Corollary}
\theoremstyle{definition}
\newtheorem{definition}[theorem]{Definition}
\newtheorem{remark}[theorem]{Remark}
\newtheorem{example}[theorem]{Example}

\newcommand{\R}{\mathbb R}
\newcommand{\Sph}{\mathbb S}
\newcommand{\X}{\mathfrak X}
\newcommand{\HH}{\mathbf H}
\newcommand{\Mass}{\mathbf M}
\newcommand{\tg}{\widetilde g}
\newcommand{\tM}{\widetilde M}
\newcommand{\Ric}{\operatorname{Ric}}
\newcommand{\tr}{\operatorname{trace}}
\newcommand{\dv}{\operatorname{div}}
\newcommand{\Fcal}{\mathcal F}
\newcommand{\vol}{\operatorname{Vol}}
\newcommand{\avg}{\fint}
\newcommand{\hxi}{\widehat\xi}
\newcommand{\hell}{\widehat\ell}
\newcommand{\doi}[1]{\url{https://doi.org/#1}}
\newcommand{\arxiv}[1]{\href{https://arxiv.org/abs/#1}{\texttt{arXiv:#1}}}
\newcommand{\II}{\mathrm{II}}                  
\newcommand{\Xb}{\overline{\mathfrak X}}       
\newcommand{\Xp}{\mathfrak X^{\perp}}          
\newcommand{\Id}{\operatorname{Id}}            
\newcommand{\fa}{\mathfrak a}                  
\newcommand{\Lf}{\mathcal L_{\sigma_0}}        
\allowdisplaybreaks[2]
\title{Rigidity and bifurcation of spacelike submanifolds with parallel mean curvature in radial lightlike hypersurfaces of generalized Schwarzschild spacetimes}
\author{Rodrigo Mor\'on Sanz\\[2pt]
{\small Universidad de Le\'on, Spain}\\
{\small E-mail: \href{mailto:rmors@unileon.es}{\texttt{rmors@unileon.es}}}\\
{\small ORCID: \href{https://orcid.org/0000-0001-7651-5965}{0000-0001-7651-5965}}}
\date{}
\begin{document}
\maketitle
\begin{abstract}
We study compact spacelike submanifolds of codimension two in a radial lightlike hypersurface of a generalized Schwarzschild spacetime $B\times_rF$.
These spacetimes include the Lorentz--Minkowski, Schwarzschild and Reissner--Nordstr\"om ones, and the hypersurfaces generalize the light cone.
Such a submanifold has parallel mean curvature vector field (PMC) if and only if this field has constant squared length, whatever its causal character.
Under a lower bound for the Ricci curvature of $F$ and an inequality on the function defining the metric of $B$, PMC submanifolds are totally umbilical, and slices $\{p\}\times F$ with $p\in B$ when the inequality is strict.
This extends a result of Palomo and Romero for the light cone.
PMC submanifolds are the critical points of a functional for the variations inside the hypersurface which preserve the area, and we determine the stable slices.
When $F$ is the unit round sphere, Reissner--Nordstr\"om spacetimes of positive mass and nonzero charge, with or without cosmological constant, contain PMC submanifolds which are not totally umbilical, arbitrarily close to certain slices.
Near the largest of these slices, we describe all the PMC submanifolds, and those which are not slices are unstable.
Marginally trapped submanifolds which are not totally umbilical are also obtained.
\end{abstract}


\section{Introduction}\label{sec:intro}

Spacelike submanifolds of codimension two in the light cone of the Lorentz--Minkowski spacetime are studied in \cite{PR}, \cite{PPR} and \cite{ACR}.
Palomo and Romero proved that the compact ones with parallel mean curvature vector field (PMC) are totally umbilical round spheres, \cite[Theorem~6.3]{PRPMC}.
The generalized Schwarzschild spacetimes of \cite{MP} are foliated by lightlike hypersurfaces which generalize this cone.

Let $I\subset(0,\infty)$ be an open interval, $\Fcal\in C^{\infty}(I)$ a function with no assumption on its sign and $(F,g_F)$ a connected Riemannian manifold of dimension $m\geq2$.
On $B:=\R\times I$ with coordinates $(\sigma,r)$ and on $\tM:=B\times F$, we consider the Lorentzian metrics
\[
g_B:=-\Fcal(r)\,d\sigma^2-2\,d\sigma\,dr\qquad\text{and}\qquad\tg:=g_B+r^2\,g_F,
\]
that is, $\tM=B\times_rF$ is a warped product whose warping function is the coordinate $r$.
On the open subset where $\Fcal>0$, it is the generalized Schwarzschild spacetime of \cite[Definition~1.1]{MP} for the function $f:=\sqrt{\Fcal}$, written in coordinates which are also defined where $\Fcal\leq0$, Remark~\ref{rem:MP-coordinates}.
The hypersurfaces $\Lf:=\{\sigma=\sigma_0\}$ with $\sigma_0\in\R$ are lightlike, as in \cite[Section~2]{MP}, and we call them \emph{radial lightlike hypersurfaces}, Definition~\ref{def:leaves}.
Our main examples are given by $I=(0,\infty)$, the unit round sphere $F=\Sph^m$ and $\Fcal(r):=1-2\,\Mass\,r^{1-m}+q^2\,r^{2-2m}-\frac{2\Lambda}{m(m+1)}\,r^2$, where $\Mass,q,\Lambda\in\R$ are called mass, charge and cosmological constant in General Relativity, Equation~\eqref{eq:RN}.
For $\Mass=q=\Lambda=0$, every $\Lf$ is a light cone of the Lorentz--Minkowski spacetime without its vertex, and the cases $q=\Lambda=0$ and $\Lambda=0$ are the Schwarzschild and the Reissner--Nordstr\"om spacetimes, respectively, Example~\ref{ex:models}.
The results on PMC submanifolds in \cite[Theorems~7.2 and~7.3]{MP} do not apply when the warping function is the coordinate $r$, see \cite[Remark~7.4]{MP}.
This paper is devoted to this case.

A \emph{cut} of $\Lf$ is a spacelike immersion $\Psi\colon M\to\Lf\subset\tM$ of a compact connected manifold $M$ of dimension $m$, Definition~\ref{def:cut}.
We write $v:=r\circ\Psi\colon M\to I$ and $h$ for the Riemannian metric induced on $M$ by $g_F$ through the projection onto $F$.
Then the metric induced by $\tg$ on $M$ is $v^2h$, and the cut is called a \emph{slice of radius} $r_0\in I$ when $v=r_0$.
When $F$ is simply connected, every cut is identified with the graph $\{(\sigma_0,v(x),x):x\in F\}$ of a smooth function $v\colon F\to I$, Remark~\ref{rem:identification}.
After the preliminaries of Section~\ref{sec:prelim}, we show in Section~\ref{sec:pmc} that a cut is PMC if and only if the function $\|\HH\|^2:=\tg(\HH,\HH)$ is constant, where $\HH$ is its mean curvature vector field, Corollary~\ref{cor:PMC-Q}.
Note that $\|\HH\|^2$ has no prescribed sign, and therefore $\HH$ may be spacelike, timelike or lightlike.
The PMC condition is a second-order partial differential equation for the function $w:=1/v$, Corollary~\ref{cor:PDE}, which leads to a problem of prescribed scalar curvature in the conformal class of $h$, Proposition~\ref{prop:scalar}.

Our results are stated in terms of the function $\fa\in C^{\infty}(I)$ given by $\fa(r):=\Fcal(r)-\frac r2\,\Fcal'(r)$, Equation~\eqref{eq:a}.
In Section~\ref{sec:rigidity} we obtain an integral formula for cuts, Proposition~\ref{prop:integral}, which gives the following rigidity result, where $\Ric^{g_F}$ is the Ricci tensor of $g_F$.
\begin{quote}
Let $\Psi\colon M\to\Lf$ be a PMC cut in $\tM=B\times_rF$.
Assume that $\Ric^{g_F}\geq(m-1)\,k\,g_F$ for some $k\in\R$ and that $\fa(v)\leq k$ on $M$.
Then $\Psi$ is totally umbilical.
Moreover, $\Psi$ is a slice whenever $\fa(v)<k$ at some point of $M$, or $k\leq0$, or $(F,g_F)$ does not have constant sectional curvature $k$, Theorem~\ref{thm:rigidity}.
\end{quote}
For $F=\Sph^m$ and $\Mass=q=0$ in Equation~\eqref{eq:RN}, we recover \cite[Theorem~6.3 and Corollary~6.6]{PRPMC}, Corollary~\ref{cor:rigidity-cases}(c) and Remark~\ref{rem:space-forms}.
For $\Mass>0$ and $q=0$, every PMC cut is a slice, Corollary~\ref{cor:rigidity-cases}(a).
Every PMC cut with $\fa\leq0$ on $v(M)$ is a slice, with no assumption on $g_F$, Proposition~\ref{prop:rigidity-max}.
Remark~\ref{rem:CW} compares Theorem~\ref{thm:rigidity} with a result of Chen and Wang for $F=\Sph^m$ and $\Fcal>0$, \cite[Theorem~1.5]{CW}.

In Section~\ref{sec:stability} we consider a functional $\mathcal E$ on the cuts of $\Lf$, Equation~\eqref{eq:energy}.
The PMC cuts are its critical points for the variations inside $\Lf$ which preserve the area, Proposition~\ref{prop:energy}.
In a similar way, hypersurfaces with constant mean curvature are critical points of the area for volume-preserving variations.
A PMC cut is called \emph{stable} when the second variation of $\mathcal E$ is nonnegative for these variations, Definition~\ref{def:stable}.
Remark~\ref{rem:stability-literature} gives references on the surfaces with $\|\HH\|^2$ constant and on their stability.
A slice of radius $r_0$ is stable if and only if $m\,\fa(r_0)\leq\lambda_1$, where $\lambda_1$ is the first positive eigenvalue of $-\Delta_h$ and $\Delta_h$ is the Laplacian of $(M,h)$.
For $F=\Sph^m$ this reads $\fa(r_0)\leq1$, Proposition~\ref{prop:slices}.

In Section~\ref{sec:bifurcation}, the fiber $F$ is compact and we consider the graphs of the smooth functions $v\colon F\to I$, which are cuts with $h=g_F$.
Two graphs are close when the corresponding functions $w=1/v$ are close in the H\"older norm $\|\cdot\|_{2,\vartheta}$, where $0<\vartheta<1$ is fixed.
This norm bounds a function and its first and second derivatives, Lemma~\ref{lem:holder-basic}(a).
If $m\,\fa(r_0)$ is not a positive eigenvalue of $-\Delta_h$, then every PMC graph close enough to the slice of radius $r_0$ is a slice, Proposition~\ref{prop:local-rigidity}.
Now let $\Gamma$ be a group of isometries of $(F,g_F)$ and assume that $m\,\fa(r_0)$ is a positive eigenvalue of $-\Delta_h$ whose eigenfunctions invariant under $\Gamma$ are the multiples of one of them, and that $\fa'(r_0)\neq0$.
Then Theorem~\ref{thm:bifurcation} provides a one-parameter family of PMC graphs of functions invariant under $\Gamma$, which contains the slice of radius $r_0$ and no other slice, and every such graph close enough to this slice is a slice or belongs to this family.

Section~\ref{sec:family} focuses on $F=\Sph^m$ and $\Fcal$ given by Equation~\eqref{eq:RN} with $\Mass>0$ and $q\neq0$, in which case $\fa$ does not depend on $\Lambda$, Example~\ref{ex:a-RN}.
For every integer $j\geq1$, there is a unique $r_j>0$ with $m\,\fa(r_j)=j(j+m-1)$, the $j$-th distinct positive eigenvalue of $-\Delta_h$ on $\Sph^m$, and $(r_j)_{j\geq1}$ decreases strictly to $0$, Lemma~\ref{lem:radii}.
\begin{quote}
Under these assumptions, there are PMC cuts other than slices arbitrarily close to a slice of $\Lf$ if and only if its radius is $r_j$ for some $j\geq1$.
For every $j\geq1$, there is a one-parameter family of PMC cuts invariant under the isometries of $\Sph^m$ fixing a point, which contains the slice of radius $r_j$ and no other slice and does not depend on $\Lambda$.
No PMC cut of $\Lf$ which is not a slice is totally umbilical or has constant scalar curvature, Theorem~\ref{thm:existence}.
\end{quote}
On the other hand, every PMC cut with $v\geq r_1$ is a slice, Corollary~\ref{cor:rigidity-cases}(b).
This inequality cannot be weakened to $v\geq r_1-\varepsilon$ for any $\varepsilon>0$, Remark~\ref{rem:sharp}.

The above family is called the \emph{family of PMC cuts through the slice of radius} $r_j$, Definition~\ref{def:family}, and Section~\ref{sec:first-family} is devoted to the case $j=1$.
We compute these cuts, the squared lengths of their mean curvature vector fields and their areas up to second order in the parameter, Theorem~\ref{thm:expansion}.
The following result assumes no symmetry.
\begin{quote}
Under the hypotheses of Theorem~\ref{thm:existence}, every PMC cut of $\Lf$ close enough to the slice of radius $r_1$ is either a slice or the image of a cut of the family through this slice by an isometry of $\tM$ which preserves $\Lf$.
If it is not a slice, then it is unstable, Theorems~\ref{thm:instability} and~\ref{thm:classification}.
\end{quote}
The cuts of the family through the slice of radius $r_j$, $j\geq2$, close enough to this slice and different from it are also unstable, Remark~\ref{rem:higher}.
For $\Lambda=0$ and $q^2=\frac{m^2-1}{m^2}\,\Mass^2$, the cuts of the family through the slice of radius $r_1$ close enough to this slice and different from it have $\HH$ spacelike if $m\in\{2,3\}$ and timelike if $m\geq4$, Corollary~\ref{cor:critical}.

In Section~\ref{sec:MT} we study the \emph{marginally trapped} cuts, that is, the cuts with $\HH$ lightlike at every point, Definition~\ref{def:trapped}.
A cut is PMC with $\|\HH\|^2=C\in\R$ if and only if it is marginally trapped for the metric obtained by replacing $\Fcal(r)$ with $\Fcal(r)-C\,r^2$, which amounts to replacing $\Lambda$ with $\Lambda+\frac{m(m+1)}{2}\,C$ when $\Fcal$ is given by Equation~\eqref{eq:RN}, Lemma~\ref{lem:shift}.
Since the above families do not depend on $\Lambda$, each of their cuts is marginally trapped for exactly one value of $\Lambda$, and it is not totally umbilical unless it is the slice, Proposition~\ref{prop:MT-existence}.
As a consequence of Theorem~\ref{thm:MT}, we obtain the following result.
\begin{quote}
Under the hypotheses of Theorem~\ref{thm:existence}, assume $q^2=\frac{m^2-1}{m^2}\,\Mass^2$.
Then there are a neighborhood of the slice of radius $r_1$ and $\delta>0$ with the following properties.
For $\Lambda=0$, this slice is the only marginally trapped cut of $\Lf$ in this neighborhood.
For $0<|\Lambda|<\delta$, there are marginally trapped cuts of $\Lf$ in this neighborhood which are not totally umbilical if and only if $\Lambda>0$ when $m\in\{2,3\}$, and $\Lambda<0$ when $m\geq4$, Corollary~\ref{cor:MT-critical}.
\end{quote}
For $\Lambda=0$, such cuts also exist for values of $q^2$ arbitrarily close to the above one, Proposition~\ref{prop:MT-charge}.

The above families are obtained from the theorem of Crandall and Rabinowitz on bifurcation from simple eigenvalues \cite[Theorem~1.7]{CR}, Theorem~\ref{thm:CR}.
Since these techniques are not standard in submanifold theory, Appendix~\ref{app:analytic} collects, with precise references, the definitions and results on H\"older spaces, the Laplacian of a compact Riemannian manifold, the implicit function theorem and bifurcation theory used in this paper.
\section{Preliminaries}\label{sec:prelim}

In this section we fix the notation and recall the generalized Schwarzschild spacetimes of \cite{MP}.

Let $(\tM,\tg)$ be an $(m+2)$-dimensional Lorentzian manifold with $m\geq2$.
A smooth immersion $\Psi\colon M\to\tM$ of a connected $m$-dimensional manifold $M$, thus of codimension two, is said to be \emph{spacelike} when the induced metric $g:=\Psi^{*}\tg$ is Riemannian.
As in \cite{MP}, the differential of a smooth map is denoted by the letter $T$, and we ignore $T\Psi$ in the notation, so that $T_xM$ is a subspace of $T_{\Psi(x)}\tM$ for every $x\in M$.
We write $\Xb(M)$ for the $C^{\infty}(M)$-module of vector fields along $\Psi$, which contains $\X(M)$ and the restriction $E\circ\Psi$ of every $E\in\X(\tM)$, also denoted by $E$.
For $V\in\Xb(M)$ we have the orthogonal decomposition $V=V^{\top}+V^{\perp}$ into its tangent part $V^{\top}\in\X(M)$ and its normal part $V^{\perp}$, and we write $\Xp(M):=\{V\in\Xb(M):V^{\top}=0\}$ for the module of normal vector fields along $\Psi$.

Let $\nabla$ and $\widetilde\nabla$ be the Levi-Civita connections of $(M,g)$ and $(\tM,\tg)$, and let $\nabla^{\perp}$ be the normal connection of $\Psi$.
The Gauss and Weingarten formulas are $\widetilde\nabla_XY=\nabla_XY+\II(X,Y)$ and $\widetilde\nabla_XZ=-A_ZX+\nabla^{\perp}_XZ$ for every $X,Y\in\X(M)$ and $Z\in\Xp(M)$.
Here $\II$ denotes the second fundamental form and $A_Z$ the shape operator (or Weingarten endomorphism) associated to $Z$, and they are related by $g(A_ZX,Y)=\tg(\II(X,Y),Z)$.
The mean curvature vector field of $\Psi$ is $\HH:=\frac1m\,\tr_g\II\in\Xp(M)$, and then $\tr(A_Z)=m\,\tg(\HH,Z)$ for every $Z\in\Xp(M)$.
Since the normal spaces of $\Psi$ are Lorentzian planes, the \emph{squared length} $\|\HH\|^2:=\tg(\HH,\HH)\in C^{\infty}(M)$ of $\HH$ has no prescribed sign.

\begin{definition}\label{def:umbilical-pmc}
A spacelike immersion $\Psi\colon M\to\tM$ is said to be \emph{totally umbilical} when $\II(X,Y)=g(X,Y)\,\HH$ for every $X,Y\in\X(M)$ or, equivalently, when $A_Z=\tg(\HH,Z)\,\Id$ for every $Z\in\Xp(M)$.
We say that $\Psi$ has \emph{parallel mean curvature vector field} (PMC, for short) when $\nabla^{\perp}\HH=0$.
\end{definition}

\begin{definition}[see {\cite[Definition~6.14]{MP}}]\label{def:trapped}
A spacelike immersion $\Psi\colon M\to\tM$ is said to be \emph{trapped} (resp.\ \emph{marginally trapped}) when $\HH$ is timelike (resp.\ lightlike) at every point of $M$.
\end{definition}

Throughout this paper, compact means compact without boundary, and the Laplacian of a function on a Riemannian manifold is the trace of its Hessian.
The gradient, the Hessian and the Laplacian of $u\in C^{\infty}(M)$ with respect to the induced metric $g$ are denoted by $\nabla u$, $\nabla^2u$ and $\Delta u$, respectively, the norm of $g$ by $\|\cdot\|$ and its Riemannian measure by $d\mu_g$.
Let $(N,h)$ be a compact Riemannian manifold with Riemannian measure $d\mu_h$ and volume $\vol_h(N)$.
The mean value of $u\in C^{0}(N)$ is denoted by
\begin{equation}\label{eq:mean-value}
\avg_N u\,d\mu_h:=\frac{1}{\vol_h(N)}\int_N u\,d\mu_h.
\end{equation}

Now we introduce the spacetimes of this paper.
Let $(F,g_F)$ be a connected Riemannian manifold of dimension $m\geq2$, let $I\subset(0,\infty)$ be an open interval and let $\Fcal\in C^{\infty}(I)$, with no assumption on its sign.
On $B:=\R\times I$ with natural coordinates $(\sigma,r)$ we consider the metric
\begin{equation}\label{eq:gB}
g_B:=-\Fcal(r)\,d\sigma^2-2\,d\sigma\,dr.
\end{equation}
Its matrix in these coordinates has determinant $-1$, and then $g_B$ is Lorentzian for any sign of $\Fcal$.

\begin{definition}\label{def:GS}
Let $\Omega\in C^{\infty}(B)$ be positive.
The warped product $\tM:=B\times_\Omega F$, that is, the manifold $B\times F$ endowed with the Lorentzian metric $\tg:=\pi_B^{*}g_B+(\Omega\circ\pi_B)^2\,\pi_F^{*}g_F$, where $\pi_B$ and $\pi_F$ are the projections, is called a \emph{generalized Schwarzschild spacetime} with \emph{warping function} $\Omega$.
\end{definition}

From now on, $(\tM,\tg)$ always denotes a generalized Schwarzschild spacetime, and we write $\{\Fcal>0\}$ and $\{\Fcal\leq0\}$ for the subsets of $\tM$ where $\Fcal(r)>0$ and $\Fcal(r)\leq0$, respectively.

\begin{remark}\label{rem:MP-coordinates}
Definition~\ref{def:GS} extends \cite[Definition~1.1]{MP} in the following sense.
On an open interval $I'\subset I$ where $\Fcal>0$, we put $f:=\sqrt{\Fcal}$ and $t:=\sigma+\beta(r)$, where $\beta$ is a primitive of $1/\Fcal$ on $I'$.
In the coordinates $(t,r)$ of $\R\times I'$, Equation~\eqref{eq:gB} reads $g_B=-f^2dt^2+f^{-2}dr^2$, and we recover the spacetimes of \cite{MP} whose base is $\R\times I'$, where the warping function is denoted by $\lambda$.
The coordinates $(\sigma,r)$ have the advantage that $\tg$ and the hypersurfaces $\sigma=\mathrm{constant}$ are also defined where $\Fcal\leq0$.
\end{remark}

We consider the vector fields on $B$ given by
\[
\xi:=\partial_r\qquad\text{and}\qquad\eta:=\partial_\sigma-\frac{\Fcal}{2}\,\partial_r.
\]
They are lightlike and satisfy $g_B(\xi,\eta)=-1$.
As usual, a vector field on $B$ and its lift to $\tM$ are denoted by the same letter.
On $\{\Fcal>0\}$ and in the coordinates $(t,r)$ of Remark~\ref{rem:MP-coordinates}, we have $\xi=f^{-2}\partial_t+\partial_r$ and $\eta=\frac12(\partial_t-f^2\partial_r)$, which are the vector fields in \cite[Equation~(7)]{MP}.

\begin{lemma}\label{lem:connection-B}
Let $\nabla^B$ be the Levi-Civita connection of $g_B$ and consider the $1$-form $\alpha:=\frac12\,\Fcal'(r)\,d\sigma$.
For every $U\in\X(B)$ we have $\nabla^B_U\xi=\alpha(U)\,\xi$ and $\nabla^B_U\eta=-\alpha(U)\,\eta$.
In particular, $\nabla^B_\xi\xi=\nabla^B_\xi\eta=0$.
\end{lemma}
\begin{proof}
From Equation~\eqref{eq:gB}, the Koszul formula gives $\nabla^B_{\partial_r}\partial_r=0$ and $\nabla^B_{\partial_\sigma}\partial_r=\frac12\Fcal'\,\partial_r$, which is the first formula.
The second one, which is stated in \cite[Remark~2.3]{MP}, follows from the first one.
Since $\eta$ is lightlike and $g_B(\xi,\eta)=-1$, we have $g_B(\nabla^B_U\eta,\eta)=0$ and $g_B(\nabla^B_U\eta,\xi)=-g_B(\eta,\nabla^B_U\xi)=\alpha(U)$.
Since $\{\xi,\eta\}$ is a global frame on $B$, we get $\nabla^B_U\eta=-\alpha(U)\,\eta$.
The last assertion follows from $\alpha(\xi)=0$.
\end{proof}

From Equation~\eqref{eq:gB}, we have $\tg(E,\xi)=-d\sigma(E)$ for every $E\in\X(\tM)$.

\begin{definition}\label{def:leaves}
The distribution on $\tM$ orthogonal to $\xi$ is $D_\xi:=\{u\in T\tM:\tg(u,\xi)=0\}=\ker d\sigma$, which is integrable, and its \emph{leaves} are the hypersurfaces $\mathcal L_{\sigma_0}:=\{\sigma=\sigma_0\}=\{\sigma_0\}\times I\times F$ with $\sigma_0\in\R$.
When $\Omega=r$, that is, $\Omega(\sigma,r)=r$ on $B$, the leaves of $D_\xi$ are called \emph{radial lightlike hypersurfaces}.
\end{definition}

Since $\xi$ is lightlike, we have $\xi\in D_\xi$.
Hence every leaf $\Lf$ is a lightlike hypersurface of $\tM$, that is, $\tg$ is degenerate on $T\Lf=D_\xi$, and its radical is spanned by $\xi$, as in \cite[Section~2]{MP}.
Moreover, Lemma~\ref{lem:connection-B} and the formulas for the Levi-Civita connection of a warped product \cite[Proposition~7.35]{ONeill} give $\widetilde\nabla_\xi\xi=0$, and then $\Lf$ is ruled by the lightlike geodesics $r\mapsto(\sigma_0,r,x_0)$ of $\tM$ with $x_0\in F$.

\begin{remark}\label{rem:D-eta}
Let us explain why only $D_\xi$ is considered in this paper, whereas \cite{MP} also deals with the distribution $D_\eta$ orthogonal to $\eta$.
Assume that $\Omega$ does not depend on $\sigma$, as happens for $\Omega=r$.
On $\{\Fcal>0\}$ and in the coordinates $(t,r)$ of Remark~\ref{rem:MP-coordinates}, the isometry $(t,r,x)\mapsto(-t,r,x)$ maps $\xi$ to $-\frac{2}{\Fcal}\,\eta$, and then the leaves of $D_\xi$ onto the leaves of $D_\eta$.
Therefore, our results have a counterpart for the leaves of $D_\eta$ contained in $\{\Fcal>0\}$, and the remaining leaves of $D_\eta$ are not considered here.
\end{remark}

\begin{example}\label{ex:models}
In the following examples, which are used throughout this paper, we take $I=(0,\infty)$, $\Omega=r$ and the unit round sphere $\Sph^m$ as the fiber $(F,g_F)$.

\textup{(a)} Let $\Fcal\equiv1$.
For $t:=\sigma+r$ we have $\tg=-dt^2+dr^2+r^2g_{\Sph^m}$.
Hence $(t,r,x)\mapsto(t,rx)$ is an isometry from $\tM$ onto the Lorentz--Minkowski spacetime $\mathbb L^{m+2}$ with a timelike line removed, and every leaf $\Lf$ is a light cone without its vertex, see \cite[Example~3.5]{MP}.

\textup{(b)} For $\Mass,q,\Lambda\in\R$, let
\begin{equation}\label{eq:RN}
\Fcal(r):=1-\frac{2\Mass}{r^{m-1}}+\frac{q^2}{r^{2m-2}}-\frac{2\Lambda\,r^2}{m(m+1)},\qquad r\in(0,\infty).
\end{equation}
The cases $q=\Lambda=0$ and $\Lambda=0$ are the Schwarzschild and the Reissner--Nordstr\"om spacetimes, respectively.
In the first case, $\tau:=-\sigma$ and $r$ are the ingoing Eddington--Finkelstein coordinates, in which $g_B=-\Fcal(r)\,d\tau^2+2\,d\tau\,dr$, see \cite[Section~5.5]{HawkingEllis}.
For $\Mass=q=0$, we obtain open subsets of the de Sitter spacetime when $\Lambda>0$ and of the universal covering of the anti-de Sitter spacetime when $\Lambda<0$.
In fact, endow $\R^{m+3}$ with a scalar product $\langle\cdot,\cdot\rangle$ of index $1$ if $\Lambda>0$ and of index $2$ if $\Lambda<0$, and let $z$ be a unit timelike geodesic of the quadric $\langle y,y\rangle=m(m+1)/(2\Lambda)$.
It lies in a plane $\Pi$ through the origin with $\langle\cdot,\cdot\rangle$ positive definite on $\Pi^{\perp}$, and we regard $\Sph^m$ as the unit sphere of $\Pi^{\perp}$.
Then $(\sigma,r,x)\mapsto z(\sigma)+r\,\bigl(z'(\sigma)+x\bigr)$ is an isometry from $\tM$ onto an open subset of this quadric if $\Lambda>0$, lifts to an isometry onto an open subset of its universal covering if $\Lambda<0$, and sends every leaf $\Lf$ into the light cone with vertex $z(\sigma_0)$.
Note that the image of $(\sigma,r,x)$ has the component $r\,x$ in $\Pi^{\perp}$, which gives $r$ and $x$, and the component $z(\sigma)+r\,z'(\sigma)$ in $\Pi$, which then gives $\sigma$ if $\Lambda>0$, and $\sigma$ up to an integer multiple of the period of $z$ if $\Lambda<0$.
In the latter case, the lifted map is injective, since this component winds once around the origin of $\Pi$ as $\sigma$ runs over a period.
In General Relativity, $\Mass$, $q$ and $\Lambda$ are called mass, charge and cosmological constant, and the lightlike hypersurfaces $r=r_0$ with $\Fcal(r_0)=0$ are called horizons.
\end{example}

\begin{remark}\label{rem:time-orientation}
In order to relate Definition~\ref{def:trapped} to the trapped submanifolds of General Relativity, we fix a time orientation on $\tM$.
Recall that a tangent vector of $\tM$ is called \emph{causal} when it is timelike or lightlike, and that the causal vectors at each point form two opposite convex cones, called \emph{causal cones}.
Two causal vectors which are not proportional lie in the same causal cone if and only if their scalar product is negative.
A \emph{time orientation} is a continuous choice, at every point, of one of the two causal cones, whose vectors are called \emph{future pointing}, whereas those of the other one are called \emph{past pointing}.
Since $\xi$ and $\eta$ are lightlike and $\tg(\xi,\eta)<0$, they lie in the same causal cone, and we time-orient $\tM$ so that $-\xi$, and then $-\eta$, is future pointing.
Thus, $r$ decreases toward the future along the lightlike geodesics ruling the leaves of $D_\xi$.
On $\{\Fcal>0\}$, in the coordinates $(t,r)$ of Remark~\ref{rem:MP-coordinates} we have $\tg(\partial_t,-\xi)=1$, and then $-\partial_t$ is future pointing.
In particular, the leaf $\Lf$ in Example~\ref{ex:models}(a) is the past light cone of its vertex, whereas it is the future light cone considered in \cite{PRPMC} for the usual time orientation of $\mathbb L^{m+2}$, where $\partial_t$ is future pointing.
Moreover, the gradient $\widetilde\nabla r$ of $r$ satisfies $\tg(\widetilde\nabla r,\widetilde\nabla r)=\Fcal$ and $\tg(\widetilde\nabla r,-\xi)=-1$.
Hence $\widetilde\nabla r$ is causal and future pointing on $\{\Fcal\leq0\}$, and then $(r\circ\gamma)'=\tg(\widetilde\nabla r,\gamma')\leq0$ for every future pointing causal curve $\gamma$ in $\{\Fcal\leq0\}$.
This property is the usual convention in General Relativity for the Schwarzschild spacetime with $\Mass>0$, see \cite[Section~5.5]{HawkingEllis}, which justifies our choice.
The opposite choice, implicit in \cite[Remark~6.8]{MP}, only interchanges the words future and past.
\end{remark}

Now let $\Psi\colon M\to\tM$ be a spacelike immersion.
For $Z\in\Xp(M)$ and a local orthonormal frame $\{e_1,\dots,e_m\}$ of $(M,g)$, the Weingarten formula gives $\sum_{i=1}^m\tg(\widetilde\nabla_{e_i}Z,e_i)=-\tr(A_Z)=-m\,\tg(\HH,Z)$, which is the relative rate of change of $d\mu_g$ when $\Psi$ is deformed in the direction of $Z$.
This leads to the following notions of General Relativity, where future refers to the time orientation of Remark~\ref{rem:time-orientation}.

\begin{definition}[see {\cite[Section~8.2]{HawkingEllis}}]\label{def:future-trapped}
Let $\Psi\colon M\to\tM$ be a spacelike immersion.
For a future pointing lightlike vector $z$ normal to $\Psi$ at a point of $M$, the number $-m\,\tg(\HH,z)$ is called the \emph{expansion} of $\Psi$ along $z$.
The immersion $\Psi$ is said to be \emph{future trapped} (resp.\ \emph{past trapped}) when all its expansions are negative (resp.\ positive).
\end{definition}

At each point of $M$, the future pointing lightlike normal vectors are the positive multiples of two of them, $k_1$ and $k_2$, which we take with $\tg(k_1,k_2)=-1$.
Writing $\HH=a\,k_1+b\,k_2$ at this point, the expansions along $k_1$ and $k_2$ are $m\,b$ and $m\,a$, and $\|\HH\|^2=-2ab$.
Therefore, $\Psi$ is future trapped if and only if $\HH$ is timelike and past pointing.
Since $M$ is connected, trapped in the sense of Definition~\ref{def:trapped} means future trapped or past trapped.
In \cite[Definition~6.14]{MP}, the adjectives future and past refer to $\HH$ itself, which is the opposite convention.

\begin{definition}\label{def:cut}
Let $\sigma_0\in\R$.
A spacelike immersion $\Psi\colon M\to\tM$ with $\Psi(M)\subset\Lf$ is called a \emph{spacelike immersion through} $\Lf$, and we write $\Psi\colon M\to\Lf$ and $v:=r\circ\pi_B\circ\Psi$.
A \emph{cut} of $\Lf$ is a spacelike immersion $\Psi\colon M\to\Lf$ with $M$ compact.
A cut is called a \emph{slice} when $v$ is constant, and a \emph{slice of radius} $r_0$ when $v=r_0$.
A \emph{PMC cut} is a cut with parallel mean curvature vector field.
\end{definition}

From now on, as in \cite{MP}, $\Psi\colon M\to\Lf$ is a spacelike immersion through a leaf of $D_\xi$.
We write $\Psi_B:=\pi_B\circ\Psi$ and $\Psi_F:=\pi_F\circ\Psi$, so that $\Psi_B=(\sigma_0,v)$ with $v>0$, and we consider the symmetric tensor field $h:=\Psi_F^{*}g_F$ on $M$.
For $X\in\X(M)$ we write $X^F:=T\Psi_F\cdot X$ for the component of $X$ in the factor $F$ of $\tM$.
The following result extends \cite[Lemma~5.1 and Remark~5.3]{MP}, where $\Fcal>0$.

\begin{lemma}\label{lem:leaf-basics}
Let $\Psi\colon M\to\Lf$ be a spacelike immersion.
The following assertions hold.

\textup{(a)} For every $X\in\X(M)$ we have $X=X(v)\,\xi+X^F$.

\textup{(b)} The map $\Psi_F\colon M\to F$ is an immersion, $h$ is a Riemannian metric on $M$ and $g=\Omega(\sigma_0,v)^2\,h$.

\textup{(c)} We have $\xi\in\Xp(M)$ and $\eta^{\top}=-\nabla v$.

\textup{(d)} The vector field $\ell^\xi:=\eta^{\perp}-\frac12\|\nabla v\|^2\,\xi\in\Xp(M)$ is lightlike and satisfies $\tg(\xi,\ell^\xi)=-1$.
In particular, $\{\xi,\ell^\xi\}$ is a global frame of the normal bundle of $\Psi$.
\end{lemma}
\begin{proof}
Since $\sigma\circ\Psi_B=\sigma_0$ and $r\circ\Psi_B=v$, we get $T\Psi_B\cdot X=X(v)\,\partial_r$, which is (a).
The vector field $\xi$ is lightlike and orthogonal to the fibers of $\tM$.
Hence (a) gives $g(X,Y)=\Omega(\sigma_0,v)^2\,g_F(X^F,Y^F)=\Omega(\sigma_0,v)^2\,h(X,Y)$ for every $X,Y\in\X(M)$.
In particular, if $X^F=0$ at a point of $M$, then $X=0$ at this point, which shows (b).
In a similar way, (a) gives $\tg(\xi,X)=0$ and $\tg(\eta,X)=X(v)\,\tg(\eta,\xi)=-X(v)=-g(\nabla v,X)$, which is (c).
Finally, from (c) we have $\tg(\eta^{\perp},\eta^{\perp})=\tg(\eta,\eta)-\|\nabla v\|^2=-\|\nabla v\|^2$ and $\tg(\eta^{\perp},\xi)=\tg(\eta,\xi)=-1$.
Therefore, $\tg(\ell^\xi,\ell^\xi)=0$ and $\tg(\xi,\ell^\xi)=-1$, and (d) follows since the normal bundle of $\Psi$ has rank two.
\end{proof}

We write $D$, $D^2$, $\Delta_h$, $\|\cdot\|_h$ and $d\mu_h$ for the gradient, the Hessian, the Laplacian, the norm and the Riemannian measure of the metric $h$ on $M$, and also $D$ for its Levi-Civita connection.
Assume now that $M$ is compact.
Since $\Psi_F\colon(M,h)\to(F,g_F)$ is a local isometry by Lemma~\ref{lem:leaf-basics}(b) and $F$ is connected, $F$ is compact and $\Psi_F$ is a covering map, as in \cite[Proposition~6.1]{MP}.
In particular, every slice of radius $r_0$ satisfies $\Psi(M)=\{\sigma_0\}\times\{r_0\}\times F$, like the slices in \cite{MP}.

\begin{remark}\label{rem:identification}
Assume that $M$ is compact and $F$ is simply connected, as for $F=\Sph^m$.
Then $\Psi_F$ is a diffeomorphism, and from now on we identify $M$ with $F$ by means of the isometry $\Psi_F\colon(M,h)\to(F,g_F)$, so that $h=g_F$, the function $v$ is defined on $F$ and $\Psi(M)$ is its graph $\{(\sigma_0,v(x),x):x\in F\}$.
In particular, for $F=\Sph^m$ the operator $\Delta_h$ is the Laplacian of the unit round sphere.
\end{remark}
\section{Parallel mean curvature vector field}\label{sec:pmc}

Throughout this section, $\Psi\colon M\to\Lf$ is a spacelike immersion through a leaf of $D_\xi$.
The following result provides a parallel lightlike frame of its normal bundle for an arbitrary warping function $\Omega$.

\begin{lemma}\label{lem:parallel-frame}
Let $\Psi\colon M\to\Lf$ be a spacelike immersion and put $\rho(r):=\Omega(\sigma_0,r)$ for $r\in I$.
For every $X\in\X(M)$ we have
\begin{equation}\label{eq:nabla-rho-xi}
\widetilde\nabla_X\bigl(\rho(v)\,\xi\bigr)=\rho'(v)\,X.
\end{equation}
Consequently, the normal vector fields $\rho(v)\,\xi$ and $\rho(v)^{-1}\ell^\xi$ are lightlike and parallel with respect to $\nabla^{\perp}$, and they satisfy $\tg\bigl(\rho(v)\,\xi,\rho(v)^{-1}\ell^\xi\bigr)=-1$, $A_{\rho(v)\xi}=-\rho'(v)\,\Id$ and $\tg\bigl(\HH,\rho(v)\,\xi\bigr)=-\rho'(v)$.
\end{lemma}
\begin{proof}
From Lemma~\ref{lem:connection-B} and the formulas for the Levi-Civita connection of a warped product \cite[Proposition~7.35]{ONeill}, we have $\widetilde\nabla_\xi\xi=0$ and $\widetilde\nabla_{X^F}\xi=\frac{\xi(\Omega)}{\Omega}\,X^F$.
Since $X=X(v)\,\xi+X^F$ by Lemma~\ref{lem:leaf-basics}(a) and $\xi(\Omega)=\rho'(v)$ along $\Psi$, we get $\rho(v)\,\widetilde\nabla_X\xi=\rho'(v)\bigl(X-X(v)\,\xi\bigr)$, and Equation~\eqref{eq:nabla-rho-xi} follows from $X(\rho(v))=\rho'(v)\,X(v)$.
Since $\rho(v)\,\xi\in\Xp(M)$ by Lemma~\ref{lem:leaf-basics}(c), the Weingarten formula and Equation~\eqref{eq:nabla-rho-xi} give $\nabla^{\perp}_X(\rho(v)\,\xi)=0$ and $A_{\rho(v)\xi}=-\rho'(v)\,\Id$, whose trace is $m\,\tg(\HH,\rho(v)\,\xi)=-m\,\rho'(v)$.
From Lemma~\ref{lem:leaf-basics}(d), the vector field $N:=\rho(v)^{-1}\ell^\xi$ satisfies $\tg(N,N)=0$ and $\tg(N,\rho(v)\,\xi)=-1$.
Differentiating these formulas in the direction of $X$, since $\rho(v)\,\xi$ is parallel, we get $\tg(\nabla^{\perp}_XN,N)=\tg(\nabla^{\perp}_XN,\rho(v)\,\xi)=0$, and then $\nabla^{\perp}_XN=0$.
\end{proof}

As a direct consequence of Lemma~\ref{lem:parallel-frame}, we have the following result.

\begin{corollary}\label{cor:affine}
Let $\Psi\colon M\to\Lf$ be a PMC spacelike immersion and put $\rho(r):=\Omega(\sigma_0,r)$ for $r\in I$.
Then the function $\rho'(v)$ is constant on $M$.
In particular, if $v$ is not constant, then $\rho''=0$ on the interval $v(M)$, that is, there are $c_0,c_1\in\R$ such that $\rho(r)=c_1r+c_0$ for every $r\in v(M)$.
\end{corollary}
\begin{proof}
From Lemma~\ref{lem:parallel-frame}, we have $\rho'(v)=-\tg(\HH,\rho(v)\,\xi)$, where both $\HH$ and $\rho(v)\,\xi$ are parallel.
Hence $X(\rho'(v))=0$ for every $X\in\X(M)$, and the function $\rho'(v)$ is constant since $M$ is connected.
If $v$ is not constant, then $v(M)$ is an interval which does not reduce to a point, where $\rho'$ is constant.
\end{proof}

\begin{remark}\label{rem:why-r}
Corollary~\ref{cor:affine} explains why $\Omega=r$ is assumed in the rest of this paper.
In fact, a PMC spacelike immersion through $\Lf$ with $v$ not constant can exist only if the function $r\mapsto\Omega(\sigma_0,r)$ is affine on $v(M)$, and the simplest nonconstant warping function with this property is $\Omega=r$, as in Example~\ref{ex:models}.
In particular, the function $v$ is constant for every PMC spacelike immersion $\Psi$ through $\Lf$ with $\xi(\xi(\Omega))\neq0$ on $\Psi(M)$.
When $\Fcal>0$, this fact is contained in \cite[Lemma~7.1 and Theorem~7.2]{MP}, and the latter does not apply to $\Omega=r$, see \cite[Remark~7.4]{MP}.
\end{remark}

From now on, we assume $\Omega=r$, that is, $\tM=B\times_rF$.
Then Lemma~\ref{lem:leaf-basics}(b) reads $g=v^2h$.
The following result provides the mean curvature vector field of $\Psi$.

\begin{proposition}\label{prop:H}
Let $\Psi\colon M\to\Lf$ be a spacelike immersion in $\tM=B\times_rF$, and consider the lightlike normal vector fields $\hxi:=v\,\xi$ and $\hell:=v^{-1}\ell^\xi$, which are parallel and satisfy $\tg(\hxi,\hell)=-1$, Lemma~\ref{lem:parallel-frame}.
For every $X\in\X(M)$ we have $\widetilde\nabla_X\hxi=X$, $A_{\hxi}=-\Id$ and
\begin{align}
A_{\hell}X&=\frac{\Fcal(v)+\|\nabla v\|^2}{2v^2}\,X-\frac1v\,\nabla_X\nabla v,\label{eq:shape-ell}\\
\HH&=-\frac12\,\|\HH\|^2\,\hxi+\hell,\label{eq:H}\\
\|\HH\|^2&=\frac{\Fcal(v)+\|\nabla v\|^2}{v^2}-\frac{2\,\Delta v}{m\,v},\label{eq:Q-g}\\
\nabla^{\perp}_X\HH&=-\frac12\,X\bigl(\|\HH\|^2\bigr)\,\hxi.\label{eq:nablaH}
\end{align}
\end{proposition}
\begin{proof}
The first two formulas are Lemma~\ref{lem:parallel-frame} for $\rho(r)=r$, and they give $A_\xi=-v^{-1}\,\Id$.
From Lemma~\ref{lem:connection-B} and \cite[Proposition~7.35]{ONeill}, we have $\widetilde\nabla_\xi\eta=0$ and $\widetilde\nabla_{X^F}\eta=\frac{\eta(r)}{r}\,X^F$ with $\eta(r)=-\frac12\Fcal(r)$.
Then Lemma~\ref{lem:leaf-basics}(a) gives $\widetilde\nabla_X\eta=-\frac{\Fcal(v)}{2v}\bigl(X-X(v)\,\xi\bigr)$, whose tangent part is $-\frac{\Fcal(v)}{2v}\,X$, since $\xi\in\Xp(M)$.
On the other hand, we have $\eta=-\nabla v+\eta^{\perp}$ by Lemma~\ref{lem:leaf-basics}(c), and the Gauss and Weingarten formulas show that the tangent part of $\widetilde\nabla_X\eta$ is $-\nabla_X\nabla v-A_{\eta^{\perp}}X$.
Therefore, we get $A_{\eta^{\perp}}X=\frac{\Fcal(v)}{2v}\,X-\nabla_X\nabla v$, and Equation~\eqref{eq:shape-ell} follows from $A_{\hell}=v^{-1}\bigl(A_{\eta^{\perp}}-\frac12\|\nabla v\|^2A_\xi\bigr)$.
Now we write $\HH=a\,\hxi+b\,\hell$ with $a,b\in C^{\infty}(M)$.
From Lemma~\ref{lem:parallel-frame} we have $-b=\tg(\HH,\hxi)=-1$, and then $\|\HH\|^2=-2a$, which is Equation~\eqref{eq:H}.
Hence $\tr(A_{\hell})=m\,\tg(\HH,\hell)=\frac m2\,\|\HH\|^2$, and the trace of Equation~\eqref{eq:shape-ell} gives Equation~\eqref{eq:Q-g}.
Finally, Equation~\eqref{eq:H} gives Equation~\eqref{eq:nablaH}, since $\hxi$ and $\hell$ are parallel.
\end{proof}

Since $M$ is connected, Equations~\eqref{eq:H}, \eqref{eq:nablaH} and~\eqref{eq:Q-g} give the following result.

\begin{corollary}\label{cor:PMC-Q}
Let $\Psi\colon M\to\Lf$ be a spacelike immersion in $\tM=B\times_rF$.

\textup{(a)} The vector field $\HH$ vanishes nowhere, and $\Psi$ is trapped (resp.\ marginally trapped) if and only if $\|\HH\|^2<0$ (resp.\ $\|\HH\|^2=0$) on $M$.

\textup{(b)} The immersion $\Psi$ is PMC if and only if the function $\|\HH\|^2$ is constant.

\textup{(c)} If the function $v$ is constant, $v=r_0$, then $\|\HH\|^2=\Fcal(r_0)/r_0^2$.
\end{corollary}

Recall that $\xi$ is past pointing, Remark~\ref{rem:time-orientation}.
Hence so are the lightlike vector fields $\hxi$ and $\hell$, since $\tg(\hxi,\hell)<0$.
At the points where $\|\HH\|^2\leq0$, the coefficients in Equation~\eqref{eq:H} are nonnegative, and $\HH$ is past pointing.
Therefore, every trapped spacelike immersion through $\Lf$ is future trapped, Definition~\ref{def:future-trapped}.

\begin{remark}\label{rem:compare-MP}
The above results extend those in \cite{MP}, where $\Fcal>0$ is assumed.
On $\{\Fcal>0\}$, the formulas for $A_\xi$ and $A_{\eta^{\perp}}$ in the proof of Proposition~\ref{prop:H} agree with \cite[Lemma~5.4]{MP}, Equations~\eqref{eq:H} and~\eqref{eq:Q-g} give \cite[Corollaries~6.7 and~6.11]{MP} for $\Omega=r$, and Corollary~\ref{cor:PMC-Q}(b) is stated in \cite[Remark~7.4]{MP}.
\end{remark}

From now on, we write $Q:=\|\HH\|^2\in C^{\infty}(M)$.
Taking into account that $g=v^2h$, we have $\|\nabla v\|^2=v^{-2}\|Dv\|_h^2$ and $\Delta v=v^{-2}\bigl(\Delta_hv+(m-2)\,v^{-1}\|Dv\|_h^2\bigr)$, where $D$, $\Delta_h$ and $\|\cdot\|_h$ are the gradient, the Laplacian and the norm of $h$.
Hence Equation~\eqref{eq:Q-g} reads
\begin{equation}\label{eq:Q-v}
Q=\frac{\Fcal(v)}{v^2}-\frac{2}{m\,v^3}\,\Delta_hv+\frac{4-m}{m\,v^4}\,\|Dv\|_h^2.
\end{equation}
It is convenient to introduce the function $w:=1/v\in C^{\infty}(M)$, so that $g=w^{-2}h$.
Since $D(1/w)=-w^{-2}Dw$ and $\Delta_h(1/w)=-w^{-2}\Delta_hw+2\,w^{-3}\|Dw\|_h^2$, Equation~\eqref{eq:Q-v} becomes
\begin{equation}\label{eq:master}
Q=P(w)+\frac2m\,w\,\Delta_hw-\|Dw\|_h^2,
\end{equation}
where $P$ is the function of one real variable given by $P(\tau):=\tau^2\,\Fcal(1/\tau)$ for every $\tau>0$ with $1/\tau\in I$.
When $\Fcal$ is given by Equation~\eqref{eq:RN}, we have $P(\tau)=\tau^2-2\,\Mass\,\tau^{m+1}+q^2\tau^{2m}-\frac{2\Lambda}{m(m+1)}$.
In this paper, the hypotheses on $\Fcal$ are written in terms of $v$, whereas the computations are carried out in terms of $w$, since the coefficient of the gradient term in Equation~\eqref{eq:master} does not depend on $m$.
From Corollary~\ref{cor:PMC-Q}(b) and Equation~\eqref{eq:master}, we get the following result.

\begin{corollary}\label{cor:PDE}
Let $\Psi\colon M\to\Lf$ be a spacelike immersion in $\tM=B\times_rF$.
Then $\Psi$ is PMC if and only if there is $C\in\R$ such that $P(w)+\frac2m\,w\,\Delta_hw-\|Dw\|_h^2=C$ on $M$, and then $Q=C$.
\end{corollary}

At a point where $v$ attains its maximum (resp.\ minimum) we have $Dv=0$ and $\Delta_hv\leq0$ (resp.\ $\Delta_hv\geq0$).
Hence Equation~\eqref{eq:Q-v} gives the following result.

\begin{lemma}\label{lem:max-principle}
Let $\Psi\colon M\to\Lf$ be a cut in $\tM=B\times_rF$, and let $v$ attain its maximum $v_{\max}$ at $x_{\max}$ and its minimum $v_{\min}$ at $x_{\min}$.
Then $Q(x_{\max})\geq\Fcal(v_{\max})/v_{\max}^2$ and $Q(x_{\min})\leq\Fcal(v_{\min})/v_{\min}^2$.
In particular, if $\Psi$ is PMC with $Q=C$, then $\Fcal(v_{\max})/v_{\max}^2\leq C\leq\Fcal(v_{\min})/v_{\min}^2$.
\end{lemma}

\begin{remark}\label{rem:sign-Q}
In contrast with \cite{MP}, the constant value of $Q$ on a PMC cut has no prescribed sign in this paper.
In fact, if $\Fcal>0$ on $I$, as in \cite{MP}, then Lemma~\ref{lem:max-principle} shows that $\HH$ is spacelike at some point of every cut, and there are no trapped or marginally trapped cuts, in agreement with \cite[Remark~6.15]{MP}.
In this paper, $\Fcal$ may vanish or be negative, and $Q$ may be positive, zero or negative even for slices, Corollary~\ref{cor:PMC-Q}(c).
\end{remark}

Now we relate the function $Q$ to the scalar curvatures $S^g$ and $S^h$ of the conformal metrics $g$ and $h=v^{-2}g$ on $M$.
Let us recall from \cite[Equation~(23)]{MP} that $S^h=v^2S^g+2(m-1)\,v\,\Delta v-m(m-1)\,\|\nabla v\|^2$, see also \cite[Theorem~1.159]{Besse}, where the Laplacian has the opposite sign.
If we divide this formula by $m(m-1)\,v^2$ and substitute it in Equation~\eqref{eq:Q-g}, then Corollary~\ref{cor:PMC-Q}(b) gives the following result.

\begin{proposition}\label{prop:scalar}
Let $\Psi\colon M\to\Lf$ be a spacelike immersion in $\tM=B\times_rF$.
Then the scalar curvatures $S^g$ and $S^h$ of $g$ and $h$ satisfy
\begin{equation}\label{eq:Q-scalar}
Q=\frac{S^g}{m(m-1)}+\frac{1}{v^2}\Bigl(\Fcal(v)-\frac{S^h}{m(m-1)}\Bigr).
\end{equation}
Consequently, $\Psi$ is PMC if and only if there is $C\in\R$ such that
\begin{equation}\label{eq:prescribed-scalar}
S^g=m(m-1)\,C+\frac{S^h-m(m-1)\,\Fcal(v)}{v^2}.
\end{equation}
\end{proposition}

Equation~\eqref{eq:Q-scalar} is \cite[Equation~(26)]{MP} with $f^2$ replaced by $\Fcal$.
By Equation~\eqref{eq:prescribed-scalar}, the study of PMC spacelike immersions through $\Lf$ leads to a problem of prescribed scalar curvature in the conformal class of $h$.
In general, this equation prescribes the scalar curvature of $g$ through the function $v$, not independently of it.
The following result characterizes the totally umbilical spacelike immersions through $\Lf$ in terms of $w$.

\begin{proposition}\label{prop:umbilical}
Let $\Psi\colon M\to\Lf$ be a spacelike immersion in $\tM=B\times_rF$, and consider the traceless part of the Hessian of $w$ with respect to $h$, that is, the symmetric tensor field on $M$ given by
\begin{equation}\label{eq:T}
\mathcal T:=D^2w-\frac{\Delta_hw}{m}\,h.
\end{equation}
For the lightlike normal vector field $\hell$ of Proposition~\ref{prop:H} and every $X,Y\in\X(M)$, we have
\begin{equation}\label{eq:A-T}
g\Bigl(\bigl(A_{\hell}-\frac Q2\,\Id\bigr)X,Y\Bigr)=\frac1w\,\mathcal T(X,Y).
\end{equation}
Hence $\Psi$ is totally umbilical if and only if $\mathcal T=0$.
Assume in addition that $M$ is compact and $(F,g_F)$ is the unit round sphere $\Sph^m\subset\R^{m+1}$, so that $(M,h)$ is identified with $\Sph^m$ by $\Psi_F$, Remark~\ref{rem:identification}.
Then $\mathcal T=0$ if and only if $w=c_0+\langle\mathbf b,x\rangle$ for some $c_0\in\R$ and $\mathbf b\in\R^{m+1}$ with $c_0>\|\mathbf b\|$, where $x$ is the position vector of $\Sph^m$ and $\langle\cdot,\cdot\rangle$, $\|\mathbf b\|$ are the usual inner product and norm of $\R^{m+1}$.
\end{proposition}
\begin{proof}
From Equations~\eqref{eq:shape-ell} and~\eqref{eq:Q-g}, the left-hand side of Equation~\eqref{eq:A-T} is $-\frac1v\,\bigl(\nabla^2v-\frac{\Delta v}{m}\,g\bigr)(X,Y)$.
On the other hand, the Levi-Civita connections of $g=w^{-2}h$ and $h$ are related by
\[
\nabla_XY=D_XY-w^{-1}\bigl(X(w)\,Y+Y(w)\,X-h(X,Y)\,Dw\bigr),
\]
and a direct computation gives $\nabla^2(1/w)=-w^{-2}\,D^2w+w^{-3}\,\|Dw\|_h^2\,h$.
Since the last term is a multiple of $g$, the traceless part of $\nabla^2(1/w)$ with respect to $g$ is $-w^{-2}\,\mathcal T$, and Equation~\eqref{eq:A-T} follows from $v=1/w$.
From Proposition~\ref{prop:H} we have $A_{\hxi}=-\Id=\tg(\HH,\hxi)\,\Id$ and $\tg(\HH,\hell)=\frac Q2$.
Since $\{\hxi,\hell\}$ is a frame of the normal bundle, $\Psi$ is totally umbilical if and only if $A_{\hell}=\frac Q2\,\Id$, that is, if and only if $\mathcal T=0$.

For the last assertion, let us recall the Ricci identity $\dv_h(D^2w)=d(\Delta_hw)+\Ric^h(Dw,\cdot\,)$, where $\dv_h$ and $\Ric^h$ are the divergence and the Ricci tensor of $h$.
From Equation~\eqref{eq:T}, we get $\dv_h\mathcal T=\frac{m-1}{m}\,d(\Delta_hw)+\Ric^h(Dw,\cdot\,)$.
Assume now that $M$ is compact and $(F,g_F)=\Sph^m$.
Then $(M,h)$ is the unit round sphere, where $\Ric^h=(m-1)\,h$, and we get $\dv_h\mathcal T=\frac{m-1}{m}\,d(\Delta_hw+m\,w)$.
If $\mathcal T=0$, then $\Delta_hw+m\,w=m\,c_0$ for some $c_0\in\R$.
Thus, the function $w-c_0$ satisfies $\Delta_h(w-c_0)=-m\,(w-c_0)$.
From Proposition~\ref{prop:harmonics}(a) in Appendix~\ref{app:analytic}, it is the restriction to $\Sph^m$ of a linear function $\langle\mathbf b,x\rangle$ with $\mathbf b\in\R^{m+1}$, and $c_0>\|\mathbf b\|$ since $w>0$.
Conversely, the Gauss formula of $\Sph^m\subset\R^{m+1}$ gives $D^2\langle\mathbf b,x\rangle=-\langle\mathbf b,x\rangle\,h$, and then $\mathcal T=0$ for $w=c_0+\langle\mathbf b,x\rangle$.
\end{proof}

\begin{remark}\label{rem:yamabe}
In order to relate Corollary~\ref{cor:PDE} to the equations in \cite{PRPMC}, assume $m\geq3$ and put $u:=v^{(m-2)/2}$.
If we substitute $v=u^{2/(m-2)}$ in Equation~\eqref{eq:Q-v}, then the condition $Q=C$ becomes $-\frac{4}{m(m-2)}\,\Delta_hu+\Fcal\bigl(u^{2/(m-2)}\bigr)\,u=C\,u^{(m+2)/(m-2)}$.
For $(F,g_F)=\Sph^m$ and $\Fcal\equiv1$, this is Equation~(E)$'$ in \cite[Section~4]{PRPMC} multiplied by $-4/[m(m-2)]$, where $\varphi$, $k$ and $n$ in \cite{PRPMC} are $u$, $C$ and $m$, respectively.
Under the same assumptions, Equation~\eqref{eq:master} with $Q=1$ is equivalent to \cite[Equation~(58)]{PRPMC}, where the function denoted by $h$ in \cite{PRPMC} is $w$.
\end{remark}
\section{An integral formula and rigidity}\label{sec:rigidity}

Throughout this section, $\tM=B\times_rF$ and $\Psi\colon M\to\Lf$ is a spacelike immersion.
We obtain an integral formula for cuts and the rigidity of PMC cuts under a lower bound for the Ricci tensor $\Ric^{g_F}$ of the fiber.
We consider the function $\fa\in C^{\infty}(I)$ and the symmetric tensor field $\mathcal B$ on $M$ given by
\begin{align}
\fa(r)&:=\Fcal(r)-\frac r2\,\Fcal'(r),\label{eq:a}\\
\mathcal B&:={\Ric^h}-(m-1)\,\fa(v)\,h,\label{eq:B}
\end{align}
where $\Ric^h$ is the Ricci tensor of $h$.
For the function $P(\tau)=\tau^2\,\Fcal(1/\tau)$ in Equation~\eqref{eq:master}, we have
\begin{equation}\label{eq:a-identities}
P'(\tau)=2\,\tau\,\fa(1/\tau)\qquad\text{and}\qquad\frac{d}{dr}\Bigl(\frac{\Fcal(r)}{r^2}\Bigr)=-\frac{2\,\fa(r)}{r^3}.
\end{equation}
We also write $\mathring A:=A_{\hell}-\frac Q2\,\Id$ and $\|\mathring A\|^2:=\tr(\mathring A^2)$, where $\mathring A$ is the traceless part of $A_{\hell}$ since $\tr(A_{\hell})=\frac m2\,Q$ by Equation~\eqref{eq:H}.
Since $g=w^{-2}h$ and $v=1/w$, we have $\nabla v=-Dw$, and Equation~\eqref{eq:A-T} reads $h(\mathring AX,Y)=w\,\mathcal T(X,Y)$ for every $X,Y\in\X(M)$, and then $\|\mathring A\|^2=w^2\,\|\mathcal T\|_h^2$.

\begin{example}\label{ex:a-RN}
Let $\Fcal$ be given by Equation~\eqref{eq:RN}.
Then $\fa$ does not depend on $\Lambda$, and Equation~\eqref{eq:a} gives
\begin{equation}\label{eq:a-RN}
\fa(r)=1-\frac{(m+1)\,\Mass}{r^{m-1}}+\frac{m\,q^2}{r^{2m-2}}.
\end{equation}
Let $\Mass>0$.
If $q=0$, then $\fa<1$ on $(0,\infty)$.
If $q\neq0$, we put
\begin{equation}\label{eq:r1}
r_1:=\Bigl(\frac{m\,q^2}{(m+1)\,\Mass}\Bigr)^{1/(m-1)}.
\end{equation}
Then $\fa>1$ on $(0,r_1)$, $\fa(r_1)=1$ and $\fa<1$ on $(r_1,\infty)$.
\end{example}

The following integral formula comes from the divergence of $\mathring A(K^{\top})$, where $K:=\partial_\sigma=\eta+\frac{\Fcal}{2}\,\xi$ is a Killing vector field of $\tM$, since the coefficients of $\tg$ do not depend on $\sigma$.
Lemma~\ref{lem:leaf-basics}(c) gives $K^{\top}=\eta^{\top}=-\nabla v=Dw$, and the sign of $\Fcal=-\tg(K,K)$ plays no role.
In Example~\ref{ex:models}(a), $K=\partial_t$ is a parallel vector field of $\mathbb L^{m+2}$, and this formula is the counterpart for $K$ of \cite[Proposition~5.1]{PRPMC}.

\begin{proposition}\label{prop:integral}
Let $\Psi\colon M\to\Lf$ be a spacelike immersion in $\tM=B\times_rF$.
Then we have
\begin{align}
\dv_g\mathring A&=\frac{m-1}2\,dQ+w\,\mathcal B(Dw,\cdot\,),\label{eq:codazzi}\\
\dv_g\bigl(\mathring A(Dw)\bigr)&=\frac1w\,\|\mathring A\|^2+\frac{m-1}2\,h(DQ,Dw)+w\,\mathcal B(Dw,Dw),\label{eq:div}
\end{align}
where $(\dv_g\mathring A)(X):=\tr\bigl(Y\mapsto(\nabla_Y\mathring A)X\bigr)$ for $X\in\X(M)$.
If $M$ is compact, then
\begin{equation}\label{eq:integral}
\int_Mw^{1-m}\,\bigl(\|\mathcal T\|_h^2+\mathcal B(Dw,Dw)\bigr)\,d\mu_h=-\frac{m-1}2\int_Mw^{-m}\,h(DQ,Dw)\,d\mu_h.
\end{equation}
\end{proposition}
\begin{proof}
Since $\mathring A$ is traceless and self-adjoint with respect to $h$, the relation between $\nabla$ and $D$ in the proof of Proposition~\ref{prop:umbilical} gives $\dv_g\mathring A=\dv_h\mathring A-\frac mw\,h\bigl(\mathring A(Dw),\cdot\,\bigr)$, where $\dv_h\mathring A$ is defined as $\dv_g\mathring A$ with $D$ instead of $\nabla$.
From $h(\mathring AX,Y)=w\,\mathcal T(X,Y)$ we have $\dv_h\mathring A=w\,\dv_h\mathcal T+\mathcal T(Dw,\cdot\,)$, and therefore $\dv_g\mathring A=w\,\dv_h\mathcal T-(m-1)\,\mathcal T(Dw,\cdot\,)$.
Recall from the same proof that $\dv_h\mathcal T=\frac{m-1}{m}\,d(\Delta_hw)+\Ric^h(Dw,\cdot\,)$.
Moreover, Equation~\eqref{eq:T} gives $d\bigl(\|Dw\|_h^2\bigr)=2\,\mathcal T(Dw,\cdot\,)+\frac2m\,\Delta_hw\,dw$, and then the differential of Equation~\eqref{eq:master} is $dQ=P'(w)\,dw+\frac2m\,w\,d(\Delta_hw)-2\,\mathcal T(Dw,\cdot\,)$.
Hence $\dv_g\mathring A-\frac{m-1}2\,dQ=w\,\Ric^h(Dw,\cdot\,)-\frac{m-1}2\,P'(w)\,dw$, which is Equation~\eqref{eq:codazzi} by Equations~\eqref{eq:a-identities} and~\eqref{eq:B}.
Now Equation~\eqref{eq:shape-ell} and $\nabla v=-Dw$ give $\nabla_X(Dw)=\frac1w\,\mathring AX+\beta\,X$ for every $X\in\X(M)$, where $\beta\in C^{\infty}(M)$.
Since $\mathring A$ is traceless, we get $\dv_g\bigl(\mathring A(Dw)\bigr)=(\dv_g\mathring A)(Dw)+\tr\bigl(\mathring A\circ\nabla(Dw)\bigr)=(\dv_g\mathring A)(Dw)+\frac1w\,\|\mathring A\|^2$, and Equation~\eqref{eq:div} follows from Equation~\eqref{eq:codazzi}.
Finally, if $M$ is compact, Equation~\eqref{eq:integral} follows from Equation~\eqref{eq:div}, $d\mu_g=w^{-m}\,d\mu_h$ and the divergence theorem.
\end{proof}

Equation~\eqref{eq:integral} and the argument of \cite[Corollary~5.3]{PRPMC} give the following rigidity result.

\begin{theorem}\label{thm:rigidity}
Let $\Psi\colon M\to\Lf$ be a PMC cut in $\tM=B\times_rF$.
Assume that $\Ric^{g_F}\geq(m-1)\,k\,g_F$ for some $k\in\R$ and that $\fa(v)\leq k$ on $M$.
Then $\Psi$ is totally umbilical.
Moreover, either $\Psi$ is a slice, or $k>0$, $(M,h)$ is isometric to a round sphere of constant sectional curvature $k$ and $\fa=k$ on $v(M)$.
In particular, $\Psi$ is a slice whenever $\fa(v)<k$ at some point of $M$, or $k\leq0$, or $(F,g_F)$ does not have constant sectional curvature $k$.
\end{theorem}
\begin{proof}
Since $Q$ is constant by Corollary~\ref{cor:PMC-Q}(b), the right-hand side of Equation~\eqref{eq:integral} vanishes.
Moreover, $\Psi_F=\pi_F\circ\Psi\colon(M,h)\to(F,g_F)$ is a local isometry by Lemma~\ref{lem:leaf-basics}(b), and then Equation~\eqref{eq:B} and the assumptions on $\Ric^{g_F}$ and $\fa(v)$ give $\mathcal B(Dw,Dw)\geq(m-1)\bigl(k-\fa(1/w)\bigr)\|Dw\|_h^2\geq0$.
Hence the two terms in the left-hand side of Equation~\eqref{eq:integral} are nonnegative and vanish.
Then $\mathcal T=0$, the immersion $\Psi$ is totally umbilical by Proposition~\ref{prop:umbilical}, and $\bigl(k-\fa(1/w)\bigr)\,Dw=0$ on $M$.
Assume now that $\Psi$ is not a slice.
If $\fa(c)\neq k$ for some $c\in v(M)$, then $\bigl(k-\fa(1/w)\bigr)\,Dw=0$ shows that $v=1/w$ is locally constant on the open subset $\{\fa(v)\neq k\}$ of $M$, which contains $v^{-1}(c)$.
Thus $v^{-1}(c)$ is open and closed in $M$, which is connected, and we get the contradiction $v=c$.
Hence $\fa=k$ on $v(M)$.
Since $dQ=0$, $\mathcal T=0$ and $P'(w)=2\,k\,w$ by Equation~\eqref{eq:a-identities}, the formula for $dQ$ in the proof of Proposition~\ref{prop:integral} reduces to $w\,d(\Delta_hw+m\,k\,w)=0$.
Hence $\Delta_hw+m\,k\,w$ is constant since $w>0$, and integrating over $M$ we get $\Delta_hw+m\,k\,w=m\,k\,\bar w$, where $\bar w:=\avg_Mw\,d\mu_h$ is the mean value of $w$, Equation~\eqref{eq:mean-value}.
Since $\mathcal T=0$, the function $u:=w-\bar w$, which is not constant, satisfies $D^2u=\frac1m\,(\Delta_hu)\,h=-k\,u\,h$.
Taking traces and applying the divergence theorem, we get $\int_M\|Du\|_h^2\,d\mu_h=m\,k\int_Mu^2\,d\mu_h$, and then $k>0$.
Since $(M,h)$ is complete, it is isometric to a round sphere of constant sectional curvature $k$ by Obata's theorem \cite[Theorem~A]{Obata62}.
The last assertion follows, since $\Psi_F$ is a local isometry onto $F$.
\end{proof}

As a consequence of Theorem~\ref{thm:rigidity}, we have the following result.

\begin{corollary}\label{cor:rigidity-cases}
\textup{(a)} Let $\tM=B\times_rF$ with $F$ compact, $\Ric^{g_F}\geq(m-1)\,k\,g_F$ and $\Fcal(r)=k-2\,\Mass\,r^{1-m}-\frac{2\Lambda}{m(m+1)}\,r^2$, where $k,\Lambda\in\R$ and $\Mass>0$.
Then every PMC cut of $\Lf$ is a slice.

\textup{(b)} Let $\tM=B\times_r\Sph^m$ and let $\Fcal$ be given by Equation~\eqref{eq:RN} with $\Mass>0$ and $q\neq0$.
Then every PMC cut of $\Lf$ with $v\geq r_1$ is a slice, where $r_1$ is given by Equation~\eqref{eq:r1}.

\textup{(c)} Let $\tM=B\times_r\Sph^m$ and let $\Fcal$ be given by Equation~\eqref{eq:RN} with $\Mass=q=0$.
With the identification of Remark~\ref{rem:identification}, a cut of $\Lf$ is PMC if and only if $w=c_0+\langle\mathbf b,x\rangle$ with $c_0\in\R$, $\mathbf b\in\R^{m+1}$ and $c_0>\|\mathbf b\|$, as in Proposition~\ref{prop:umbilical}.
In this case, it is totally umbilical and $\|\HH\|^2=c_0^2-\|\mathbf b\|^2-\frac{2\Lambda}{m(m+1)}$.
\end{corollary}
\begin{proof}
Assertion (a) follows from Theorem~\ref{thm:rigidity}, since $k-\fa(r)=(m+1)\,\Mass\,r^{1-m}>0$.
In (b) and (c) we have $\Ric^{g_F}=(m-1)\,g_F$, and we apply Theorem~\ref{thm:rigidity} with $k=1$.
In (b), Example~\ref{ex:a-RN} gives $\fa\leq1$ on $[r_1,\infty)$, with equality only at $r_1$.
Hence a PMC cut with $v\geq r_1$ which is not a slice would satisfy $\fa=1$ on the interval $v(M)$, which does not reduce to a point.
In (c) we have $\fa\equiv1$.
Then every PMC cut is totally umbilical, and Proposition~\ref{prop:umbilical} gives $w=c_0+\langle\mathbf b,x\rangle$ with $c_0>\|\mathbf b\|$.
Conversely, for $w=c_0+u$ with $u:=\langle\mathbf b,x\rangle$, we have $\|Du\|_h^2=\|\mathbf b\|^2-u^2$, $\Delta_hu=-m\,u$ and $P(\tau)=\tau^2-\frac{2\Lambda}{m(m+1)}$.
Then Equation~\eqref{eq:master} gives $Q=c_0^2-\|\mathbf b\|^2-\frac{2\Lambda}{m(m+1)}$, and Corollary~\ref{cor:PMC-Q}(b) ends the proof.
\end{proof}

\begin{remark}\label{rem:space-forms}
This remark describes the PMC cuts in Theorem~\ref{thm:rigidity} which are not slices and compares them with the results in \cite{PRPMC}.
For such a cut, $(M,h)$ is a round sphere and $\fa=k>0$ on $v(M)$, and then Equation~\eqref{eq:a-identities} gives $\Fcal(r)=k+c\,r^2$ on $v(M)$ for some $c\in\R$, as in Corollary~\ref{cor:rigidity-cases}(c), where $k=1$.
For $\Lambda=0$, Corollary~\ref{cor:rigidity-cases}(c) is \cite[Theorem~6.3]{PRPMC}, see also \cite[Corollaries~6.10 and~6.11]{PRPMC} for the explicit expression of these cuts.
For $\Lambda\neq0$, the leaf $\Lf$ is contained in a light cone of the de Sitter or the anti-de Sitter spacetime of constant sectional curvature $2\Lambda/[m(m+1)]$, Example~\ref{ex:models}(b), and Corollary~\ref{cor:rigidity-cases}(c) contains \cite[Corollary~6.6]{PRPMC}, where the total umbilicity of these submanifolds is proved.
\end{remark}

Now we show that the fiber plays no role when $\fa\leq0$.
Let $\Psi$ be a PMC cut with $Q=C$, write $v(M)=[v_{\min},v_{\max}]$ and put $\Phi(r):=\Fcal(r)/r^2-C$.
We have $\Phi(v_{\max})\leq0\leq\Phi(v_{\min})$ by Lemma~\ref{lem:max-principle} and $\Phi'(r)=-2\,\fa(r)/r^3$ by Equation~\eqref{eq:a-identities}.
If $\fa\leq0$ on $v(M)$, then $\Phi$ is nondecreasing there.
Hence $0\leq\Phi(v_{\min})\leq\Phi\leq\Phi(v_{\max})\leq0$ on $v(M)$, that is, $P(w)=w^2\,\Fcal(1/w)=C$ on $M$.
Then Equation~\eqref{eq:master} reads $\Delta_hw=\frac{m}{2w}\,\|Dw\|_h^2$, and the divergence theorem gives $Dw=0$, which proves the following result.

\begin{proposition}\label{prop:rigidity-max}
Every PMC cut $\Psi\colon M\to\Lf$ in $\tM=B\times_rF$ with $\fa\leq0$ on $v(M)$ is a slice.
\end{proposition}

In particular, the assumption on $\Ric^{g_F}$ in Theorem~\ref{thm:rigidity} is relevant only for $k>0$.

\begin{remark}\label{rem:CW}
This remark compares Theorem~\ref{thm:rigidity} with \cite[Theorem~1.5]{CW}, where Chen and Wang consider the case $F=\Sph^m$ and $\Fcal>0$ on $I$, and remark that their result also holds when $(F,g_F)$ is an Einstein manifold with $\Ric^{g_F}=(m-1)\,g_F$.
They prove that, for $F=\Sph^m$, the cuts of $\Lf$ with $\|\HH\|^2$ constant are slices if $\fa<1$ on $I$, and images of slices by isometries of the Lorentzian space form which contains $\tM$ if $\fa\equiv1$ on $I$.
For $F=\Sph^m$ and $Q$ constant, the integral identity in their proof is Equation~\eqref{eq:integral} multiplied by $-2m$.
In Theorem~\ref{thm:rigidity} we only assume a lower bound for the Ricci tensor of the fiber and the inequality $\fa\leq k$ on $v(M)$, with no assumption on the sign of $\Fcal$.
Moreover, if the cut is not a slice, then the equality $\fa=k$ holds on $v(M)$, but not necessarily on $I$.
\end{remark}

\begin{remark}\label{rem:NCC}
This remark compares the assumption $\fa(v)\leq k$ of Theorem~\ref{thm:rigidity} with the \emph{null convergence condition} of General Relativity, that is, $\widetilde{\Ric}(z,z)\geq0$ for every lightlike $z\in T\tM$, where $\widetilde{\Ric}$ is the Ricci tensor of $\tg$.
The metric $g_B$ has Gauss curvature $-\frac12\,\Fcal''$, and the Hessian of $r$ with respect to $g_B$ is $\frac12\,\Fcal'\,g_B$ by Lemma~\ref{lem:connection-B}.
If $\Ric^{g_F}=(m-1)\,k\,g_F$ and $y$ is the component of $z$ in the factor $F$, then the formulas for the Ricci tensor of a warped product \cite[Corollary~7.43]{ONeill} give
\[
\widetilde{\Ric}(z,z)=r^{2-m}\,\frac{d}{dr}\Bigl(r^{m-1}\bigl(k-\fa(r)\bigr)\Bigr)\,g_F(y,y).
\]
Hence the null convergence condition means that $r^{m-1}\bigl(k-\fa(r)\bigr)$ is nondecreasing on $I$, whereas the assumption $\fa(v)\leq k$ means that it is nonnegative on $v(M)$.
In Example~\ref{ex:models}(b) we have $k=1$ and this function is $(m+1)\,\Mass-m\,q^2r^{1-m}$, which is nondecreasing.
Hence these spacetimes satisfy the null convergence condition, which does not imply $\fa(v)\leq k$, since $\fa>1$ on $(0,r_1)$ for $\Mass>0$ and $q\neq0$, Example~\ref{ex:a-RN}.
\end{remark}
\section{Stability of PMC cuts}\label{sec:stability}

Throughout this section, $\tM=B\times_rF$ and $\Psi\colon M\to\Lf$ is a cut, with $v$, $w$, $h$, $g$ and $Q$ as in Section~\ref{sec:pmc}.
From Section~\ref{sec:prelim}, we have $\Psi=\bigl((\sigma_0,v),\Psi_F\bigr)$, where $\Psi_F=\pi_F\circ\Psi\colon(M,h)\to(F,g_F)$ is a local isometry and a covering map.
Recall that the compact orientable hypersurfaces with constant mean curvature of an oriented Riemannian manifold are the critical points of the area for volume-preserving variations, and they are called stable when the second variation of the area is nonnegative for such variations, see \cite[Section~2]{BdCE}, and \cite[Section~2]{BdC} for the Euclidean space.
In this section, we characterize the PMC cuts of $\Lf$ in a similar way.
Here the area is replaced by a functional $\mathcal E$, the volume by the area $\int_Md\mu_g$ of the cut, and the mean curvature by $\|\HH\|^2$.

\begin{definition}\label{def:variation}
A \emph{variation} of the cut $\Psi$ inside $\Lf$ is a family of maps $\Psi_t:=\bigl((\sigma_0,v_t),\Psi_F\bigr)\colon M\to\Lf$, where $(t,x)\mapsto v_t(x)$ is a smooth function on $(-\varepsilon,\varepsilon)\times M$ with values in $I$ for some $\varepsilon>0$, and $v_0=v$.
Its \emph{velocity} is the function $\phi:=\frac{m}{v}\,\partial_tv_t|_{t=0}\in C^{\infty}(M)$.
Every $\Psi_t$ is a cut with induced metric $g_t=v_t^2\,h$, as in the proof of Lemma~\ref{lem:leaf-basics}(b), and we put $Q_t:=\|\HH_t\|^2$, where $\HH_t$ is the mean curvature vector field of $\Psi_t$, so that $Q_0=Q$.
The \emph{area} of $\Psi$ is
\begin{equation}\label{eq:area}
\mathcal A(\Psi):=\int_Md\mu_g=\int_Mv^m\,d\mu_h,
\end{equation}
and the variation is said to be \emph{area-preserving} when $\mathcal A(\Psi_t)$ does not depend on $t$.
\end{definition}

Every smooth family of cuts $\Psi'_t\colon M\to\Lf$ with $\Psi'_0=\Psi$ is of the form $\Psi'_t=\Psi_t\circ\chi_t$ for $|t|$ small, where $\Psi_t$ is a variation of $\Psi$ and $\chi_t$ is a diffeomorphism of $M$.
In fact, the homotopy $\pi_F\circ\Psi'_t$ lifts through the covering map $\Psi_F$ to maps $\chi_t\colon M\to M$ with $\chi_0$ the identity map, which are diffeomorphisms for $|t|$ small since $M$ is compact.
Hence no generality is lost by fixing $\Psi_F$.
The variational vector field $\partial_t\Psi_t|_{t=0}=\partial_tv_t|_{t=0}\,\xi=\frac{\phi}{m}\,\hxi\in\Xp(M)$ is proportional to the lightlike vector field $\hxi=v\,\xi$ of Proposition~\ref{prop:H}.
Since $d\mu_{g_t}=v_t^m\,d\mu_h$ and $\partial_tv_t|_{t=0}=\frac1m\,v\,\phi$, we get $\partial_t\,d\mu_{g_t}|_{t=0}=\phi\,d\mu_g$, which explains the factor $\frac mv$ in the definition of $\phi$.
Now let $\phi\in C^{\infty}(M)$ with $\int_M\phi\,d\mu_g=0$.
We put $v_t:=c(t)\,v\,e^{t\phi/m}$, where $c(t):=\bigl(\mathcal A(\Psi)/\int_Mv^me^{t\phi}\,d\mu_h\bigr)^{1/m}$.
Since $M$ is compact and $I$ is open, there is $\varepsilon>0$ such that $v_t(M)\subset I$ for $|t|<\varepsilon$.
Then Equation~\eqref{eq:area} gives $\mathcal A(\Psi_t)=\mathcal A(\Psi)$, and the velocity of this variation is $\phi$ since $c(0)=1$ and $c'(0)=-\frac{1}{m\,\mathcal A(\Psi)}\int_M\phi\,d\mu_g=0$.
Hence we have the following result.

\begin{lemma}\label{lem:first-variation-area}
Every variation of a cut $\Psi\colon M\to\Lf$ in $\tM=B\times_rF$ with velocity $\phi$ satisfies
\begin{equation}\label{eq:area-first}
\partial_t\,d\mu_{g_t}\big|_{t=0}=\phi\,d\mu_g\qquad\text{and then}\qquad\frac{d}{dt}\,\mathcal A(\Psi_t)\Big|_{t=0}=\int_M\phi\,d\mu_g.
\end{equation}
Moreover, every $\phi\in C^{\infty}(M)$ with $\int_M\phi\,d\mu_g=0$ is the velocity of an area-preserving variation of $\Psi$.
\end{lemma}

The following result provides the first variation of $\|\HH\|^2$, where $\Delta$ is the Laplacian of $g$.

\begin{proposition}\label{prop:J}
Every variation of a cut $\Psi\colon M\to\Lf$ in $\tM=B\times_rF$ with velocity $\phi$ satisfies
\begin{equation}\label{eq:J}
\partial_tQ_t\big|_{t=0}=\frac{1}{m^2}\,J\phi,\qquad\text{where}\qquad J\phi:=-2\,\Delta\phi-m\Bigl(2\,Q-\frac{\Fcal'(v)}{v}\Bigr)\phi.
\end{equation}
\end{proposition}
\begin{proof}
Since $w_t:=1/v_t$ satisfies $\partial_tw_t|_{t=0}=-\frac1m\,w\,\phi$, differentiating Equation~\eqref{eq:master} for $\Psi_t$, that is, $Q_t=P(w_t)+\frac2m\,w_t\,\Delta_hw_t-\|Dw_t\|_h^2$, we get
\begin{align*}
m^2\,\partial_tQ_t\big|_{t=0}&=-m\,w\,P'(w)\,\phi-2\,w\,\phi\,\Delta_hw-2\,w\,\Delta_h(w\,\phi)+2m\,h\bigl(Dw,D(w\,\phi)\bigr)\\
&=-2\,w^2\Delta_h\phi+2(m-2)\,w\,h(Dw,D\phi)-m\Bigl(w\,P'(w)+\frac4m\,w\,\Delta_hw-2\,\|Dw\|_h^2\Bigr)\phi\\
&=-2\,w^2\Delta_h\phi+2(m-2)\,w\,h(Dw,D\phi)-m\bigl(2\,Q+w\,P'(w)-2\,P(w)\bigr)\phi,
\end{align*}
where the last equality follows from Equation~\eqref{eq:master}.
Now, $g=w^{-2}h$ gives $\Delta\phi=w^2\Delta_h\phi-{(m-2)}\,w\,h(Dw,D\phi)$, and $P(\tau)=\tau^2\,\Fcal(1/\tau)$ gives $w\,P'(w)-2\,P(w)=-w\,\Fcal'(1/w)$.
\end{proof}

By the divergence theorem, the quadratic form associated to the operator $J$ is given by
\begin{equation}\label{eq:I}
\mathscr I(\phi):=\int_M\phi\,J\phi\,d\mu_g=\int_M\Bigl[2\,\|\nabla\phi\|^2-m\Bigl(2\,Q-\frac{\Fcal'(v)}{v}\Bigr)\phi^2\Bigr]\,d\mu_g,\qquad\phi\in C^{\infty}(M).
\end{equation}
Now we look for a functional whose first variation is $\int_M\phi\,Q\,d\mu_g$ for every variation with velocity $\phi$.
We fix $r_*\in I$, and for every cut $\Psi\colon M\to\Lf$ we consider
\begin{equation}\label{eq:energy}
\mathcal E(\Psi):=\int_M\Bigl[v^{m-4}\,\|Dv\|_h^2+m\int_{r_*}^{v}r^{m-3}\,\Fcal(r)\,dr\Bigr]\,d\mu_h.
\end{equation}
Remark~\ref{rem:energy-meaning} relates this functional to the total squared mean curvature $\int_MQ\,d\mu_g$, which is the functional considered in \cite[Section~4]{PRPMC} for the light cone.
The following result provides the first and the second variation of the functional $\mathcal E$.

\begin{proposition}\label{prop:energy}
Let $\Psi\colon M\to\Lf$ be a cut in $\tM=B\times_rF$, and let $\mathcal E$ be given by Equation~\eqref{eq:energy}.

\textup{(a)} Every variation of $\Psi$ with velocity $\phi$ satisfies
\begin{equation}\label{eq:energy-first}
\frac{d}{dt}\,\mathcal E(\Psi_t)\Big|_{t=0}=\int_M\phi\,Q\,d\mu_g.
\end{equation}
This derivative vanishes for every area-preserving variation of $\Psi$ if and only if $\Psi$ is PMC.

\textup{(b)} If $\Psi$ is a PMC cut, then every area-preserving variation of $\Psi$ with velocity $\phi$ satisfies
\[
\frac{d^2}{dt^2}\,\mathcal E(\Psi_t)\Big|_{t=0}=\frac{1}{m^2}\,\mathscr I(\phi),\qquad\text{where $\mathscr I$ is given by Equation~\eqref{eq:I}.}
\]
\end{proposition}
\begin{proof}
Since $\partial_tv_t|_{t=0}=\frac1m\,v\,\phi$, differentiating Equation~\eqref{eq:energy} and applying the divergence theorem, we get
\[
\frac{d}{dt}\,\mathcal E(\Psi_t)\Big|_{t=0}=\frac1m\int_Mv\,\phi\,\bigl[-2\,v^{m-4}\,\Delta_hv-(m-4)\,v^{m-5}\,\|Dv\|_h^2+m\,v^{m-3}\,\Fcal(v)\bigr]\,d\mu_h.
\]
From Equation~\eqref{eq:Q-v}, the bracket is $m\,v^{m-1}Q$, and Equation~\eqref{eq:energy-first} follows from $d\mu_g=v^m\,d\mu_h$.
By Corollary~\ref{cor:PMC-Q}(b), $\Psi$ is PMC if and only if $Q$ is constant, and then $\int_M\phi\,Q\,d\mu_g$ vanishes for every area-preserving variation by Equation~\eqref{eq:area-first}.
Conversely, put $\bar Q:=\mathcal A(\Psi)^{-1}\int_MQ\,d\mu_g$.
Lemma~\ref{lem:first-variation-area} provides an area-preserving variation with velocity $Q-\bar Q$, for which this integral is $\int_M(Q-\bar Q)\,Q\,d\mu_g=\int_M(Q-\bar Q)^2\,d\mu_g$, which vanishes only if $Q$ is constant.

For (b), let $C\in\R$ be the constant value of $Q$ and put $\phi_t:=\frac{m}{v_t}\,\partial_tv_t$.
For every $t$, the family $s\mapsto\Psi_{t+s}$ is an area-preserving variation of $\Psi_t$ with velocity $\phi_t$, and Equations~\eqref{eq:energy-first} and~\eqref{eq:area-first} show that the derivative of $t\mapsto\mathcal E(\Psi_t)$ is $\int_M\phi_t\,Q_t\,d\mu_{g_t}=\int_M\phi_t\,(Q_t-C)\,d\mu_{g_t}$.
Since $Q_0=C$, the derivative of this integral at $t=0$ is $\int_M\phi\,\partial_tQ_t|_{t=0}\,d\mu_g$, and Proposition~\ref{prop:J} ends the proof.
\end{proof}

From Lemma~\ref{lem:first-variation-area} and Proposition~\ref{prop:energy}(b), a PMC cut is stable in the sense of the following definition if and only if the second variation of $\mathcal E$ is nonnegative for every area-preserving variation.

\begin{definition}\label{def:stable}
A PMC cut $\Psi$ of $\Lf$ is called \emph{stable} when $\mathscr I(\phi)\geq0$ for every $\phi\in C^{\infty}(M)$ with $\int_M\phi\,d\mu_g=0$, and \emph{unstable} otherwise.
It is \emph{strictly stable} when $\mathscr I(\phi)>0$ for every such $\phi\neq0$.
\end{definition}

\begin{remark}\label{rem:energy-meaning}
We relate the functional $\mathcal E$ to the total squared mean curvature $\int_MQ\,d\mu_g$, and we show that the PMC cuts of the light cone are the minimizers of $\mathcal E$ among the cuts with the same area.
Let $\psi\in C^{\infty}(I)$ with $\bigl(r^{m-2}\,\Fcal(r)+r^m\psi(r)\bigr)'=(m-2)\,r^{m-3}\,\Fcal(r)$.
From Equation~\eqref{eq:Q-v} and the divergence theorem, we have $\int_MQ\,d\mu_g=\int_M\bigl[\frac{m-2}{m}\,v^{m-4}\,\|Dv\|_h^2+v^{m-2}\,\Fcal(v)\bigr]\,d\mu_h$, and then Equation~\eqref{eq:energy} gives $\int_M\bigl(Q+\psi(v)\bigr)\,d\mu_g=\frac{m-2}{m}\,\mathcal E(\Psi)+c_*\vol_h(M)$, where $c_*:=r_*^{m-2}\,\Fcal(r_*)+r_*^m\,\psi(r_*)$.
For $\Fcal\equiv1$ we can take $\psi=0$, and for $m\geq3$ we get $\mathcal E(\Psi)=\frac{m}{m-2}\bigl(\int_MQ\,d\mu_g-r_*^{m-2}\vol_h(M)\bigr)$.
The critical points of $\int_MQ\,d\mu_g$ among the spacelike graphs over $\Sph^m$ in the light cone with the same area, called volume there, are considered in \cite[Section~4]{PRPMC}.
For $m=2$, the integral $\int_M\bigl(Q+\psi(v)\bigr)\,d\mu_g$ does not depend on $v$, and this is the reason why $\mathcal E$ is defined by Equation~\eqref{eq:energy}.

Assume now $\Fcal\equiv1$ and $F=\Sph^m$ as in Example~\ref{ex:models}(a), with the identification of Remark~\ref{rem:identification}.
For $m\geq3$, the sharp Sobolev inequality \cite[Equation~(33)]{Beckner}, which bounds the integral of $|u|^{2m/(m-2)}$ by those of $\|Du\|_h^2$ and $u^2$, states that every $u\in C^{\infty}(\Sph^m)$ satisfies
\[
\int_{\Sph^m}\Bigl(\|Du\|_h^2+\frac{m(m-2)}{4}\,u^2\Bigr)\,d\mu_h\geq\frac{m(m-2)}{4}\,\vol_h(\Sph^m)^{2/m}\Bigl(\int_{\Sph^m}|u|^{2m/(m-2)}\,d\mu_h\Bigr)^{(m-2)/m}.
\]
For $u:=v^{(m-2)/2}$, it reads $\mathcal E(\Psi)\geq\frac{m}{m-2}\bigl(\vol_h(\Sph^m)^{2/m}\,\mathcal A(\Psi)^{(m-2)/m}-r_*^{m-2}\,\vol_h(\Sph^m)\bigr)$.
For $m=2$, Onofri's inequality \cite[Equation~(25)]{Onofri} states that every $u\in C^{\infty}(\Sph^2)$ satisfies
\[
\log\avg_{\Sph^2}e^{u}\,d\mu_h\leq\avg_{\Sph^2}\Bigl(u+\frac14\,\|Du\|_h^2\Bigr)\,d\mu_h,
\]
where $\avg$ denotes the mean value of Equation~\eqref{eq:mean-value}, and for $u:=2\log(v/r_*)$ it reads $\mathcal E(\Psi)\geq4\pi\log\bigl(\mathcal A(\Psi)/(4\pi r_*^2)\bigr)$.
In both cases the equality holds for the slices, where $u$ is constant.
It also holds for every PMC cut, which is given by $w=c_0+\langle\mathbf b,x\rangle$ and has $Q=c_0^2-\|\mathbf b\|^2>0$, Corollary~\ref{cor:rigidity-cases}(c).
In fact, the cuts given by $w_t:=(Q+t^2\|\mathbf b\|^2)^{1/2}+t\,\langle\mathbf b,x\rangle$ with $0\leq t\leq1$ are totally umbilical in the flat spacetime $\tM$, and their mean curvature vector fields have the same squared length $Q$.
Hence their induced metrics have constant sectional curvature $Q$ by the Gauss equation, and therefore they have the same area.
Therefore, $\mathcal E$ is constant along this family by Equations~\eqref{eq:area-first} and~\eqref{eq:energy-first}, and the cut given by $w_0$ is a slice.
Since a minimizer of $\mathcal E$ among the cuts with the same area is PMC by Proposition~\ref{prop:energy}(a), the PMC cuts are exactly these minimizers.
\end{remark}

The following result characterizes the stable slices, which are PMC cuts by Corollary~\ref{cor:PMC-Q}, in terms of the function $\fa(r)=\Fcal(r)-\frac r2\,\Fcal'(r)$ of Equation~\eqref{eq:a}.

\begin{proposition}\label{prop:slices}
Let $\Psi\colon M\to\Lf$ be a slice of radius $r_0$ in $\tM=B\times_rF$, and let $\lambda_1>0$ be the first positive eigenvalue of $-\Delta_h$ on $(M,h)$, Subsection~\ref{app:laplacian}.
Then
\begin{equation}\label{eq:J-slice}
J=\frac{2}{r_0^2}\,\bigl(-\Delta_h-m\,\fa(r_0)\bigr).
\end{equation}
Consequently, $\Psi$ is stable if and only if $m\,\fa(r_0)\leq\lambda_1$, and it is strictly stable if and only if $m\,\fa(r_0)<\lambda_1$.
In particular, for $F=\Sph^m$ it is stable (resp.\ strictly stable) if and only if $\fa(r_0)\leq1$ (resp.\ $\fa(r_0)<1$).
\end{proposition}
\begin{proof}
From Corollary~\ref{cor:PMC-Q}(c) and Equation~\eqref{eq:a}, we have $2\,Q-\Fcal'(r_0)/r_0=2\,\fa(r_0)/r_0^2$.
Since $g=r_0^2\,h$, we also have $\Delta=r_0^{-2}\Delta_h$, and Equation~\eqref{eq:J} reduces to Equation~\eqref{eq:J-slice}.
Moreover, we have $\|\nabla\phi\|^2=r_0^{-2}\,\|D\phi\|_h^2$ and $d\mu_g=r_0^m\,d\mu_h$.
Hence $\int_M\phi\,d\mu_g=0$ if and only if $\int_M\phi\,d\mu_h=0$, and Equation~\eqref{eq:I} reads $\mathscr I(\phi)=2\,r_0^{m-2}\int_M\bigl(\|D\phi\|_h^2-m\,\fa(r_0)\,\phi^2\bigr)\,d\mu_h$.
By Equation~\eqref{eq:rayleigh}, every such $\phi$ satisfies $\int_M\|D\phi\|_h^2\,d\mu_h\geq\lambda_1\int_M\phi^2\,d\mu_h$, and therefore $\mathscr I(\phi)\geq2\,r_0^{m-2}\bigl(\lambda_1-m\,\fa(r_0)\bigr)\int_M\phi^2\,d\mu_h$.
The equality holds for the eigenfunctions of $\lambda_1$, which have zero mean value, and this proves the two equivalences.
For $F=\Sph^m$, we have $\lambda_1=m$ by Remark~\ref{rem:identification} and Proposition~\ref{prop:harmonics}(a).
\end{proof}

If $\Psi_F$ is a diffeomorphism, then $\lambda_1$ is the first positive eigenvalue of $-\Delta_{g_F}$, where $\Delta_{g_F}$ is the Laplacian of $(F,g_F)$.
In general, $\lambda_1$ does not exceed this eigenvalue, since the eigenfunctions $u$ of $-\Delta_{g_F}$ give the eigenfunctions $u\circ\Psi_F$ of $-\Delta_h$.

\begin{example}\label{ex:slices-RN}
Let $F=\Sph^m$ and let $\Fcal$ be given by Equation~\eqref{eq:RN} with $\Mass>0$.
If $q\neq0$ and $r_1$ is as in Example~\ref{ex:a-RN}, then Proposition~\ref{prop:slices} shows that the slice of radius $r_0$ is strictly stable for $r_0>r_1$, stable but not strictly stable for $r_0=r_1$ and unstable for $r_0<r_1$.
If $q=0$, every slice is strictly stable.
\end{example}

\begin{remark}\label{rem:stability-rigidity}
Assume $\Ric^{g_F}\geq(m-1)\,k\,g_F$ for some $k\in\R$, as in Theorem~\ref{thm:rigidity}.
Then every slice $\Psi\colon M\to\Lf$ of radius $r_0$ with $\fa(r_0)\leq k$ is stable.
In fact, since $\Psi_F$ is a local isometry, we have $\Ric^h\geq(m-1)\,k\,h$.
If $k>0$, then Lichnerowicz's estimate \cite[Chapter~III, Section~4]{Chavel} on $(M,h)$ gives $\lambda_1\geq m\,k$ for the first positive eigenvalue $\lambda_1$ of $-\Delta_h$.
If $k\leq0$, the same inequality holds since $\lambda_1>0$.
Hence $\lambda_1\geq m\,k\geq m\,\fa(r_0)$, and $\Psi$ is stable by Proposition~\ref{prop:slices} and strictly stable if $\fa(r_0)<k$.
\end{remark}

\begin{remark}\label{rem:stability-literature}
This remark gives references on the surfaces with $\|\HH\|^2$ constant and on their stability.
For $m=2$, the surfaces with $\|\HH\|^2$ constant and nonnegative are the surfaces of constant spacetime mean curvature of \cite{CS}.
Foliations of certain lightlike hypersurfaces by such surfaces are constructed in \cite{KW1}, where they are shown to be unique within a class of surfaces, and their uniqueness under weaker assumptions is studied in \cite{KW2}.
For $m=2$, $F=\Sph^2$ and $\Fcal$ without zeros on $I$, the operator $J$ of Equation~\eqref{eq:J} is given in \cite[Section~4]{WolffStability}, and a PMC cut is stable in the sense of Definition~\ref{def:stable} if and only if it is stable under area-preserving variations in the sense of \cite[Definition~3.8]{KW1} and \cite[Definition~2]{WolffStability}.
For this equivalence, note that the functions denoted by $h$, $\omega$ and $\mathcal H^2$ in \cite{WolffStability} are $\Fcal$, $v$ and $4\,\|\HH\|^2$, respectively, and recall that $C^{\infty}(M)$ is dense in the Sobolev spaces used in these two definitions.
In this setting, for $\Fcal(r)=1-2\,\Mass/r$ with $\Mass>0$, the first two eigenvalues of the operator $J$ of a slice, Equation~\eqref{eq:J-slice}, are given in \cite[Remark~2]{WolffStability}.
For every $m\geq2$, Lambert and Scheuer \cite[Theorem~1.1]{LS} foliate a one-sided neighborhood of a compact marginally trapped submanifold in a lightlike hypersurface by submanifolds with $\|\HH\|^2$ constant.
They assume that this submanifold has positive expansions along the future pointing lightlike vectors tangent to the hypersurface, Definition~\ref{def:future-trapped}, and that it is stable in the sense of \cite[Definition~4.1]{LS}, which differs from Definition~\ref{def:stable}.
For the time orientation in which $\xi$ is future pointing, opposite to that of Remark~\ref{rem:time-orientation}, the expansion of a cut along $\xi$ is $-m\,\tg(\HH,\xi)=m/v>0$ by Lemma~\ref{lem:parallel-frame} for $\rho(r)=r$.
For this time orientation, Proposition~\ref{prop:J} and the first variation of $\|\HH\|^2$ in the proof of \cite[Lemma~4.2]{LS} show that a PMC cut is stable in the sense of \cite{LS} if and only if $J\phi>0$ for some positive $\phi\in C^{\infty}(M)$.
For a slice of radius $r_0$, this condition means $\fa(r_0)<0$ by Equation~\eqref{eq:J-slice}.
\end{remark}
\section{Bifurcation of PMC cuts from slices}\label{sec:bifurcation}

In this section we study the PMC cuts close to a slice, which depend on the kernel of the operator $J$ of the slice, Equation~\eqref{eq:J-slice}.
Throughout this section, $\tM=B\times_rF$ with $F$ compact, and we fix a leaf $\Lf$ and a number $0<\vartheta<1$.
We put $I_0:=\{1/r:r\in I\}$, which is the domain of the function $P(\tau)=\tau^2\,\Fcal(1/\tau)$ in Equation~\eqref{eq:master}.

\begin{definition}\label{def:graph}
For every $w\in C^{\infty}(F)$ with $w(F)\subset I_0$, the map $\Psi_w\colon F\to\Lf$ given by $\Psi_w(x):=\bigl(\sigma_0,1/w(x),x\bigr)$ is called a \emph{graph}, since its image is the graph of the function $1/w$.
Given a group $\Gamma$ of isometries of $(F,g_F)$, a function $u$ on $F$ is said to be \emph{$\Gamma$-invariant} when $u\circ\gamma=u$ for every $\gamma\in\Gamma$, and $\Psi_w$ is called $\Gamma$-invariant when so is $w$.
\end{definition}

As in the proof of Lemma~\ref{lem:leaf-basics}(b), every graph $\Psi_w$ is a cut of $\Lf$ with $M=F$, where $\Psi_F$ is the identity map, and then $h=g_F$ and $v=1/w$.
It is a slice if and only if $w$ is constant, and $\Psi_{1/r_0}$ is a slice of radius $r_0$.
Note that the subscript of $\Psi_w$ is a function on $F$, whereas the subscript of $\Psi_t$ in Definition~\ref{def:variation} is the parameter of a variation.
A variation $\Psi_t$ of a graph consists of the graphs $\Psi_{w_t}$ with $w_t:=1/v_t$.
By Corollary~\ref{cor:PDE}, the graph $\Psi_w$ is PMC if and only if the function $P(w)+\frac2m\,w\,\Delta_hw-\|Dw\|_h^2$ is constant.
We use the H\"older spaces $C^{k,\vartheta}(F)$ and their norms $\|\cdot\|_{k,\vartheta}$, Subsection~\ref{app:holder}, since $\Delta_h+c$, $c\in\R$, is an isomorphism between subspaces of them, Theorem~\ref{thm:schauder}.

\begin{definition}\label{def:bif-radius}
We say that PMC cuts \emph{bifurcate from the slice of radius} $r_0\in I$, and that $r_0$ is a \emph{bifurcation radius}, when $\|w_n-1/r_0\|_{2,\vartheta}\to0$ for a sequence of PMC graphs $\Psi_{w_n}$ which are not slices.
\end{definition}

In the terminology of bifurcation theory, the slices play the role of the trivial solutions, and the slice of radius $r_0$ that of a bifurcation point, Definition~\ref{def:bif-point}.
The following result provides a necessary condition for $r_0$ to be a bifurcation radius.

\begin{proposition}\label{prop:local-rigidity}
Let $\tM=B\times_rF$ with $F$ compact, and let $r_0\in I$ be such that $m\,\fa(r_0)$ is not a positive eigenvalue of $-\Delta_h$.
Then there is $\varepsilon>0$ such that every PMC graph $\Psi_w$ with $\|w-1/r_0\|_{2,\vartheta}<\varepsilon$ is a slice.
In particular, $r_0$ is not a bifurcation radius.
\end{proposition}

The following result provides PMC cuts near the slice $\Psi_{1/r_0}$ other than slices, as graphs $\Psi_{w_s}$ with $w_s$ depending smoothly on a parameter $s$, Subsection~\ref{app:calculus}.
By Equation~\eqref{eq:J-slice}, hypothesis (H1) below means that the $\Gamma$-invariant functions in the kernel of the operator $J$ of the slice $\Psi_{1/r_0}$ are spanned by a nonconstant one.

\begin{theorem}\label{thm:bifurcation}
Let $\tM=B\times_rF$ with $F$ compact, let $\Gamma$ be a group of isometries of $(F,g_F)$ and let $r_0\in I$.
Assume that
\textup{(H1)} $\lambda_*:=m\,\fa(r_0)$ is a positive eigenvalue of $-\Delta_h$ and the $\Gamma$-invariant functions of its eigenspace are the multiples of an eigenfunction $Y_*$, and
\textup{(H2)} $\fa'(r_0)\neq0$.
Then there exist $s_0>0$ and a smooth map $s\mapsto w_s$ from $(-s_0,s_0)$ into $C^{2,\vartheta}(F)$ such that the following assertions hold.

\textup{(a)} We have $w_0=1/r_0$, the function $(s,x)\mapsto w_s(x)$ is smooth on $(-s_0,s_0)\times F$ and, for every $s$, the graph $\Psi_{w_s}$ is a $\Gamma$-invariant PMC cut of $\Lf$.

\textup{(b)} We have $w_s=p(s)+s\,Y_*+s\,z_s$, where $p(s)$ is the mean value of $w_s$, Equation~\eqref{eq:mean-value}, and $s\mapsto z_s$ is a smooth map from $(-s_0,s_0)$ into $C^{2,\vartheta}(F)$ with $z_0=0$ and $\int_Fz_s\,d\mu_h=\int_Fz_s\,Y_*\,d\mu_h=0$ for every $s$.
In particular, $\Psi_{w_s}$ is not a slice for $s\neq0$, and PMC cuts bifurcate from the slice of radius $r_0$.

\textup{(c)} There is $\varepsilon>0$ such that every $\Gamma$-invariant PMC graph $\Psi_w$ with $\|w-1/r_0\|_{2,\vartheta}<\varepsilon$ is a slice or one of the cuts $\Psi_{w_s}$.
\end{theorem}

\begin{remark}\label{rem:bif-comments}
In Theorem~\ref{thm:bifurcation}, no assumption on the sign of $\Fcal(r_0)$ is made.
For $\Gamma$ trivial, (H1) means that $\lambda_*$ is a positive eigenvalue of $-\Delta_h$ whose eigenspace has dimension one.
When this eigenspace has dimension greater than one, as for the positive eigenvalues of $-\Delta_h$ on $\Sph^m$, a nontrivial group $\Gamma$ is needed, and then assertion (c) only concerns the $\Gamma$-invariant PMC graphs.
\end{remark}

To prove Proposition~\ref{prop:local-rigidity} and Theorem~\ref{thm:bifurcation}, we write the condition of Corollary~\ref{cor:PDE} for a graph $\Psi_w$ as an equation $\mathscr G(p,y)=0$ in a Banach space, where $p$ is the mean value of $w$ and $y:=w-p$, so that the slices are the solutions with $y=0$.
If the partial differential $\partial_y\mathscr G$ of Subsection~\ref{app:calculus} is an isomorphism at a slice, then the solutions near it are slices by the implicit function theorem, Theorem~\ref{thm:IFT}.
If its kernel has dimension one, we apply Theorem~\ref{thm:CR} of Crandall and Rabinowitz.

Let $\Gamma$ be a group of isometries of $(F,g_F)$ and $\mathscr X$ (resp.\ $\mathscr Y$) the space of $\Gamma$-invariant functions of $C^{2,\vartheta}(F)$ (resp.\ $C^{0,\vartheta}(F)$) with zero mean value.
They are closed subspaces, and then Banach spaces, since $\sup_F|u|\leq\|u\|_{k,\vartheta}$, Lemma~\ref{lem:holder-basic}(a).
We consider the map
\begin{equation}\label{eq:G}
\mathscr G(p,y):=\Pi_0\Bigl[P(p+y)+\frac2m\,(p+y)\,\Delta_hy-\|Dy\|_h^2\Bigr],\qquad(p,y)\in\mathscr U,
\end{equation}
where $\Pi_0f:=f-\avg_Ff\,d\mu_h$ is the function $f\in C^{0}(F)$ minus its mean value, Equation~\eqref{eq:mean-value}, and $\mathscr U:=\{(p,y)\in\R\times\mathscr X:(p+y)(F)\subset I_0\}$.
By Proposition~\ref{prop:holder} and Subsection~\ref{app:calculus}, $\mathscr U$ is open and $\mathscr G$ is smooth, as a composition of bounded linear maps, continuous bilinear maps and $u\mapsto P\circ u$.
It takes values in $\mathscr Y$, since every isometry $\gamma$ preserves $d\mu_h$ and satisfies $\Delta_h(y\circ\gamma)=(\Delta_hy)\circ\gamma$ and $\|D(y\circ\gamma)\|_h=\|Dy\|_h\circ\gamma$.
For $(p,y)\in\mathscr U$, the mean value of $w:=p+y$ is $p$, and $\mathscr G(p,y)=0$ if and only if $P(w)+\frac2m\,w\,\Delta_hw-\|Dw\|_h^2$ is a constant $C$.
Hence $\mathscr G(p,0)=0$, and every $\Gamma$-invariant PMC graph $\Psi_w$ gives the zero $\bigl(\avg_Fw\,d\mu_h,\Pi_0w\bigr)$ of $\mathscr G$.

We now show that $w=p+y$ is smooth for every zero $(p,y)$ of $\mathscr G$, so that these zeros are given by the $\Gamma$-invariant PMC graphs.
The above condition on $w$ reads $\Delta_hw-w=\mathscr R(C,w)$, where $\mathscr R(C,w):=\frac{m}{2w}\bigl(C-P(w)+\|Dw\|_h^2\bigr)-w$.
By Proposition~\ref{prop:holder}, for every $k\geq2$ the map $\mathscr R$ is smooth from $\R\times\{w\in C^{k,\vartheta}(F):w(F)\subset I_0\}$ into $C^{k-1,\vartheta}(F)$.
Moreover, Theorem~\ref{thm:schauder} with $c=-1$ shows that $\Delta_h-1$ is an isomorphism from $C^{k+1,\vartheta}(F)$ onto $C^{k-1,\vartheta}(F)$, and its regularity assertion shows that every solution $w\in C^{k,\vartheta}(F)$ belongs to $C^{k+1,\vartheta}(F)$.
By induction, every solution $w\in C^{2,\vartheta}(F)$ is smooth.
In the same way, if $s\mapsto(C_s,w_s)$ is a smooth map from an open interval into $\R\times C^{2,\vartheta}(F)$ with $\Delta_hw_s-w_s=\mathscr R(C_s,w_s)$, then $s\mapsto w_s=(\Delta_h-1)^{-1}\mathscr R(C_s,w_s)$ is a smooth map into every $C^{k,\vartheta}(F)$, and then $(s,x)\mapsto w_s(x)$ is smooth by Lemma~\ref{lem:holder-basic}(c).

Now let $(p,0)\in\mathscr U$ and $u\in\mathscr X$.
Differentiating $\mathscr G(p,\tau u)$ with respect to $\tau$ at $\tau=0$, since $u$ and $\Delta_hu$ have zero mean value and $P'(p)=2\,p\,\fa(1/p)$ by Equation~\eqref{eq:a-identities}, we get
\begin{equation}\label{eq:dG}
\partial_y\mathscr G(p,0)\,u=\frac{2\,p}{m}\,\bigl(\Delta_hu+m\,\fa(1/p)\,u\bigr),
\end{equation}
which is $-\frac{1}{m\,p}\,J\,u$ for the operator $J$ of the slice $\Psi_p$ of radius $1/p$, Equation~\eqref{eq:J-slice}.
Finally, both proofs use the range of $\Delta_h+c\colon\mathscr X\to\mathscr Y$ for $c\in\R$.
Its kernel is $E(c)\cap\mathscr X$, where $E(c)$ is the space of the functions $Y\in C^{\infty}(F)$ with $\Delta_hY+c\,Y=0$, Theorem~\ref{thm:schauder}, and we claim that
\begin{equation}\label{eq:range}
(\Delta_h+c)(\mathscr X)=\Bigl\{f\in\mathscr Y:\int_Ff\,Y\,d\mu_h=0\ \text{ for every }\ Y\in E(c)\cap\mathscr X\Bigr\}.
\end{equation}
In fact, for $u\in\mathscr X$ and $Y\in E(c)$, the divergence theorem gives $\int_F(\Delta_hu+c\,u)\,Y\,d\mu_h=\int_Fu\,(\Delta_hY+c\,Y)\,d\mu_h=0$.
Conversely, let $f$ belong to the right-hand side of Equation~\eqref{eq:range}, and let $f_*$ be the $L^2(h)$-orthogonal projection of $f$ onto the finite-dimensional space $E(c)$.
For every $\gamma\in\Gamma$, the linear map $u\mapsto u\circ\gamma$ preserves $\int_Fu_1u_2\,d\mu_h$, $E(c)$ and $f$, and then also $f_*$.
Moreover, $f_*$ has zero mean value, since so does every function of $E(c)$ when $c\neq0$, and $f_*$ is the mean value of $f$ when $c=0$.
Hence $f_*\in E(c)\cap\mathscr X$, and we get $\int_Ff_*^2\,d\mu_h=\int_Ff\,f_*\,d\mu_h=0$.
Thus $f_*=0$, and Theorem~\ref{thm:schauder} gives a unique $u\in C^{2,\vartheta}(F)$ which is $L^2(h)$-orthogonal to $E(c)$ and satisfies $\Delta_hu+c\,u=f$.
For every $\gamma\in\Gamma$, the function $u\circ\gamma$ belongs to $C^{2,\vartheta}(F)$, Lemma~\ref{lem:holder-basic}(b), and has the same properties, and then $u\circ\gamma=u$.
Integrating $\Delta_hu+c\,u=f$ over $F$, we get $c\int_Fu\,d\mu_h=0$, and then $\Pi_0u\in\mathscr X$ also solves it.

\begin{proof}[Proof of Proposition~\ref{prop:local-rigidity}]
We take $\Gamma$ trivial and put $p_0:=1/r_0$ and $c:=m\,\fa(r_0)$.
Then $E(c)\cap\mathscr X=\{0\}$, since $E(c)=\{0\}$ when $c$ is not an eigenvalue of $-\Delta_h$, and otherwise $c=0$ and $E(c)$ consists of the constants.
By Equations~\eqref{eq:dG} and~\eqref{eq:range}, $\partial_y\mathscr G(p_0,0)\colon\mathscr X\to\mathscr Y$ is an isomorphism.
By Theorem~\ref{thm:IFT}, as explained after Definition~\ref{def:bif-point}, there is a neighborhood $\mathscr U_0$ of $(p_0,0)$ in $\mathscr U$ where the only zeros of $\mathscr G$ are the points $(p,0)$.
Since $w\mapsto\bigl(\avg_Fw\,d\mu_h,\Pi_0w\bigr)$ is continuous on $C^{2,\vartheta}(F)$, there is $\varepsilon>0$ such that the zero given by a PMC graph $\Psi_w$ with $\|w-p_0\|_{2,\vartheta}<\varepsilon$ lies in $\mathscr U_0$, and then $\Psi_w$ is a slice.
\end{proof}

\begin{proof}[Proof of Theorem~\ref{thm:bifurcation}]
We check hypotheses (i), (ii) and (iii) of Theorem~\ref{thm:CR} for the map $\mathscr G$ at $(p_0,0)$, where $p_0:=1/r_0$.
By Equation~\eqref{eq:dG}, the map $L:=\partial_y\mathscr G(p_0,0)$ is the restriction of $\frac{2p_0}{m}\,(\Delta_h+\lambda_*)$ to $\mathscr X$.
Since $\lambda_*>0$, the functions of the eigenspace $E(\lambda_*)$ of $\lambda_*$ have zero mean value, and then, by (H1), the kernel $E(\lambda_*)\cap\mathscr X$ of $L$ is spanned by $Y_*$, as required in (i) with $y_*=Y_*$.
By Equation~\eqref{eq:range}, the range of $L$ is $\mathscr Y_1:=\{f\in\mathscr Y:\int_Ff\,Y_*\,d\mu_h=0\}$.
It is closed and of codimension one in $\mathscr Y$, as required in (ii), since $f\mapsto\int_Ff\,Y_*\,d\mu_h$ is continuous on $\mathscr Y$ and does not vanish at $Y_*\in\mathscr Y$.
Moreover, Equation~\eqref{eq:dG} and $\Delta_hY_*=-m\,\fa(r_0)\,Y_*$ give $\partial_y\mathscr G(p,0)\,Y_*=2\,p\,\bigl(\fa(1/p)-\fa(r_0)\bigr)\,Y_*$ for every $(p,0)\in\mathscr U$.
Differentiating with respect to $p$ at $p_0=1/r_0$, we get $\partial_p\partial_y\mathscr G(p_0,0)\,Y_*=-2\,r_0\,\fa'(r_0)\,Y_*$, which does not belong to $\mathscr Y_1$ by (H2), as required in (iii).

Now let $\mathscr Z:=\{z\in\mathscr X:\int_Fz\,Y_*\,d\mu_h=0\}$, which is a closed complement of $\R\,Y_*$ in $\mathscr X$.
Theorem~\ref{thm:CR} provides $s_0>0$, a neighborhood $\mathscr U_0$ of $(p_0,0)$ in $\mathscr U$ and smooth maps $p\colon(-s_0,s_0)\to\R$ and $s\mapsto z_s$ from $(-s_0,s_0)$ into $\mathscr Z$ with $p(0)=p_0$ and $z_0=0$.
Moreover, the zeros of $\mathscr G$ in $\mathscr U_0$ are the points $(p,0)$ and the points $\bigl(p(s),s\,Y_*+s\,z_s\bigr)$ with $|s|<s_0$.
We put $w_s:=p(s)+s\,Y_*+s\,z_s$.
Then $s\mapsto w_s$ is a smooth map into $C^{2,\vartheta}(F)$ with $w_0=1/r_0$ and, as shown above, $p(s)$ is the mean value of $w_s$ and $\Psi_{w_s}$ is a $\Gamma$-invariant PMC graph.
It is not a slice for $s\neq0$ since $\int_F(Y_*+z_s)\,Y_*\,d\mu_h=\int_FY_*^2\,d\mu_h>0$.
The constant value $C_s$ of the function $P(w_s)+\frac2m\,w_s\,\Delta_hw_s-\|Dw_s\|_h^2$ is its mean value, which depends smoothly on $s$ as in the proof that $\mathscr G$ is smooth.
Hence $(s,x)\mapsto w_s(x)$ is smooth, as shown above.
This proves (a) and (b), where PMC cuts bifurcate from the slice of radius $r_0$ since $w_{1/n}\to1/r_0$ in $C^{2,\vartheta}(F)$.
Assertion (c) follows from the description of the zeros of $\mathscr G$ in $\mathscr U_0$, with $\varepsilon$ as in the proof of Proposition~\ref{prop:local-rigidity}.
\end{proof}

As a consequence of Theorem~\ref{thm:bifurcation}, we have the following result.

\begin{corollary}\label{cor:non-umbilical}
Under the hypotheses of Theorem~\ref{thm:bifurcation}, there is $s_1\in(0,s_0]$ such that the PMC cut $\Psi_{w_s}$ is not totally umbilical for $0<|s|<s_1$.
\end{corollary}
\begin{proof}
For $u\in C^{2}(F)$ we write $\mathcal T_u:=D^2u-\frac1m\,(\Delta_hu)\,h$, which is the tensor field of Equation~\eqref{eq:T} for $u=w$.
Assume that $\Psi_{w_{s_n}}$ is totally umbilical for a sequence $s_n\to0$ with $s_n\neq0$.
Since $\mathcal T_u$ is linear in $u$ and vanishes for constant $u$, Proposition~\ref{prop:umbilical} and Theorem~\ref{thm:bifurcation}(b) give $s_n\,(\mathcal T_{Y_*}+\mathcal T_{z_{s_n}})=\mathcal T_{w_{s_n}}=0$.
Since $z_s\to0$ in $C^{2,\vartheta}(F)$ as $s\to0$ and $\|\cdot\|_{2,\vartheta}$ bounds the second derivatives, Lemma~\ref{lem:holder-basic}(a), we get $\mathcal T_{Y_*}=0$, that is, $D^2Y_*=-\frac{\lambda_*}{m}\,Y_*\,h$.
Since $Y_*$ is not constant and $(F,g_F)$ is complete, Obata's theorem \cite[Theorem~A]{Obata62} shows that $(F,g_F)$ is isometric to a round sphere of sectional curvature $\lambda_*/m=\fa(r_0)$.
Then $\Ric^h=(m-1)\,\fa(r_0)\,h$, and Equation~\eqref{eq:B} reads $\mathcal B=(m-1)\bigl(\fa(r_0)-\fa(1/w)\bigr)\,h$ for every graph $\Psi_w$.
For $w:=w_{s_n}$, the squared length $Q$ of the mean curvature vector field of $\Psi_w$ is constant and $\mathring A=A_{\hell}-\frac Q2\,\Id$ vanishes by Equation~\eqref{eq:A-T}, and then Equation~\eqref{eq:codazzi} reduces to $\bigl(\fa(r_0)-\fa(1/w)\bigr)\,Dw=0$.
Since $w$ is not constant, there is $x_n\in F$ with $Dw(x_n)\neq0$.
Then $\fa(1/w)=\fa(r_0)$ on a neighborhood of $x_n$, whose image by $1/w$ contains an open interval around $r_n:=1/w(x_n)$, and therefore $\fa'(r_n)=0$.
Since $w_{s_n}\to1/r_0$ uniformly by Theorem~\ref{thm:bifurcation}(a), we get $r_n\to r_0$ and $\fa'(r_0)=0$, which contradicts (H2).
\end{proof}

Let $(F,g_F)$ be the unit round sphere $\Sph^m\subset\R^{m+1}$ and let $\Gamma$ be the group $O(m)$ of the isometries of $\Sph^m$ which fix the point $e_{m+1}=(0,\dots,0,1)$, so that $\Gamma$-invariant means rotationally invariant, Definition~\ref{def:zeta}.
By Proposition~\ref{prop:harmonics}, the eigenvalues of $-\Delta_h$ are $\lambda_j=j(j+m-1)$, $j\geq0$, and the rotationally invariant functions of the eigenspace of $\lambda_j$ are the multiples of $\mathsf P_j\circ\zeta$, where $\zeta(x)=x_{m+1}$ and $\mathsf P_j$ is a monic polynomial of degree $j$.
Thus, hypothesis (H1) of Theorem~\ref{thm:bifurcation} holds if and only if $m\,\fa(r_0)=\lambda_j$ for some $j\geq1$, with $Y_*=\mathsf P_j\circ\zeta$.
Hence Proposition~\ref{prop:local-rigidity}, Theorem~\ref{thm:bifurcation} and Corollary~\ref{cor:non-umbilical} give the following result.

\begin{corollary}\label{cor:bif-sphere}
Let $\tM=B\times_r\Sph^m$ and $r_0\in I$.
If $r_0$ is a bifurcation radius, then $m\,\fa(r_0)=j(j+m-1)$ for some integer $j\geq1$.
Conversely, if this equality holds and $\fa'(r_0)\neq0$, then the conclusions of Theorem~\ref{thm:bifurcation} hold with $\Gamma=O(m)$ and $Y_*=\mathsf P_j\circ\zeta$, and $\Psi_{w_s}$ is not totally umbilical for $s\neq0$ small.
\end{corollary}
\section{PMC cuts which are not totally umbilical}\label{sec:family}

Throughout this section, $\tM=B\times_r\Sph^m$, where $\Fcal$ is given by Equation~\eqref{eq:RN} with $\Mass>0$, $q\neq0$ and $\Lambda\in\R$, and we fix a leaf $\Lf$ and $0<\vartheta<1$.
By Remark~\ref{rem:identification}, every cut of $\Lf$ is identified with a graph $\Psi_w$, Definition~\ref{def:graph}.
By Corollary~\ref{cor:bif-sphere}, every bifurcation radius $r$ satisfies $m\,\fa(r)=\lambda_j$ for some integer $j\geq1$, where $\lambda_j=j(j+m-1)$, and the converse holds when $\fa'(r)\neq0$.
The following result provides the solutions of these equations, where we put $d_j:=\frac{\lambda_j}{m}-1=\frac{(j-1)(j+m)}{m}$.

\begin{lemma}\label{lem:radii}
Let $\Fcal$ be given by Equation~\eqref{eq:RN} with $\Mass>0$ and $q\neq0$.
For every integer $j\geq1$, the equation $m\,\fa(r)=\lambda_j$ has exactly one solution $r_j\in(0,\infty)$, which is given by
\begin{equation}\label{eq:rj}
r_j^{\,m-1}=\frac{2\,m\,q^2}{(m+1)\,\Mass+\sqrt{(m+1)^2\,\Mass^2+4\,m\,q^2\,d_j}}.
\end{equation}
Moreover, $\fa'(r_j)<0$, the sequence $(r_j)_{j\geq1}$ decreases strictly to $0$, and $r_1$ is given by Equation~\eqref{eq:r1}.
\end{lemma}
\begin{proof}
With $R:=r^{m-1}$, Equation~\eqref{eq:a-RN} shows that $m\,\fa(r)=\lambda_j$ is equivalent to
\begin{equation}\label{eq:quadratic}
d_j\,R^2+(m+1)\,\Mass\,R-m\,q^2=0.
\end{equation}
Since $0=d_1<d_2<\cdots$ and $\Mass>0$, its left-hand side is strictly increasing in $R>0$, and a direct computation shows that it vanishes at the right-hand side $R_j>0$ of Equation~\eqref{eq:rj}.
This expression is strictly decreasing in $d_j$ and tends to $0$ as $j\to\infty$, since $d_j\to\infty$, and it agrees with Equation~\eqref{eq:r1} for $j=1$.
Finally, eliminating $q^2$ in $\fa'(r)=(m-1)\,r^{-1}\bigl((m+1)\,\Mass\,R^{-1}-2\,m\,q^2R^{-2}\bigr)$ by means of Equation~\eqref{eq:quadratic}, we get $\fa'(r_j)=-(m-1)\,r_j^{-1}\bigl(2\,d_j+(m+1)\,\Mass\,R_j^{-1}\bigr)<0$.
\end{proof}

With $\zeta(x)=x_{m+1}$ and the polynomials $\mathsf P_j$ of Proposition~\ref{prop:harmonics}(b), we have the following result.

\begin{theorem}\label{thm:existence}
Let $\tM=B\times_r\Sph^m$, where $\Fcal$ is given by Equation~\eqref{eq:RN} with $\Mass>0$ and $q\neq0$.

\textup{(a)} The bifurcation radii are the numbers $r_j$, $j\geq1$, of Lemma~\ref{lem:radii}.

\textup{(b)} For every $j\geq1$, the conclusions of Theorem~\ref{thm:bifurcation} hold for $r_0=r_j$, $\Gamma=O(m)$ and $Y_*=\mathsf P_j\circ\zeta$, where $s_0$ and the rotationally invariant functions $w_s$ can be chosen independent of $\Lambda$.

\textup{(c)} No PMC cut of $\Lf$ which is not a slice is totally umbilical or has constant scalar curvature $S^g$.
\end{theorem}
\begin{proof}
By Lemma~\ref{lem:radii}, the equation $m\,\fa(r_0)=\lambda_j$ holds if and only if $r_0=r_j$, and $\fa'(r_j)\neq0$.
Hence Corollary~\ref{cor:bif-sphere} gives (a), and also (b) for each $\Lambda$.
Recall from Section~\ref{sec:pmc} that $P(\tau)-\tau^2=-2\,\Mass\,\tau^{m+1}+q^2\tau^{2m}-\frac{2\Lambda}{m(m+1)}$.
Hence, by Corollary~\ref{cor:PDE}, the functions $w$ such that $\Psi_w$ is PMC do not depend on $\Lambda$.
Since the conclusions of Theorem~\ref{thm:bifurcation} only involve these functions and $r_j$, the same $s_0$, the same functions $w_s$ and the same number $\varepsilon$ in its assertion (c) are valid for every $\Lambda$.
For (c), let $\Psi_w$ be a PMC cut with $Q=C$ which is not a slice.
Then $w(\Sph^m)$ is an interval which does not reduce to a point, on which the polynomial $P(\tau)-\tau^2$ is not constant since $\Mass>0$ and $m+1\neq2m$.
Thus, the function $P(w)-w^2$ is not constant, and neither is the scalar curvature $S^g=m(m-1)\bigl(C+w^2-P(w)\bigr)$ of $g$, which is Equation~\eqref{eq:prescribed-scalar} for $S^h=m(m-1)$ in terms of $w$.
If $\Psi_w$ is totally umbilical, then $w=c_0+u$ with $u:=\langle\mathbf b,x\rangle$ by Proposition~\ref{prop:umbilical}, and the formulas $\|Du\|_h^2=\|\mathbf b\|^2-u^2$ and $\Delta_hu=-m\,u$ in the proof of Corollary~\ref{cor:rigidity-cases} give $\frac2m\,w\,\Delta_hw-\|Dw\|_h^2=c_0^2-\|\mathbf b\|^2-w^2$.
Then Equation~\eqref{eq:master} reads $C=c_0^2-\|\mathbf b\|^2+P(w)-w^2$, which is a contradiction.
\end{proof}

\begin{definition}\label{def:family}
For $j\geq1$, the cuts $\Psi_{w_s}$ of Theorem~\ref{thm:existence}(b), which we fix independent of $\Lambda$, are called the \emph{family of PMC cuts through the slice of radius} $r_j$.
The constant squared length of the mean curvature vector field of $\Psi_{w_s}$ is denoted by $Q_s$, and it is a smooth function of $s$ by Equation~\eqref{eq:master} and Theorem~\ref{thm:bifurcation}(a).
The subscript of $Q_s$ is the parameter, as in Definition~\ref{def:variation}, unlike that of $\Psi_{w_s}$.
\end{definition}

\begin{remark}\label{rem:sharp}
Theorem~\ref{thm:existence} shows that the bound $r_1$ of Corollary~\ref{cor:rigidity-cases}(b) cannot be lowered, that the null convergence condition cannot replace the assumption $\fa(v)\leq k$ of Theorem~\ref{thm:rigidity}, and that the squared length of the mean curvature vector field does not determine the PMC graphs close to a slice.
First, for $j=1$ the cuts $\Psi_{w_s}$ with $s\neq0$ are not slices, and their functions $v$ tend uniformly to $r_1$ as $s\to0$.
Hence $v\geq r_1$ cannot be weakened to $v\geq r_1-\varepsilon$ with $\varepsilon>0$ in Corollary~\ref{cor:rigidity-cases}(b).
Second, these cuts are not totally umbilical, and then the null convergence condition, which holds by Remark~\ref{rem:NCC}, cannot replace $\fa(v)\leq k$ in Theorem~\ref{thm:rigidity}.
Third, for $j\geq1$, the mean curvature vector field of the slice of radius $1/\tau$ has squared length $P(\tau)$, and $P'(1/r_j)=2\,\lambda_j/(m\,r_j)\neq0$ by Equation~\eqref{eq:a-identities}.
Since $Q_s\to P(1/r_j)$ as $s\to0$ by Equation~\eqref{eq:master}, for $s\neq0$ small the mean curvature vector field of some slice of radius near $r_j$ also has squared length $Q_s$.
Hence, even for $\|w-1/r_j\|_{2,\vartheta}$ small, this squared length does not determine a PMC graph $\Psi_w$ up to isometries of $\tM$, since only the slice is totally umbilical.
\end{remark}

If $\Lambda=0$ and $0<q^2<\Mass^2$, then $\Fcal$ has exactly two zeros $r_-<r_+$, given by $r_\pm^{\,m-1}:=\Mass\pm\sqrt{\Mass^2-q^2}$, with $\Fcal<0$ on $(r_-,r_+)$ and $\Fcal>0$ on $(0,r_-)$.
The following result provides the causal character of $\HH$ on the families of Definition~\ref{def:family}, where trapped means that $\HH$ is timelike at every point, Definition~\ref{def:trapped}.

\begin{proposition}\label{prop:causal}
Let $\tM=B\times_r\Sph^m$, where $\Fcal$ is given by Equation~\eqref{eq:RN} with $\Mass>0$ and $q\neq0$, and let $\{\Psi_{w_s}\}$ be the family of PMC cuts through the slice of radius $r_j$, where $j\geq1$.

\textup{(a)} We have $Q_s\to\Fcal(r_j)/r_j^2$ as $s\to0$.
Hence, for $|s|$ small, the cuts $\Psi_{w_s}$ are trapped if $\Fcal(r_j)<0$, and $\HH$ is spacelike on them if $\Fcal(r_j)>0$.

\textup{(b)} Assume $\Lambda=0$ and $0<q^2<\Mass^2$, let $r_-<r_+$ be the zeros of $\Fcal$ and put $\beta_j:=\frac{(m-1)(m+1+2\,d_j)}{(m+d_j)^2}$, where $d_j=\frac{(j-1)(j+m)}{m}$.
Then $\frac{m^2-1}{m^2}=\beta_1>\beta_2>\cdots$, $\beta_j\to0$ as $j\to\infty$, and $r_-<r_j<r_+$ (resp.\ $r_j=r_-$, $r_j<r_-$) if and only if $q^2<\beta_j\,\Mass^2$ (resp.\ $q^2=\beta_j\,\Mass^2$, $q^2>\beta_j\,\Mass^2$).
Consequently, for $|s|$ small, the cuts $\Psi_{w_s}$ are trapped when $q^2<\beta_j\,\Mass^2$, and $\HH$ is spacelike on them when $q^2>\beta_j\,\Mass^2$.
The last inequality holds for all but finitely many $j$.
\end{proposition}
\begin{proof}
Assertion (a) follows from Equation~\eqref{eq:master} and Corollary~\ref{cor:PMC-Q}(a), since $w_s\to1/r_j$ in $C^{2,\vartheta}(\Sph^m)$ as $s\to0$, Lemma~\ref{lem:holder-basic}(a), and $P(1/r_j)=\Fcal(r_j)/r_j^2$.
For (b), we put $R_j:=r_j^{m-1}$ and $\widehat R_j:=\frac{(m-1)\,\Mass}{m+d_j}$.
Since $\Lambda=0$, eliminating $q^2$ in Equation~\eqref{eq:RN} by means of Equation~\eqref{eq:quadratic}, we get
\begin{equation}\label{eq:F-rj}
\Fcal(r_j)=\frac1m\Bigl(m+d_j-\frac{(m-1)\,\Mass}{R_j}\Bigr).
\end{equation}
Hence $\Fcal(r_j)$ has the sign of $R_j-\widehat R_j$.
The left-hand side of Equation~\eqref{eq:quadratic} is strictly increasing in $R>0$, vanishes at $R_j$ and takes the value $m\,(\beta_j\,\Mass^2-q^2)$ at $\widehat R_j$.
Therefore, $R_j-\widehat R_j$ has the sign of $q^2-\beta_j\,\Mass^2$.
Moreover, Lemma~\ref{lem:radii} and $q^2<\Mass^2$ give $R_j\leq R_1=\frac{m\,q^2}{(m+1)\,\Mass}<\Mass<r_+^{\,m-1}$, that is, $r_j<r_+$.
Hence the equivalences follow from the sign of $\Fcal$ on $(0,r_+)$, and the assertion on the cuts from (a).
Finally, the function $\beta(d):=\frac{(m-1)(m+1+2d)}{(m+d)^2}$ satisfies $\beta'(d)=-\frac{2(m-1)(d+1)}{(m+d)^3}<0$ for $d\geq0$ and $\beta(d)\to0$ as $d\to\infty$, which gives the assertions on $\beta_j=\beta(d_j)$, the last one since $q\neq0$.
\end{proof}
\section{The family of PMC cuts through the slice of radius \texorpdfstring{\boldmath$r_1$}{r\_1}}\label{sec:first-family}

Throughout this section, $\tM=B\times_r\Sph^m$ and $\Fcal$ is given by Equation~\eqref{eq:RN} with $\Mass>0$ and $q\neq0$, as in Section~\ref{sec:family}.
Recall that $r_1$ is the largest bifurcation radius, that $\fa(r_1)=1$, and that the family of PMC cuts through the slice of radius $r_1$, Definition~\ref{def:family}, consists of the rotationally invariant graphs $\Psi_{w_s}$, $|s|<s_0$, given by Theorem~\ref{thm:bifurcation} for $r_0=r_1$ and $Y_*=\zeta$.
We study the PMC cuts near this slice.
Recall also from Definition~\ref{def:zeta} and Proposition~\ref{prop:harmonics} that $\zeta(x)=x_{m+1}$ for $x\in\Sph^m\subset\R^{m+1}$, that the rotationally invariant functions on $\Sph^m$ are those of the form $f\circ\zeta$, and that $E_j$ denotes the eigenspace of the eigenvalue $\lambda_j=j(j+m-1)$ of $-\Delta_h$, with $E_1=\{\langle\mathbf b,x\rangle:\mathbf b\in\R^{m+1}\}$.

We put $p_1:=1/r_1$ and $\chi:=\Mass\,p_1^{\,m-1}>0$, so that $\chi=\frac{(m+1)\,\Mass^2}{m\,q^2}$ and $q^2\,p_1^{\,2m-2}=\frac{m+1}{m}\,\chi$, since $r_1^{\,m-1}=\frac{m\,q^2}{(m+1)\,\Mass}$ by Equation~\eqref{eq:r1}.
By Theorem~\ref{thm:bifurcation}(a) and~(b), we have $w_s=p(s)+s\,\zeta+s\,z_s$, where $p(s)$ is the mean value of $w_s$ and the rotationally invariant function $z_s$ has zero mean value and is $L^2(h)$-orthogonal to $\zeta$.
Since $\zeta\in E_1$ has zero mean value and the mean value of $\zeta^2$, Equation~\eqref{eq:mean-value}, is $\avg_{\Sph^m}\zeta^2\,d\mu_h=\frac{1}{m+1}$ by Proposition~\ref{prop:harmonics}(c), we get
\begin{equation}\label{eq:s}
s=(m+1)\avg_{\Sph^m}w_s\,\zeta\,d\mu_h.
\end{equation}
We write $Y_2:=\mathsf P_2\circ\zeta=\zeta^2-\frac{1}{m+1}$, which belongs to $E_2$ by Proposition~\ref{prop:harmonics}(b), that is, \mbox{$\Delta_hY_2=-2(m+1)\,Y_2$}.
The area of $\Psi_{w_s}$, Equation~\eqref{eq:area}, is denoted by $\mathcal A(s):=\int_{\Sph^m}w_s^{-m}\,d\mu_h$.
Since $s\mapsto w_s$ is a smooth map into $C^{2,\vartheta}(\Sph^m)$, the functions $p(s)$ and, by Proposition~\ref{prop:holder}(c), $\mathcal A(s)$ are smooth, and so is $Q_s$, Definition~\ref{def:family}.
Finally, let $\gamma_0$ be the isometry of $\Sph^m$ given by $\gamma_0(x_1,\dots,x_m,x_{m+1}):=(x_1,\dots,x_m,-x_{m+1})$, so that $\zeta\circ\gamma_0=-\zeta$.
The following result provides $w_s$, $Q_s$ and $\mathcal A(s)$ up to second order in $s$, where $O(s^n)$ is as in Subsection~\ref{app:calculus}.

\begin{theorem}\label{thm:expansion}
Let $\tM=B\times_r\Sph^m$, where $\Fcal$ is given by Equation~\eqref{eq:RN} with $\Mass>0$ and $q\neq0$, and let $\{\Psi_{w_s}\}$ be the family of PMC cuts through the slice of radius $r_1$, Definition~\ref{def:family}.

\textup{(a)} After reducing $s_0$, we have $w_{-s}=w_s\circ\gamma_0$ for $|s|<s_0$.
Consequently, $p(s)$, $Q_s$ and $\mathcal A(s)$ are even functions of $s$.

\textup{(b)} We have $w_s=p_1+s\,\zeta+s^2\,(a_2+b_2\,Y_2)+O(s^3)$ in $C^{2,\vartheta}(\Sph^m)$, where
\begin{equation}\label{eq:a2b2}
a_2:=-\frac{2\,\chi\,m^2(m-1)+m^2-4}{2\,p_1\,(m+2)(m+3)},\qquad b_2:=\frac{\chi\,m\,(m^2-1)}{2\,p_1\,(m+2)}.
\end{equation}

\textup{(c)} We have $Q_s=\Fcal(r_1)/r_1^2+c_2\,s^2+O(s^4)$ and $\mathcal A(s)=\mathcal A(0)\,\bigl(1+\mathcal A_2\,s^2+O(s^4)\bigr)$, where
\begin{equation}\label{eq:c2A2}
c_2:=\frac{(m^2-1)(6-m)\chi-(2m+1)(m+2)}{(m+2)(m+3)},\quad\mathcal A_2:=\frac{m(2m+1)}{2p_1^2(m+3)}+\frac{\chi\,m^3(m-1)}{p_1^2(m+2)(m+3)}.
\end{equation}
Moreover, $\mathcal A_2>0$ and $m\,c_2+2\,p_1^2\,\mathcal A_2=m(m-1)\,\chi$.
\end{theorem}
\begin{proof}
We get (a) from Theorem~\ref{thm:bifurcation}(c), and (b), (c) from Taylor's formula for $w_s$ and Equation~\eqref{eq:master}.

Let $\varepsilon$ be the number of Theorem~\ref{thm:bifurcation}(c) for $r_0=r_1$ and $\Gamma=O(m)$, so that every rotationally invariant PMC graph $\Psi_w$ with $\|w-p_1\|_{2,\vartheta}<\varepsilon$ is a slice or one of the cuts $\Psi_{w_s}$, and let $K$ be the constant of Corollary~\ref{cor:invariant-norm}.
Since $w_s\to p_1$ in $C^{2,\vartheta}(\Sph^m)$ as $s\to0$, after reducing $s_0$ we have $\|w_s\circ\gamma_0-p_1\|_{2,\vartheta}\leq K\,\|w_s-p_1\|_{2,\vartheta}<\varepsilon$ for $|s|<s_0$.
Since $\zeta\circ\gamma_0=-\zeta$ and $\gamma_0$ is an isometry, $\Psi_{w_s\circ\gamma_0}$ is a rotationally invariant PMC graph whose mean curvature vector field has squared length $Q_s$, by Proposition~\ref{prop:harmonics}(b) and Corollary~\ref{cor:PDE}, and it is not a slice for $s\neq0$.
Hence Theorem~\ref{thm:bifurcation}(c) gives $w_s\circ\gamma_0=w_{s'}$ for some $s'$, and $s'=-s$ by Equation~\eqref{eq:s}, since $\gamma_0$ preserves $d\mu_h$.
Therefore, $w_{-s}=w_s\circ\gamma_0$, and then $p(s)$, $Q_s$ and $\mathcal A(s)$ are even.
Since they are smooth and $Q_0=\Fcal(r_1)/r_1^2$ by Corollary~\ref{cor:PMC-Q}(c), Lemma~\ref{lem:taylor} gives $p(s)=p_1+a_2\,s^2+O(s^4)$ and the first two formulas in (c) for some $a_2,c_2,\mathcal A_2\in\R$, which we now compute.

By Theorem~\ref{thm:bifurcation}(b) and Taylor's formula, Lemma~\ref{lem:taylor}, we have $z_s=s\,z_1+s^2z_2+O(s^3)$ in $C^{2,\vartheta}(\Sph^m)$, where $z_1$ and $z_2$ are rotationally invariant, have zero mean value and are $L^2(h)$-orthogonal to $\zeta$, since so is $z_s$ and these properties define a closed subspace.
Hence $w_s=p_1+s\,\zeta+s^2u_2+s^3z_2+O(s^4)$ with $u_2:=a_2+z_1$.
We substitute this formula in Equation~\eqref{eq:master}, that is, in $Q=P(w)+\frac2m\,w\,\Delta_hw-\|Dw\|_h^2$, whose left-hand side for $w=w_s$ is $Q_s=Q_0+c_2\,s^2+O(s^4)$.
Its right-hand side is a smooth map of $w$ into $C^{0,\vartheta}(\Sph^m)$ by Proposition~\ref{prop:holder}, and then both sides have the same terms in $s^2$ and $s^3$ in Taylor's formula.
Recall from Section~\ref{sec:pmc} that $P(\tau)=\tau^2-2\,\Mass\,\tau^{m+1}+q^2\tau^{2m}-\frac{2\Lambda}{m(m+1)}$.
Hence the relations for $\chi$ give $P'(p_1)=2\,p_1$, $P''(p_1)=2+2(m^2-1)\,\chi$ and $P'''(p_1)=2(m^2-1)(3m-2)\,\chi/p_1$.
Thus, the terms of first order in $w-p_1$ of the right-hand side are $L(w-p_1)$, where $L:=\frac{2p_1}{m}\,(\Delta_h+m)$, and $L\zeta=0$.
Since $\Delta_h\zeta=-m\,\zeta$ and $\|D\zeta\|_h^2=1-\zeta^2$ by Proposition~\ref{prop:harmonics}(c), the terms in $s^2$ give $L\,u_2+\frac12\,P''(p_1)\,\zeta^2+\frac2m\,\zeta\,\Delta_h\zeta-\|D\zeta\|_h^2=c_2$, that is, $L\,u_2+(m^2-1)\,\chi\,\zeta^2-1=c_2$.
Since $L\,u_2=2\,p_1a_2+L\,z_1$, taking mean values we get $c_2=2\,p_1a_2+(m-1)\,\chi-1$, and then $L\,z_1=-(m^2-1)\,\chi\,Y_2=L(b_2\,Y_2)$ for $b_2$ as in Equation~\eqref{eq:a2b2}, since $\Delta_hY_2=-2(m+1)\,Y_2$.
Thus, $z_1-b_2\,Y_2$ belongs to the kernel $E_1$ of $L$.
Since it is rotationally invariant and $L^2(h)$-orthogonal to $\zeta$, as are $z_1$ and $Y_2\in E_2$, it vanishes by Proposition~\ref{prop:harmonics}(b), that is, $u_2=a_2+b_2\,Y_2$.

Since $Q_s$ has no term in $s^3$, the terms in $s^3$ give $L\,z_2+N_3=0$, where $N_3:=P''(p_1)\,\zeta\,u_2+\frac2m\,\bigl(\zeta\,\Delta_hu_2+u_2\,\Delta_h\zeta\bigr)-2\,h(D\zeta,Du_2)+\frac16\,P'''(p_1)\,\zeta^3$.
By the divergence theorem, $\int_{\Sph^m}\zeta\,L\,z_2\,d\mu_h=\int_{\Sph^m}z_2\,L\zeta\,d\mu_h=0$, and then $N_3\,\zeta$ has zero mean value.
We have $\Delta_hu_2=-2(m+1)\,b_2\,Y_2$ and $h(D\zeta,Du_2)=2\,b_2\,\zeta\,(1-\zeta^2)$, and by Proposition~\ref{prop:harmonics}(c) the mean values of $\zeta^4$, $\zeta^2\,Y_2$ and $\zeta^2(1-\zeta^2)$ are $\frac{3}{(m+1)(m+3)}$, $\frac{2m}{(m+1)^2(m+3)}$ and $\frac{m}{(m+1)(m+3)}$.
Hence this condition multiplied by $m+1$ reads
\[
2(m^2-1)\,\chi\,a_2+\frac{4\,\bigl[\chi\,m(m-1)-(m+2)\bigr]}{m+3}\,b_2+\frac{(m^2-1)(3m-2)\,\chi}{p_1\,(m+3)}=0.
\]
Substituting $b_2$, we get $2\,p_1(m+2)(m+3)\,a_2=-2m\,\bigl[\chi\,m(m-1)-(m+2)\bigr]-(3m-2)(m+2)$, that is, Equation~\eqref{eq:a2b2}, which proves (b).
Now, since $u\mapsto u^{-m}$ is smooth by Proposition~\ref{prop:holder}(c), assertion (b) gives
$w_s^{-m}=p_1^{-m}\bigl[1-\frac{m}{p_1}\,s\,\zeta+s^2\bigl(\frac{m(m+1)}{2p_1^2}\,\zeta^2-\frac{m}{p_1}\,u_2\bigr)\bigr]+O(s^3)$, and integrating we get $\mathcal A_2=\frac{m}{2p_1^2}-\frac{m}{p_1}\,a_2$.
Substituting $a_2$ in this formula and in the above one for $c_2$, we obtain Equation~\eqref{eq:c2A2}, where $\mathcal A_2>0$, and these two formulas give $m\,c_2+2\,p_1^2\,\mathcal A_2=m(m-1)\,\chi$.
\end{proof}

\begin{remark}\label{rem:c2}
The sign of the number $c_2$ in Equation~\eqref{eq:c2A2}, which is the sign of $Q_s-Q_0$ for $s\neq0$ small when $c_2\neq0$, is described as follows.
If $m\geq6$, then $c_2<0$.
If $2\leq m\leq5$, then $c_2$ has the sign of $\chi-\chi_*(m)$, where $\chi_*(m):=\frac{(2m+1)(m+2)}{(m^2-1)(6-m)}$.
Hence $c_2=0$ if and only if $m\leq5$ and $\chi=\chi_*(m)$.
\end{remark}

From now on, $s_0$ is as in Theorem~\ref{thm:expansion}(a).
It does not depend on $\Lambda$, since the proof of that assertion only involves the functions $w_s$ and the number $\varepsilon$ of Theorem~\ref{thm:bifurcation}(c), which do not depend on $\Lambda$ by the proof of Theorem~\ref{thm:existence}.
A prime denotes the derivative with respect to $s$, and $g_s$, $J_s$ and $\mathscr I_s$ are the induced metric, the operator of Equation~\eqref{eq:J} and the quadratic form of Equation~\eqref{eq:I} of $\Psi_{w_s}$, so that $\mathscr I_s(\phi)=\int_{\Sph^m}\phi\,J_s\phi\,d\mu_{g_s}$.
The following result shows that these cuts are unstable for $s\neq0$ small, that is, $\mathscr I_s(\phi)<0$ for some $\phi\in C^{\infty}(\Sph^m)$ with $\int_{\Sph^m}\phi\,d\mu_{g_s}=0$, Definition~\ref{def:stable}.

\begin{theorem}\label{thm:instability}
Let $\tM=B\times_r\Sph^m$, where $\Fcal$ is given by Equation~\eqref{eq:RN} with $\Mass>0$ and $q\neq0$, and let $\{\Psi_{w_s}\}$ be the family of PMC cuts through the slice of radius $r_1$.
Then the functions
\[
\phi_s:=-m\,\frac{\partial_sw_s}{w_s}\qquad\text{and}\qquad\tilde\phi_s:=\phi_s-\frac{\mathcal A'(s)}{\mathcal A(s)}
\]
are smooth on $\Sph^m$ and satisfy $\int_{\Sph^m}\tilde\phi_s\,d\mu_{g_s}=0$ and $\mathscr I_s(\tilde\phi_s)=-4\,m^2(m-1)\,\chi\,\mathcal A(0)\,\mathcal A_2\,s^2+O(s^4)$.
In particular, the PMC cuts $\Psi_{w_s}$ are unstable for $s\neq0$ small.
\end{theorem}
\begin{proof}
We evaluate $\mathscr I_s$ on the velocity of the variation of $\Psi_{w_s}$ given by the family itself, corrected by a constant so that its integral with respect to $d\mu_{g_s}$ vanishes.
By Theorem~\ref{thm:bifurcation}(a), the function $(s,x)\mapsto w_s(x)$ is smooth.
Hence, for every $s$, the family $t\mapsto\Psi_{w_{s+t}}$ is a variation of $\Psi_{w_s}$, Definition~\ref{def:variation}, with $v_t=1/w_{s+t}$, whose velocity $\frac{m}{v_0}\,\partial_tv_t|_{t=0}$ is the smooth function $\phi_s$.
Then Lemma~\ref{lem:first-variation-area} gives $\int_{\Sph^m}\phi_s\,d\mu_{g_s}=\mathcal A'(s)$, that is, $\int_{\Sph^m}\tilde\phi_s\,d\mu_{g_s}=0$, and Proposition~\ref{prop:J} gives $J_s\phi_s=m^2\,Q'_s$, which is constant on $\Sph^m$.
Thus, $J_s\tilde\phi_s=m^2\,Q'_s-\frac{\mathcal A'(s)}{\mathcal A(s)}\,J_s1$ and, since $\int_{\Sph^m}\tilde\phi_s\,d\mu_{g_s}=0$, we get $\mathscr I_s(\tilde\phi_s)=-\frac{\mathcal A'(s)}{\mathcal A(s)}\int_{\Sph^m}\tilde\phi_s\,J_s1\,d\mu_{g_s}$.
Since $\int_{\Sph^m}\tilde\phi_s\,J_s1\,d\mu_{g_s}=\int_{\Sph^m}J_s\tilde\phi_s\,d\mu_{g_s}$ by the divergence theorem, we obtain
\begin{equation}\label{eq:exact-test}
\mathscr I_s(\tilde\phi_s)=-m^2\,\mathcal A'(s)\,Q'_s+\Bigl(\frac{\mathcal A'(s)}{\mathcal A(s)}\Bigr)^{2}\int_{\Sph^m}J_s1\,d\mu_{g_s}.
\end{equation}
By Equation~\eqref{eq:J}, the last integral is $-m\int_{\Sph^m}\bigl(2\,Q_s-w_s\,\Fcal'(1/w_s)\bigr)\,w_s^{-m}\,d\mu_h$, which is a smooth function of $s$ by Proposition~\ref{prop:holder}(c), is even by Theorem~\ref{thm:expansion}(a) and takes the value $-2\,m\,p_1^2\,\mathcal A(0)$ at $s=0$ by Equation~\eqref{eq:J-slice} and $\fa(r_1)=1$.
Hence the right-hand side of Equation~\eqref{eq:exact-test} is a smooth even function of $s$ which vanishes at $s=0$, and by Lemma~\ref{lem:taylor} it is $\frac{s^2}{2}$ times its second derivative at $s=0$ plus $O(s^4)$.
Since $\mathcal A'(0)=Q'_0=0$, $\mathcal A''(0)=2\,\mathcal A(0)\,\mathcal A_2$ and $Q''_0=2\,c_2$ by Theorem~\ref{thm:expansion}(c), the coefficient of $s^2$ is $-4\,m\,\mathcal A(0)\,\mathcal A_2\,\bigl(m\,c_2+2\,p_1^2\,\mathcal A_2\bigr)=-4\,m^2(m-1)\,\chi\,\mathcal A(0)\,\mathcal A_2<0$.
\end{proof}

Let $s\neq0$ be small.
By Lemma~\ref{lem:first-variation-area} and Proposition~\ref{prop:energy}, $\tilde\phi_s$ is the velocity of an area-preserving variation of $\Psi_{w_s}$ along which the first derivative of the functional $\mathcal E$ of Equation~\eqref{eq:energy} vanishes at $t=0$ and the second one is $\frac{1}{m^2}\,\mathscr I_s(\tilde\phi_s)<0$.
Hence $\Psi_{w_s}$ does not minimize $\mathcal E$ among the cuts with the same area.
Moreover, since $\mathcal A_2>0$, the slice with this area has radius greater than $r_1$, and it is strictly stable by Example~\ref{ex:slices-RN}.

\begin{remark}\label{rem:higher}
The cuts $\Psi_{w_s}$ of the family of PMC cuts through the slice of radius $r_j$, $j\geq2$, are also unstable for $s\neq0$ small, as we now show.
Let $g_s$ and $\mathscr I_s$ now be the induced metric and the quadratic form of Equation~\eqref{eq:I} of these cuts, $Y\neq0$ a function of $E_1$ and $\bar Y_s$ its mean value with respect to $d\mu_{g_s}$.
Since $\bar Y_0=0$, Equation~\eqref{eq:J-slice} and $m\,\fa(r_j)=\lambda_j>m$ give $\mathscr I_0(Y)=\frac{2}{r_j^2}\,(m-\lambda_j)\int_{\Sph^m}Y^2\,d\mu_{g_0}<0$.
Since $(s,x)\mapsto w_s(x)$ and $s\mapsto Q_s$ are smooth by Theorem~\ref{thm:bifurcation}(a) and Definition~\ref{def:family}, Equations~\eqref{eq:J} and~\eqref{eq:I} show that $\mathscr I_s(Y-\bar Y_s)$ is continuous in $s$, and then it is negative for $|s|$ small.
\end{remark}

The following result describes all the PMC cuts of $\Lf$ near the slice of radius $r_1$, with no symmetry assumed.
Here $O(m+1)$ is the group of the linear isometries of $\R^{m+1}$, restricted to $\Sph^m$.

\begin{theorem}\label{thm:classification}
Let $\tM=B\times_r\Sph^m$, where $\Fcal$ is given by Equation~\eqref{eq:RN} with $\Mass>0$ and $q\neq0$, and let $\{\Psi_{w_s}\}$ be the family of PMC cuts through the slice of radius $r_1$.
Then there is $\varepsilon>0$ such that every PMC graph $\Psi_w$ of $\Lf$ with $\|w-1/r_1\|_{2,\vartheta}<\varepsilon$ is either a slice or satisfies $w=w_s\circ R$ for some $R\in O(m+1)$ and some $s\in(0,s_0)$ with $s\leq(m+1)\sup_{\Sph^m}|w-1/r_1|$.
In the second case, we have $\Psi_w=(\mathrm{id}_B\times R^{-1})\circ\Psi_{w_s}\circ R$, where $\mathrm{id}_B\times R^{-1}$ is an isometry of $\tM$ which preserves $\Lf$, and the cut $\Psi_w$ is unstable and its mean curvature vector field has squared length $Q_s$.
\end{theorem}
\begin{proof}
We show that a PMC graph near the slice of radius $r_1$ which is not a slice becomes rotationally invariant after composition with some $R\in O(m+1)$, so that Theorem~\ref{thm:bifurcation}(c) applies.

Let $\mathscr G\colon\mathscr U\to\mathscr Y$ be the map of Equation~\eqref{eq:G} for the trivial group, where $\mathscr X$ and $\mathscr Y$ consist of the functions of $C^{2,\vartheta}(\Sph^m)$ and $C^{0,\vartheta}(\Sph^m)$ with zero mean value, and let $\mathscr X^{\perp}$ and $\mathscr Y^{\perp}$ be their closed subspaces of functions $L^2(h)$-orthogonal to $E_1$.
On $\mathscr X^{\perp}$ we use the norm $\|u\|_*=\|\Delta_hu-u\|_{0,\vartheta}$, which is equivalent to $\|\cdot\|_{2,\vartheta}$, Corollary~\ref{cor:invariant-norm}.
For $f\in C^{0}(\Sph^m)$ we put $\mathbf b_f:=(m+1)\avg_{\Sph^m}f\,x\,d\mu_h\in\R^{m+1}$ and $\Pi^{\perp}f:=f-\langle\mathbf b_f,x\rangle$.
Since the mean values of $x_i^2$ and of $x_i\,x_j$, $i\neq j$, are $\frac{1}{m+1}$ and $0$ by Proposition~\ref{prop:harmonics}(c) and the invariance of $d\mu_h$ under isometries, $\Pi^{\perp}f$ is $L^2(h)$-orthogonal to $E_1=\{\langle\mathbf b,x\rangle:\mathbf b\in\R^{m+1}\}$.
For every $R\in O(m+1)$, we have $\langle\mathbf b,x\rangle\circ R=\langle R^{-1}\mathbf b,x\rangle$, $\Pi^{\perp}(f\circ R)=(\Pi^{\perp}f)\circ R$, $\|u\circ R\|_*=\|u\|_*$ and, as in Section~\ref{sec:bifurcation}, $\mathscr G(p,y\circ R)=\mathscr G(p,y)\circ R$.
We consider the smooth map $H(p,\mathbf b,\omega):=\Pi^{\perp}\mathscr G(p,\langle\mathbf b,x\rangle+\omega)\in\mathscr Y^{\perp}$, defined for $(p,\mathbf b,\omega)\in\R\times\R^{m+1}\times\mathscr X^{\perp}$ with $(p,\langle\mathbf b,x\rangle+\omega)\in\mathscr U$, which satisfies $H(p,0,0)=0$ and $H(p,R^{-1}\mathbf b,\omega\circ R)=H(p,\mathbf b,\omega)\circ R$.
By Equation~\eqref{eq:range} for $c=m=\lambda_1$, the map $\Delta_h+m$ sends $\mathscr X$ onto $\mathscr Y^{\perp}$ with kernel $E_1=E(m)$, and then it restricts to an isomorphism from $\mathscr X^{\perp}$ onto $\mathscr Y^{\perp}$.
By Equation~\eqref{eq:dG} and $\fa(r_1)=1$, this restriction multiplied by $\frac{2p_1}{m}$ is the partial differential of $H$ with respect to $\omega$ at $(p_1,0,0)$.
Hence Theorem~\ref{thm:IFT} applies to $H$ at $(p_1,0,0)$.
We replace the neighborhood $V_0$ of Theorem~\ref{thm:IFT} by a ball $\|\omega\|_*<\varepsilon_1$ contained in it, and $U_0$ by a smaller neighborhood which the map $\varphi$ of that theorem sends into this ball.
Then we get $\delta>0$ and a smooth map $(p,\mathbf b)\mapsto\omega(p,\mathbf b)\in\mathscr X^{\perp}$, defined for $|p-p_1|<\delta$ and $\|\mathbf b\|<\delta$, such that $\omega(p,\mathbf b)$ is the unique zero $\omega$ of $H(p,\mathbf b,\cdot\,)$ with $\|\omega\|_*<\varepsilon_1$.
By this uniqueness, we get $\omega(p,0)=0$ and $\omega(p,R^{-1}\mathbf b)=\omega(p,\mathbf b)\circ R$ for every $R\in O(m+1)$.
In particular, $\omega(p,t\,e_{m+1})$ is rotationally invariant for $|t|<\delta$.

Now let $\Psi_w$ be a PMC graph and put $p:=\avg_{\Sph^m}w\,d\mu_h$, $y:=w-p$, $\mathbf b:=\mathbf b_w$ and $\omega:=\Pi^{\perp}y\in\mathscr X^{\perp}$, so that $w=p+\langle\mathbf b,x\rangle+\omega$ and $\|\mathbf b\|\leq(m+1)\sup_{\Sph^m}|w-p_1|$.
Since $p-p_1$, $\mathbf b$ and $\omega$ depend linearly and continuously on $w-p_1$, there is $\varepsilon>0$ such that $\|w-p_1\|_{2,\vartheta}<\varepsilon$ implies $|p-p_1|<\delta$, $\|\mathbf b\|<\min\{\delta,s_0\}$ and $\|\omega\|_*<\varepsilon_1$.
In this case, since $\Psi_w$ is PMC, we have $\mathscr G(p,y)=0$ as in Section~\ref{sec:bifurcation}, and then $H(p,\mathbf b,\omega)=0$ and $\omega=\omega(p,\mathbf b)$.
If $\mathbf b=0$, then $\omega=0$ and $\Psi_w$ is a slice.
Otherwise, let $R\in O(m+1)$ with $R\,\mathbf b=\|\mathbf b\|\,e_{m+1}$.
Then $\tilde w:=w\circ R^{-1}=p+\|\mathbf b\|\,\zeta+\omega(p,\|\mathbf b\|\,e_{m+1})$ is rotationally invariant and not constant, $\Psi_{\tilde w}$ is a PMC graph and $\|\tilde w-p_1\|_{2,\vartheta}\leq K\,\|w-p_1\|_{2,\vartheta}$ by Corollary~\ref{cor:invariant-norm}.
After reducing $\varepsilon$, Theorem~\ref{thm:bifurcation}(c) gives $\tilde w=w_s$ for some $s$ in the interval of that theorem, where Equation~\eqref{eq:s} holds, and then $s=\|\mathbf b\|\in(0,s_0)$.
Hence $w=w_s\circ R$ with $s=\|\mathbf b\|\leq(m+1)\sup_{\Sph^m}|w-p_1|<(m+1)\,\varepsilon$, Lemma~\ref{lem:holder-basic}(a), and the formula for $\Psi_w$ follows from Definition~\ref{def:graph}.
The induced metric and the function $v$ of $\Psi_{w_s\circ R}$ are the pullbacks by $R$ of those of $\Psi_{w_s}$.
Hence the mean curvature vector field of $\Psi_{w_s\circ R}$ has squared length $Q_s$ and, by Equation~\eqref{eq:J}, this cut is unstable if and only if so is $\Psi_{w_s}$.
After reducing $\varepsilon$ once more, Theorem~\ref{thm:instability} shows that $\Psi_w$ is unstable.
\end{proof}

We end with the case $q^2=\beta_1\,\Mass^2$ of Proposition~\ref{prop:causal}(b), where $\Fcal(r_1)=0$.

\begin{corollary}\label{cor:critical}
Let $\tM=B\times_r\Sph^m$, where $\Fcal$ is given by Equation~\eqref{eq:RN} with $\Mass>0$, $\Lambda=0$ and $q^2=\frac{m^2-1}{m^2}\,\Mass^2$, and let $\{\Psi_{w_s}\}$ be the family of PMC cuts through the slice of radius $r_1$.
Then $\Fcal(r_1)=0$ and
\begin{equation}\label{eq:critical-Q}
Q_s=-\frac{m^3-3m^2-m+2}{(m+2)(m+3)}\,s^2+O(s^4).
\end{equation}
Hence, for $s\neq0$ small, $\HH$ is spacelike on $\Psi_{w_s}$ if $m\in\{2,3\}$, whereas $\Psi_{w_s}$ is trapped if $m\geq4$, and in both cases the function $v$ of $\Psi_{w_s}$ satisfies $\min v<r_1<\max v$.
\end{corollary}
\begin{proof}
By Proposition~\ref{prop:causal}(b) for $j=1$, we have $r_1=r_-$, the smaller zero of $\Fcal$, and then $\Fcal(r_1)=0$.
Since $\chi=\frac{(m+1)\,\Mass^2}{m\,q^2}=\frac{m}{m-1}$, Theorem~\ref{thm:expansion}(c) gives Equation~\eqref{eq:critical-Q}.
The number $m^3-3m^2-m+2=m^2(m-3)-(m-2)$ is $-4$ for $m=2$, $-1$ for $m=3$ and positive for $m\geq4$, and the assertions on $\HH$ follow from Corollary~\ref{cor:PMC-Q}(a).
Finally, Theorem~\ref{thm:expansion}(b) gives $w_s=p_1+s\,\zeta+O(s^2)$ uniformly on $\Sph^m$, Lemma~\ref{lem:holder-basic}(a), and $\zeta=\pm1$ at the points $\pm e_{m+1}$.
Hence $w_s-p_1$ changes sign for $s\neq0$ small.
\end{proof}

In Corollary~\ref{cor:critical}, since $\Fcal$ changes sign from positive to negative at $r_1=r_-$, Section~\ref{sec:family}, the slices of radius $r$ near $r_1$ are trapped for $r>r_1$, and $\HH$ is spacelike on them for $r<r_1$, Corollary~\ref{cor:PMC-Q}, whereas $v$ takes values on both sides of $r_1$ on the cuts $\Psi_{w_s}$ with $s\neq0$ small.

\begin{example}\label{ex:numbers}
Let $m=2$, $\Mass=1$, $q^2=\frac12$ and $\Lambda=0$.
Then $r_\pm=1\pm\frac{1}{\sqrt2}$, $r_1=\frac13$, $p_1=3$ and $\chi=3$, so that $r_-<r_1<r_+$, and Theorem~\ref{thm:expansion} gives $w_s=3+s\,\zeta+s^2\,\bigl(-\frac15+\frac34\,Y_2\bigr)+O(s^3)$, $Q_s=-\frac92+\frac45\,s^2+O(s^4)$ and $\mathcal A_2=\frac{11}{45}$.
For $s\neq0$ small, the cuts $\Psi_{w_s}$ are trapped and unstable PMC cuts which are not totally umbilical, by Proposition~\ref{prop:causal} and Theorems~\ref{thm:instability} and~\ref{thm:existence}(c).
\end{example}
\section{Marginally trapped cuts}\label{sec:MT}

By Corollary~\ref{cor:PMC-Q}, a cut of $\Lf$ is marginally trapped, Definition~\ref{def:trapped}, if and only if $\|\HH\|^2=0$, and then it is PMC.
We show that every PMC cut of $\Lf$ is marginally trapped for another metric on $B\times F$.

For $C\in\R$, let $\tg_C$ be the metric obtained by replacing $\Fcal$ with $\Fcal_C(r):=\Fcal(r)-C\,r^2$ in Equation~\eqref{eq:gB}, that is, $\tg_C=\tg+C\,r^2\,d\sigma^2$, and let a subscript or superscript $C$ denote the objects of $\tg_C$.
Since $d\sigma$ vanishes on the tangent spaces of $\Lf$, a map $\Psi\colon M\to\Lf$ is a spacelike immersion for $\tg$ if and only if it is so for $\tg_C$, with the same induced metric $g$.
Since $v$ and $h$ do not depend on $\Fcal$ and the function $P(\tau)=\tau^2\,\Fcal(1/\tau)$ of Equation~\eqref{eq:master} for $\Fcal_C$ is $P-C$, this equation gives $\|\HH^C\|^2=\|\HH\|^2-C$, and Equation~\eqref{eq:a} gives $\fa_C=\fa$.
In the operator $J\phi=-2\,\Delta\phi-m\bigl(2\,Q-\frac{\Fcal'(v)}{v}\bigr)\phi$ of Equation~\eqref{eq:J}, $\Delta$ is the Laplacian of $g$ and both $2\,Q$ and $\Fcal'(v)/v$ decrease by $2\,C$.
Hence Corollary~\ref{cor:PMC-Q}, Equation~\eqref{eq:I} and Definition~\ref{def:stable} give the following result.

\begin{lemma}\label{lem:shift}
Let $\Psi\colon M\to\Lf$ be a cut in $\tM=B\times_rF$ and $C\in\R$.
Then $\|\HH^C\|^2=\|\HH\|^2-C$, $\fa_C=\fa$ and $J^C=J$ for the operator $J$ of Equation~\eqref{eq:J}.
Moreover, the following assertions hold.

\textup{(a)} The cut $\Psi$ is PMC for $\tg$ with $\|\HH\|^2=C$ if and only if it is marginally trapped for $\tg_C$.

\textup{(b)} The cut $\Psi$ is PMC for $\tg$ if and only if it is PMC for $\tg_C$.
In this case, it is stable for $\tg$ if and only if it is stable for $\tg_C$.

\textup{(c)} If $\Fcal$ is given by Equation~\eqref{eq:RN}, then so is $\Fcal_C$, with $\Lambda+\frac{m(m+1)}{2}\,C$ instead of $\Lambda$.
\end{lemma}

From now on, $F=\Sph^m$ and the numbers $\Mass>0$ and $q\neq0$ are fixed, as in Section~\ref{sec:family}, whereas $\Lambda$ varies.
For every $\Lambda\in\R$, we write $\tM_\Lambda$ for the spacetime $B\times_r\Sph^m$ whose function $\Fcal$ is given by Equation~\eqref{eq:RN} with this value of $\Lambda$.
We also write $\Fcal^0$ for the function $\Fcal$ of $\tM_0$, that is, $\Fcal^0(r)=1-\frac{2\Mass}{r^{m-1}}+\frac{q^2}{r^{2m-2}}$, so that the function $\Fcal$ of $\tM_\Lambda$ is $\Fcal^0(r)-\frac{2\Lambda}{m(m+1)}\,r^2$.
In other words, the metric of $\tM_\Lambda$ is the metric $\tg_C$ defined above from the metric $\tg$ of $\tM_0$, with $C=\frac{2\Lambda}{m(m+1)}$.
For $j\geq1$, let $\{\Psi_{w_s}\}$ be the family of PMC cuts through the slice of radius $r_j$, Definition~\ref{def:family}, which does not depend on $\Lambda$, and let $Q_s^0$ be the squared length of the mean curvature vector field of $\Psi_{w_s}$ in $\tM_0$.
By Lemma~\ref{lem:shift}, the corresponding squared length in $\tM_\Lambda$ is $Q_s^0-\frac{2\Lambda}{m(m+1)}$, and Corollary~\ref{cor:PMC-Q}(a), Theorem~\ref{thm:existence}(c) and Proposition~\ref{prop:causal}(a) give the following result.

\begin{proposition}\label{prop:MT-existence}
Let $\Mass>0$, $q\neq0$ and $j\geq1$, and let $\{\Psi_{w_s}\}$ be the family of PMC cuts through the slice of radius $r_j$.
Then $\Psi_{w_s}$ is marginally trapped in $\tM_\Lambda$ if and only if $\Lambda=\Lambda_s:=\frac{m(m+1)}{2}\,Q_s^{0}$.
In particular, $\Psi_{w_s}$ is marginally trapped and not totally umbilical in $\tM_{\Lambda_s}$ for $0<|s|<s_0$, and $\Lambda_s\to\frac{m(m+1)}{2}\,\Fcal^0(r_j)/r_j^2$ as $s\to0$.
\end{proposition}

Recall that the coefficient $c_2$ of $s^2$ in the formula for $Q_s$ of Theorem~\ref{thm:expansion}(c) depends only on $m$ and $\chi=\frac{(m+1)\,\Mass^2}{m\,q^2}$, Equation~\eqref{eq:c2A2}, and then not on $\Lambda$.
The following result describes the marginally trapped cuts near the slice of radius $r_1$ when $\Lambda$ varies.

\begin{theorem}\label{thm:MT}
Let $\Mass>0$ and $q\neq0$, let $\{\Psi_{w_s}\}$ be the family of PMC cuts through the slice of radius $r_1$, put $\Lambda_*:=\frac{m(m+1)}{2}\,\Fcal^0(r_1)/r_1^2$, which is the limit of the numbers $\Lambda_s$ of Proposition~\ref{prop:MT-existence} as $s\to0$, and assume $c_2\neq0$ in Equation~\eqref{eq:c2A2}.
Then there are $\varepsilon,\delta>0$ such that, for $|\Lambda-\Lambda_*|<\delta$, the marginally trapped cuts $\Psi_w$ of $\Lf$ in $\tM_\Lambda$ with $\|w-1/r_1\|_{2,\vartheta}<\varepsilon$ are the following.

\textup{(a)} If $(\Lambda-\Lambda_*)\,c_2\leq0$, there is exactly one such cut, which is a slice.
For $\Lambda=\Lambda_*$, its radius is $r_1$.

\textup{(b)} If $(\Lambda-\Lambda_*)\,c_2>0$, they are one slice and the cuts $\Psi_{w_s\circ R}$, $R\in O(m+1)$, for a single $s=s(\Lambda)\in(0,s_0)$.
The latter are unstable and not totally umbilical, and $s(\Lambda)\to0$ as $\Lambda\to\Lambda_*$.
\end{theorem}
\begin{proof}
Let $\kappa:=\frac{2(\Lambda-\Lambda_*)}{m(m+1)}$.
By Lemma~\ref{lem:shift} applied to $\tM_{\Lambda_*}$ with $C=\kappa$, the marginally trapped cuts in $\tM_\Lambda$ are the PMC cuts with $\|\HH\|^2=\kappa$ in $\tM_{\Lambda_*}$, with the same stability.
In the rest of the proof, $P$, $Q_s$ and the mean curvature vector fields are those of $\tM_{\Lambda_*}$, and $p_1=1/r_1$ as in Section~\ref{sec:first-family}.
We have $P(p_1)=Q_0=0$ by Corollary~\ref{cor:PMC-Q}(c) and the definition of $\Lambda_*$, and $P'(p_1)=2\,p_1>0$ by Equation~\eqref{eq:a-identities} and $\fa(r_1)=1$.
By Theorems~\ref{thm:expansion} and~\ref{thm:instability}, there is $s_*\in(0,s_0)$ such that, for $0<s<s_*$, $\Psi_{w_s}$ is unstable and the derivative $Q'_s$ of $Q_s$ with respect to $s$ has the sign of $c_2$, since $Q'_0=0$ and $Q''_0=2\,c_2$.
Let $\varepsilon\in(0,p_1)$ be at most the number of Theorem~\ref{thm:classification}, with $(m+1)\,\varepsilon\leq s_*$ and $P'>0$ on $[p_1-\varepsilon,p_1+\varepsilon]$.
Let $\Psi_w$ be a PMC graph with $\|w-p_1\|_{2,\vartheta}<\varepsilon$.
By Theorem~\ref{thm:classification} and Lemma~\ref{lem:holder-basic}(a), either $w$ is a constant $p$ with $|p-p_1|<\varepsilon$, or $w=w_s\circ R$ with $R\in O(m+1)$ and $0<s<(m+1)\,\varepsilon\leq s_*$.
The squared length of the mean curvature vector field of $\Psi_w$ is $P(p)$ in the first case and $Q_s$ in the second one.
Since $P$ is strictly increasing on $[p_1-\varepsilon,p_1+\varepsilon]$ and $P(p_1)=0$, for $|\kappa|$ small there is exactly one $p_\kappa$ in this interval with $P(p_\kappa)=\kappa$, and $p_\kappa\to p_1$ as $\kappa\to0$.
On the other hand, $Q_0=0$ and $Q'_s$ has the sign of $c_2$ on $(0,s_*)$, and then no $s\in(0,s_*)$ satisfies $Q_s=\kappa$ if $\kappa\,c_2\leq0$, and exactly one, $s(\Lambda)$, if $\kappa\,c_2>0$ and $|\kappa|$ is small, with $s(\Lambda)\to0$ as $\kappa\to0$.
Hence, for $|\Lambda-\Lambda_*|<\delta$ with $\delta>0$ small, we have $\|p_\kappa-p_1\|_{2,\vartheta}<\varepsilon$ and, if $\kappa\,c_2>0$, $\|w_{s(\Lambda)}\circ R-p_1\|_{2,\vartheta}\leq K\,\|w_{s(\Lambda)}-p_1\|_{2,\vartheta}<\varepsilon$ for $R\in O(m+1)$, Corollary~\ref{cor:invariant-norm}.
Thus, the cuts of the statement are the slice of radius $1/p_\kappa$ and, if $\kappa\,c_2>0$, the cuts $\Psi_{w_{s(\Lambda)}\circ R}$, which are unstable by Theorem~\ref{thm:classification} and not totally umbilical by Theorem~\ref{thm:existence}(c).
\end{proof}

When $c_2=0$, that is, $2\leq m\leq5$ and $\chi=\chi_*(m)$ by Remark~\ref{rem:c2}, the marginally trapped cuts near the slice of radius $r_1$ depend on the next terms of Taylor's formula for $Q_s$, which we do not compute.

Since slices are totally umbilical, Corollary~\ref{cor:critical} and Theorem~\ref{thm:MT} give the following result.

\begin{corollary}\label{cor:MT-critical}
Let $\Mass>0$ and assume $q^2=\frac{m^2-1}{m^2}\,\Mass^2$.
Then $\Lambda_*=0$, and $c_2$ is positive for $m\in\{2,3\}$ and negative for $m\geq4$.
Consequently, for $\varepsilon$ and $\delta$ as in Theorem~\ref{thm:MT}, the slice of radius $r_1$ is the only marginally trapped cut $\Psi_w$ of $\Lf$ in $\tM_0$ with $\|w-1/r_1\|_{2,\vartheta}<\varepsilon$.
Moreover, for $0<|\Lambda|<\delta$, there are such cuts in $\tM_\Lambda$ which are not totally umbilical if and only if $\Lambda>0$ when $m\in\{2,3\}$, and $\Lambda<0$ when $m\geq4$.
\end{corollary}

Finally, we take $\Lambda=0$ and we let $q$ vary near the value of Corollary~\ref{cor:MT-critical}, so that $\tM_0$ depends on $q$.

\begin{proposition}\label{prop:MT-charge}
Let $\Mass>0$ and $t_c:=\frac{m^2-1}{m^2}\,\Mass^2$, and let $p_1=1/r_1$ and $c_2$ be the numbers of Section~\ref{sec:first-family} for $q^2=t_c$, so that $c_2$ is the coefficient of $s^2$ in Equation~\eqref{eq:critical-Q}.
Then there are $s_2>0$, a smooth even function $t\colon(-s_2,s_2)\to(0,\Mass^2)$ with $t(s)=t_c\,\bigl(1-c_2\,s^2/p_1^2\bigr)+O(s^4)$ and a smooth map $s\mapsto\hat w_s$ from $(-s_2,s_2)$ into $C^{2,\vartheta}(\Sph^m)$ with $\hat w_0=p_1$, such that the following holds for $0<|s|<s_2$.
The function $\hat w_s$ is rotationally invariant with $(m+1)\avg_{\Sph^m}\hat w_s\,\zeta\,d\mu_h=s$, where $\zeta(x)=x_{m+1}$ and $\avg$ denotes the mean value of Equation~\eqref{eq:mean-value}, and $\Psi_{\hat w_s}$ is a marginally trapped cut of $\Lf$ which is not totally umbilical in $\tM_0$ for $q^2=t(s)$.
In particular, for $s\neq0$ small, $t(s)<t_c$ if $m\in\{2,3\}$ and $t(s)>t_c$ if $m\geq4$.
\end{proposition}
\begin{proof}
We repeat the proof of Theorem~\ref{thm:bifurcation} for $r_0=r_1$ with the parameter $t:=q^2$, and then we choose $t$ as a function of $s$ so that the PMC graphs obtained are marginally trapped.
For $t\in T:=(0,\Mass^2)$, let $\fa_t$, $\mathscr G_t$ and $p_1(t)$ be the function $\fa$, the map of Equation~\eqref{eq:G} with $\Gamma=O(m)$ and the number $p_1$ for $q^2=t$, so that $\fa_t(1/p_1(t))=1$.
Since $P(\tau)$ is a polynomial in $(q^2,\tau)$, Section~\ref{sec:pmc}, the map $G(t,p,y):=\mathscr G_t(p,y)$ is smooth, as in Section~\ref{sec:bifurcation}, and $G(t,p,0)=0$.
By the proof of Theorem~\ref{thm:bifurcation} for $q^2=t_c$, the map $G(t_c,\cdot,\cdot)$ satisfies hypotheses (i), (ii) and (iii) of Theorem~\ref{thm:CR} at $(p_1,0)$ with $y_*=\zeta$.
Here $\mathscr X$ is the space of the rotationally invariant functions of $C^{2,\vartheta}(\Sph^m)$ with zero mean value, as in Section~\ref{sec:bifurcation}, and we take as $\mathscr Z$ the space of the functions of $\mathscr X$ which are $L^2(h)$-orthogonal to $\zeta$.
Let $\Phi$, $\delta$, $p(t,s)$ and $z(t,s)$ be as in Remark~\ref{rem:CR-parameters}, with $s_2$ instead of $s_0$ and $\mathscr W=\{(p,z):|p-p_1|<\delta',\,\|z\|_*<\delta'\}$ for some $\delta'>0$, Corollary~\ref{cor:invariant-norm}.
Thus, for $|t-t_c|<\delta$ and $|s|<s_2$, the point $\bigl(p(t,s),z(t,s)\bigr)$ is the unique zero of $\Phi(t,s,\cdot,\cdot)$ in $\mathscr W$, and $G\bigl(t,p(t,s),s\,\zeta+s\,z(t,s)\bigr)=0$.
As in Section~\ref{sec:bifurcation} and Equation~\eqref{eq:s}, $w_{t,s}:=p(t,s)+s\,\zeta+s\,z(t,s)$ gives a rotationally invariant PMC graph for $q^2=t$ with $(m+1)\avg_{\Sph^m}w_{t,s}\,\zeta\,d\mu_h=s$, and the squared length $Q(t,s)$ of its mean curvature vector field is smooth in $(t,s)$.
First, Equation~\eqref{eq:dG} and $\Delta_h\zeta=-m\,\zeta$ give $\Phi(t,0,p_1(t),0)=\partial_y\mathscr G_t(p_1(t),0)\,\zeta=0$.
By the uniqueness in $\mathscr W$, after reducing $\delta$ we get $p(t,0)=p_1(t)$ and $z(t,0)=0$, and then $Q(t,0)=p_1(t)^2\,\bigl(1-\frac{t_c}{t}\bigr)$ by Corollary~\ref{cor:PMC-Q}(c) and Equations~\eqref{eq:r1} and~\eqref{eq:F-rj} for $j=1$, where $d_1=0$, $R_1=p_1(t)^{1-m}=\frac{m\,t}{(m+1)\,\Mass}$ and $\Lambda=0$.
Hence $Q(t_c,0)=0$ and $\partial_tQ(t_c,0)=p_1^2/t_c>0$.
Second, the isometry $\gamma_0$ of Section~\ref{sec:first-family} preserves $d\mu_h$ and satisfies $\zeta\circ\gamma_0=-\zeta$ and $\mathscr G_t(p,y\circ\gamma_0)=\mathscr G_t(p,y)\circ\gamma_0$.
Hence $s\,\Phi(t,s,p,z)=G\bigl(t,p,s(\zeta+z)\bigr)$ gives $\Phi(t,-s,p,-z\circ\gamma_0)=-\Phi(t,s,p,z)\circ\gamma_0$, also for $s=0$ by continuity.
Since $z\circ\gamma_0\in\mathscr Z$ and $\|z\circ\gamma_0\|_*=\|z\|_*$ for every $z\in\mathscr Z$, the uniqueness in $\mathscr W$ gives $p(t,-s)=p(t,s)$ and $z(t,-s)=-z(t,s)\circ\gamma_0$, that is, $w_{t,-s}=w_{t,s}\circ\gamma_0$, and then $Q(t,-s)=Q(t,s)$.
Third, as in the proof of Theorem~\ref{thm:expansion}(a), Theorem~\ref{thm:bifurcation}(c) and Equation~\eqref{eq:s} give $w_{t_c,s}=w_s$ for $|s|$ small, with $w_s$ as in Theorem~\ref{thm:expansion} for $q^2=t_c$, and then $\partial_s^2Q(t_c,0)=2\,c_2$ by Theorem~\ref{thm:expansion}(c).
By Theorem~\ref{thm:IFT} applied to the real function $Q$ at $(t_c,0)$ with the parameter $s$, after reducing $s_2$ there is a smooth function $t\colon(-s_2,s_2)\to(0,\Mass^2)$ with $t(0)=t_c$ whose graph is the zero set of $Q$ near $(t_c,0)$.
Since $Q(t,-s)=Q(t,s)$, we get $t(-s)=t(s)$.
Differentiating $Q(t(s),s)=0$ twice at $s=0$, we get $t''(0)=-2\,c_2\,t_c/p_1^2$, and Lemma~\ref{lem:taylor} gives the formula for $t$.
Finally, $\hat w_s:=w_{t(s),s}$ depends smoothly on $s$ and, for $s\neq0$, $\Psi_{\hat w_s}$ is a PMC cut whose mean curvature vector field has squared length $Q(t(s),s)=0$, and it is not a slice since $\avg_{\Sph^m}\hat w_s\,\zeta\,d\mu_h\neq0$.
Then it is marginally trapped and not totally umbilical, Corollary~\ref{cor:PMC-Q}(a) and Theorem~\ref{thm:existence}(c), and the last assertion follows from the formula for $t$ and the sign of $c_2$, Corollary~\ref{cor:MT-critical}.
\end{proof}

\begin{remark}\label{rem:MT-literature}
This remark relates the marginally trapped cuts to the literature.
By Equation~\eqref{eq:Q-v} and Corollary~\ref{cor:PMC-Q}(a), a spacelike immersion $\Psi\colon M\to\Lf$ in $\tM=B\times_rF$ is marginally trapped if and only if $\Delta_h\log v+\frac{m-2}{2}\,\|D\log v\|_h^2=\frac m2\,\Fcal(v)$.
For $m=2$, $F=\Sph^2$ and $\Fcal(r)=1-2\,\Mass/r$, this is the Penrose--Tod equation $\Delta_h\log v=1-2\,\Mass/v$, see \cite{Tod}.
\end{remark}

\appendix
\section{Analytic tools}\label{app:analytic}

This appendix collects, with references, the analytic definitions and results used in this paper.
Throughout this appendix, $(N,h)$ is a compact connected Riemannian manifold of dimension $m\geq2$, $k\geq0$ is an integer and $0<\vartheta<1$.
A \emph{Banach space} is a complete normed vector space.
Recall that the closed subspaces of a Banach space are also Banach spaces.
The \emph{bounded} (that is, continuous) linear maps $L\colon\mathscr X\to\mathscr Y$ between Banach spaces form a Banach space $\mathscr L(\mathscr X,\mathscr Y)$ with the norm $\|L\|:=\sup\{\|L\,u\|:\|u\|\leq1\}$.
A bounded linear bijection is called an \emph{isomorphism}, and its inverse is also bounded by the open mapping theorem \cite[Corollary~2.7]{Brezis}.

\subsection{Differentiable maps between Banach spaces}\label{app:calculus}

Let $\mathscr X$ and $\mathscr Y$ be Banach spaces and $\mathscr U\subset\mathscr X$ an open subset.
A map $G\colon\mathscr U\to\mathscr Y$ is called \emph{differentiable} at $x\in\mathscr U$ when there is $dG(x)\in\mathscr L(\mathscr X,\mathscr Y)$, called the \emph{differential} (or Fr\'echet differential) of $G$ at $x$, such that $\|G(x+u)-G(x)-dG(x)\,u\|/\|u\|\to0$ as $u\to0$, and we keep this usual notation instead of the letter $T$ of Section~\ref{sec:prelim}.
It is \emph{of class $C^1$} when it is differentiable at every point and $dG$ is continuous, \emph{of class $C^{n}$} when $dG$ is of class $C^{n-1}$, and \emph{smooth} when it is of class $C^n$ for every $n\geq1$.
The chain rule holds for these maps \cite[Chapter~VIII, Sections~2 and~12]{Dieudonne}, and bounded linear and continuous bilinear maps are smooth.
For a map $G$ on an open subset of $\R\times\mathscr X$, with points $(p,y)$, we denote by $\partial_yG(p,y)\in\mathscr L(\mathscr X,\mathscr Y)$ the differential of $G(p,\cdot)$ at $y$, and by $\partial_pG$ and $\partial_p\partial_yG$ the derivatives of $G$ and of $\partial_yG$ with respect to $p$, and similarly for other products.
If $G$ is of class $C^1$ and $x+\tau u\in\mathscr U$ for $\tau\in[0,1]$, then $G(x+u)-G(x)=\bigl(\int_0^1dG(x+\tau u)\,d\tau\bigr)u$ \cite[Chapter~VIII, Section~14]{Dieudonne}, where integrals of continuous maps from $[0,1]$ into a Banach space are limits of Riemann sums.
If $H$ is a smooth map into $\mathscr Y$ on an open subset of $\R\times\mathscr X$ containing $[0,1]\times\mathscr U$, then $x\mapsto\int_0^1H(\tau,x)\,d\tau$ is smooth on $\mathscr U$, by induction from Leibniz's rule \cite[Chapter~VIII, Section~11]{Dieudonne}.
For a map $f\colon(-s_0,s_0)\to\mathscr Y$, we write $f(s)=O(s^n)$ when $\|f(s)\|\leq C\,|s|^n$ for a constant $C$ and $|s|$ small.

\begin{lemma}[Taylor's formula, see {\cite[Chapter~VIII, Section~14]{Dieudonne}}]\label{lem:taylor}
Let $f\colon(-s_0,s_0)\to\mathscr Y$ be a smooth map into a Banach space.
Then $f(s)=\sum_{i=0}^{n-1}\frac{s^i}{i!}\,f^{(i)}(0)+O(s^n)$ for every $n\geq1$.
If in addition $f(-s)=f(s)$ for every $s$, then $f'(0)=f'''(0)=0$, and therefore $f(s)=f(0)+\frac{s^2}{2}\,f''(0)+O(s^4)$.
\end{lemma}

By the following implicit function theorem, if $(a_0,y_0)$ is a zero of $G$ and the linear equation $\partial_yG(a_0,y_0)\,u=f$ has a unique solution $u$ for every $f$, then near $(a_0,y_0)$ the equation $G(a,y)=0$ has the unique solution $y=\varphi(a)$.

\begin{theorem}[see {\cite[Theorem~I.1.1 and its addition~(I.1.7)]{Kielhoefer}}]\label{thm:IFT}
Let $\mathscr P$, $\mathscr X$ and $\mathscr Y$ be Banach spaces, $\mathscr U\subset\mathscr P\times\mathscr X$ an open subset and $G\colon\mathscr U\to\mathscr Y$ a smooth map.
Let $(a_0,y_0)\in\mathscr U$ be a zero of $G$ such that $\partial_yG(a_0,y_0)$ is an isomorphism.
Then there exist open neighborhoods $U_0$ of $a_0$ and $V_0$ of $y_0$ with $U_0\times V_0\subset\mathscr U$ and a smooth map $\varphi\colon U_0\to V_0$ such that the zeros of $G$ in $U_0\times V_0$ are exactly the points $(a,\varphi(a))$.
\end{theorem}

\subsection{H\"older spaces}\label{app:holder}

Since the equation $\sum_{i}\partial^2u/\partial x_i^2=f$ in $\R^m$ with $f$ continuous has in general no solution of class $C^2$ \cite[Problem~4.9]{GilbargTrudinger}, the spaces $C^k(N)$ are replaced in this paper by the following ones.

\begin{definition}
For $S\subset N$ and $f\colon S\to\R$, we put
\begin{equation}\label{eq:holder-norm}
\|f\|_{0,\vartheta;S}:=\sup_{S}|f|+\sup_{x,y\in S,\,x\neq y}\frac{|f(x)-f(y)|}{d_h(x,y)^{\vartheta}}\in[0,\infty],
\end{equation}
where $d_h$ is the Riemannian distance.
Let $\{(U_i,\varphi_i)\}_{i=1}^{n}$ be a finite atlas of $N$ and $S_i\subset U_i$ compact subsets whose interiors cover $N$.
The \emph{H\"older space} $C^{k,\vartheta}(N)$ consists of the functions $u\in C^k(N)$ with $\|u\|_{k,\vartheta}:=\sum_{i=1}^{n}\sum_{|\beta|\leq k}\|\partial_i^{\beta}u\|_{0,\vartheta;S_i}<\infty$, where $\partial_i^{\beta}u$ are the partial derivatives of $u$ in $(U_i,\varphi_i)$.
\end{definition}

That is, the partial derivatives $f$ of $u$ up to order $k$ in the charts satisfy $|f(x)-f(y)|\leq C\,d_h(x,y)^{\vartheta}$ on $S_i$.
Another choice of atlas and compact subsets gives an equivalent norm \cite[Appendix, Section~A]{Besse}, and for $k=0$ we always use the equivalent norm $\|u\|_{0,\vartheta}:=\|u\|_{0,\vartheta;N}$.

\begin{lemma}\label{lem:holder-basic}
\textup{(a)} We have $\sup_N|u|\leq\|u\|_{k,\vartheta}$ for every $u\in C^{k,\vartheta}(N)$, and there is a constant $C$ such that $\sup_N\bigl(\|Du\|_h+\|D^2u\|_h\bigr)\leq C\,\|u\|_{2,\vartheta}$ for every $u\in C^{2,\vartheta}(N)$.
In particular, convergence in $C^{2,\vartheta}(N)$ implies uniform convergence of the functions and of their gradients and Hessians.

\textup{(b)} We have $u\circ\gamma\in C^{k,\vartheta}(N)$ for every $u\in C^{k,\vartheta}(N)$ and every isometry $\gamma$ of $(N,h)$.

\textup{(c)} If $s\mapsto u_s$ is a smooth map from an open interval $T$ into $C^{k,\vartheta}(N)$ for every $k$, Subsection~\ref{app:calculus}, then the function $(s,x)\mapsto u_s(x)$ is smooth on $T\times N$.
\end{lemma}
\begin{proof}
Assertion (a) holds since the interiors of the subsets $S_i$ cover $N$.
For (b), the norm of $u\circ\gamma$ defined with the atlas $\{(\gamma^{-1}(U_i),\varphi_i\circ\gamma)\}$ and the subsets $\gamma^{-1}(S_i)$ is $\|u\|_{k,\vartheta}$.
For (c), given $x\in S_i$ and $|\beta|\leq k$, the map $u\mapsto\partial_i^{\beta}u(x)$ is linear and bounded on $C^{k,\vartheta}(N)$, and then all the partial derivatives of the function $(s,x)\mapsto u_s(x)$ in the charts exist and are continuous.
\end{proof}

\begin{proposition}\label{prop:holder}
\textup{(a)} The space $C^{k,\vartheta}(N)$ with the norm $\|\cdot\|_{k,\vartheta}$ is a Banach space, $C^{\infty}(N)\subset C^{k,\vartheta}(N)\subset C^{k}(N)$ and the inclusion $C^{k+1,\vartheta}(N)\subset C^{k,\vartheta}(N)$ is continuous.

\textup{(b)} The Laplacian $\Delta_h\colon C^{k+2,\vartheta}(N)\to C^{k,\vartheta}(N)$, the product $(u_1,u_2)\mapsto u_1u_2$ in $C^{k,\vartheta}(N)$ and the bilinear map $(u_1,u_2)\mapsto h(Du_1,Du_2)$ from $C^{k+1,\vartheta}(N)\times C^{k+1,\vartheta}(N)$ into $C^{k,\vartheta}(N)$ are continuous.

\textup{(c)} Let $I_0\subset\R$ be an open interval and $\psi\in C^{\infty}(I_0)$.
Then $\{u\in C^{k,\vartheta}(N):u(N)\subset I_0\}$ is open in $C^{k,\vartheta}(N)$, and $u\mapsto\psi\circ u$ is a smooth map from it into $C^{k,\vartheta}(N)$.
\end{proposition}
\begin{proof}
Assertions (a) and (b) follow from their analogues in $\R^m$ \cite[Section~4.1]{GilbargTrudinger}.
In assertion (c), the subset is open since $u(N)$ is compact and $\sup_N|f|\leq\|f\|_{k,\vartheta}$, Lemma~\ref{lem:holder-basic}(a).
By the chain rule in the charts and assertion (b), we have $\psi\circ u\in C^{k,\vartheta}(N)$, and $\|\psi\circ u\|_{k,\vartheta}$ is bounded when $\|u\|_{k,\vartheta}$ is bounded and $u(N)$ lies in a fixed compact subset of $I_0$.
Hence the right-hand side of Taylor's formula
$\psi\circ(u+f)-\psi\circ u-(\psi'\circ u)\,f=f^2\int_0^1(1-\tau)\,\psi''\circ(u+\tau f)\,d\tau$ has norm at most $C\,\|f\|_{k,\vartheta}^2$ for $\|f\|_{k,\vartheta}$ small.
Thus, $u\mapsto\psi\circ u$ is differentiable, its differential at $u$ is $f\mapsto(\psi'\circ u)\,f$, and the map which sends $u$ to this differential is the composition of $u\mapsto\psi'\circ u$ with the bounded linear map which sends a function to the multiplication by it.
Since this holds for every $\psi\in C^{\infty}(I_0)$, the map $u\mapsto\psi\circ u$ is of class $C^n$ for every $n$ by induction.
\end{proof}

\subsection{The Laplacian of a compact Riemannian manifold}\label{app:laplacian}

Two functions $u_1,u_2\in C^{0}(N)$ are called \emph{$L^2(h)$-orthogonal} when $\int_Nu_1u_2\,d\mu_h=0$.
A number $\lambda\in\R$ is called an \emph{eigenvalue} of $-\Delta_h$ when the equation $\Delta_hY+\lambda\,Y=0$ has a solution $Y\in C^{2}(N)$, $Y\neq0$, called an \emph{eigenfunction}, and the solutions of this equation form the \emph{eigenspace} of $\lambda$.
From \cite[Chapter~I, Sections~3 and~5]{Chavel}, the distinct eigenvalues of $-\Delta_h$ form a sequence $0=\lambda_0<\lambda_1<\lambda_2<\cdots$ diverging to $\infty$, and the eigenspaces consist of smooth functions, are finite-dimensional and mutually $L^2(h)$-orthogonal.
The eigenspace of $\lambda_0=0$ consists of the constants, and every $u\in C^{\infty}(N)$ with $\int_Nu\,d\mu_h=0$ satisfies
\begin{equation}\label{eq:rayleigh}
\int_N\|Du\|_h^2\,d\mu_h\geq\lambda_1\int_Nu^2\,d\mu_h,
\end{equation}
with equality if and only if $\Delta_hu+\lambda_1u=0$.

\begin{theorem}[Fredholm alternative and Schauder estimate]\label{thm:schauder}
Let $c\in\R$ and $E(c):=\{Y\in C^{\infty}(N):\Delta_hY+c\,Y=0\}$.
Given $f\in C^{0,\vartheta}(N)$, the equation $\Delta_hu+c\,u=f$ has a solution $u\in C^{2,\vartheta}(N)$ if and only if $\int_Nf\,Y\,d\mu_h=0$ for every $Y\in E(c)$.
In this case, exactly one solution $u$ is $L^2(h)$-orthogonal to $E(c)$.
Moreover, if $f\in C^{k,\vartheta}(N)$, then every solution $u\in C^{2,\vartheta}(N)$ belongs to $C^{k+2,\vartheta}(N)$, and the one which is $L^2(h)$-orthogonal to $E(c)$ satisfies $\|u\|_{k+2,\vartheta}\leq C\,\|f\|_{k,\vartheta}$, with $C$ independent of $f$.
\end{theorem}

The first two assertions are the Fredholm alternative \cite[Appendix, Sections~I and~J]{Besse}, and the regularity follows from \cite[Theorem~6.17]{GilbargTrudinger} applied in coordinate charts.
Hence, by Proposition~\ref{prop:holder}, $\Delta_h+c$ is a bounded linear bijection, and therefore an isomorphism, between the closed subspaces of $C^{k+2,\vartheta}(N)$ and $C^{k,\vartheta}(N)$ of functions $L^2(h)$-orthogonal to $E(c)$, which gives the last inequality, called the Schauder estimate \cite[Theorem~6.2]{GilbargTrudinger}.
In particular, when $c$ is not an eigenvalue of $-\Delta_h$, for instance $c=-1$, we have $E(c)=\{0\}$ and $\Delta_h+c\colon C^{k+2,\vartheta}(N)\to C^{k,\vartheta}(N)$ is an isomorphism.
The following result on $\|u\|_{*}:=\|\Delta_hu-u\|_{0,\vartheta}$, where $u\in C^{2,\vartheta}(N)$, is used in Sections~\ref{sec:first-family} and~\ref{sec:MT}.

\begin{corollary}\label{cor:invariant-norm}
The map $\|\cdot\|_{*}$ is a norm on $C^{2,\vartheta}(N)$ equivalent to $\|\cdot\|_{2,\vartheta}$, and $\|u\circ\gamma\|_{*}=\|u\|_{*}$ for every $u\in C^{2,\vartheta}(N)$ and every isometry $\gamma$ of $(N,h)$.
In particular, there is a constant $K\geq1$ such that $\|u\circ\gamma\|_{2,\vartheta}\leq K\,\|u\|_{2,\vartheta}$ for every such $u$ and $\gamma$.
\end{corollary}
\begin{proof}
From Theorem~\ref{thm:schauder} with $c=-1$ and $k=0$, where $E(c)=\{0\}$, we get $\|u\|_{2,\vartheta}\leq C\,\|u\|_{*}$, and Proposition~\ref{prop:holder} gives $\|u\|_{*}\leq C'\,\|u\|_{2,\vartheta}$.
An isometry $\gamma$ preserves $d_h$ and satisfies $\Delta_h(u\circ\gamma)=(\Delta_hu)\circ\gamma$, where $u\circ\gamma\in C^{2,\vartheta}(N)$ by Lemma~\ref{lem:holder-basic}(b).
Hence $\|u\circ\gamma\|_{*}=\|u\|_{*}$ by Equation~\eqref{eq:holder-norm}, and then $\|u\circ\gamma\|_{2,\vartheta}\leq C\,\|u\|_{*}\leq C\,C'\,\|u\|_{2,\vartheta}$.
\end{proof}

\begin{definition}\label{def:zeta}
Let $h$ be the round metric of the unit sphere $\Sph^m\subset\R^{m+1}$, $\zeta\in C^{\infty}(\Sph^m)$ the function $\zeta(x):=x_{m+1}$ and $O(m)$ the group of the isometries of $\Sph^m$ which fix the point $e_{m+1}:=(0,\dots,0,1)$.
A function $u$ on $\Sph^m$ is said to be \emph{rotationally invariant} when $u\circ\gamma=u$ for every $\gamma\in O(m)$.
\end{definition}

\begin{proposition}\label{prop:harmonics}
\textup{(a)} The eigenvalues of $-\Delta_h$ on $\Sph^m$ are $\lambda_j=j(j+m-1)$, $j\geq0$, and the eigenspace $E_j:=E(\lambda_j)$ of $\lambda_j$ consists of the restrictions to $\Sph^m$ of the harmonic homogeneous polynomials of degree $j$ on $\R^{m+1}$.
In particular, $E_1=\{\langle\mathbf b,x\rangle:\mathbf b\in\R^{m+1}\}$ for the usual inner product $\langle\cdot,\cdot\rangle$.

\textup{(b)} A function on $\Sph^m$ is rotationally invariant if and only if it is of the form $f\circ\zeta$.
The rotationally invariant functions of $E_j$ are the multiples of $\mathsf P_j\circ\zeta$, where $\mathsf P_j$ is a monic polynomial of degree $j$.
Moreover, $\mathsf P_1(\tau)=\tau$ and $\mathsf P_2(\tau)=\tau^2-\frac{1}{m+1}$.

\textup{(c)} For every $f,g\in C^{2}([-1,1])$, we have $\Delta_h(f\circ\zeta)=(1-\zeta^2)\,(f''\circ\zeta)-m\,\zeta\,(f'\circ\zeta)$ and $h\bigl(D(f\circ\zeta),D(g\circ\zeta)\bigr)=(1-\zeta^2)\,(f'g')\circ\zeta$.
Moreover, with the notation of Equation~\eqref{eq:mean-value}, we have $\avg_{\Sph^m}\zeta^2\,d\mu_h=\frac{1}{m+1}$ and $\avg_{\Sph^m}\zeta^4\,d\mu_h=\frac{3}{(m+1)(m+3)}$.
\end{proposition}
\begin{proof}
For assertion (a), see \cite[Chapter~II, Section~4]{Chavel}.
The first claim of assertion (b) holds since $O(m)$ acts transitively on the level sets of $\zeta$.
If $Y\in E_j$ is rotationally invariant, then the harmonic homogeneous polynomial $q$ with $q|_{\Sph^m}=Y$ is invariant under the linear isometries which fix $e_{m+1}$, and therefore $q=\sum_{i}c_i\,x_{m+1}^{j-2i}\,\varrho^{2i}$ with $\varrho^2:=x_1^2+\cdots+x_m^2$ and $c_i:=0$ for $2i>j$.
Then $q$ is harmonic if and only if $2(i+1)(2i+m)\,c_{i+1}=-(j-2i)(j-2i-1)\,c_i$ for every $i$.
Hence $q$ is determined by $c_0$, and assertion (b) follows since $\varrho^2=1-\zeta^2$ on $\Sph^m$ and the coefficient $\sum_i(-1)^ic_i$ of $\zeta^j$ in $Y$, whose nonzero terms have the sign of $c_0$, is not zero for $c_0\neq0$.
For assertion (c), we have $D\zeta=e_{m+1}-\zeta\,x$, and then $\|D\zeta\|_h^2=1-\zeta^2$.
Since $\Delta_h\zeta=-m\,\zeta$ by assertion (a), the chain rule gives the two formulas.
The mean values follow by integrating $\Delta_h(\zeta^2)=2-2(m+1)\,\zeta^2$ and $\Delta_h(\zeta^4)=12\,\zeta^2-4(m+3)\,\zeta^4$.
\end{proof}

\subsection{Bifurcation from a simple eigenvalue}\label{app:CR}

\begin{definition}\label{def:bif-point}
Let $\mathscr X$ and $\mathscr Y$ be Banach spaces, $\mathscr U\subset\R\times\mathscr X$ an open subset and $G\colon\mathscr U\to\mathscr Y$ a smooth map such that $G(p,0)=0$ for every $(p,0)\in\mathscr U$.
The zeros $(p,0)$ of $G$ are called the \emph{trivial solutions} of the equation $G(p,y)=0$.
A point $(p_0,0)\in\mathscr U$ is said to be a \emph{bifurcation point} of this equation when every neighborhood of $(p_0,0)$ contains a zero $(p,y)$ of $G$ with $y\neq0$.
\end{definition}

If $\partial_yG(p_0,0)$ is an isomorphism, then $(p_0,0)$ is not a bifurcation point, since by Theorem~\ref{thm:IFT} the zeros of $G$ near $(p_0,0)$ are the points $(p,\varphi(p))$, and $\varphi(p)=0$.
The following result is the theorem of Crandall and Rabinowitz on bifurcation from a simple eigenvalue, see also \cite[Theorem~I.5.1]{Kielhoefer}.
In \cite[Theorem~1.7]{CR}, it is stated for $p_0=0$ and $\mathscr U=(-1,1)\times V$, where $V$ is a neighborhood of $0$ in $\mathscr X$, and the maps $p$ and $z$ of the statement below are continuous.
The general case reduces to this one by taking $\mathscr U$ smaller and an affine change of the variable $p$, and the maps $p$ and $z$ are smooth by \cite[Theorem~1.18]{CR}, which gives $n$ continuous derivatives when $G$ is of class $C^{n+1}$.

\begin{theorem}[Crandall and Rabinowitz {\cite[Theorems~1.7 and~1.18]{CR}}]\label{thm:CR}
Let $G\colon\mathscr U\to\mathscr Y$ be as in Definition~\ref{def:bif-point}, $(p_0,0)\in\mathscr U$ and $L:=\partial_yG(p_0,0)$.
Assume that
\textup{(i)} the kernel of $L$ is one-dimensional, spanned by $y_*\in\mathscr X$,
\textup{(ii)} the range $L(\mathscr X)$ is a closed subspace of $\mathscr Y$ of codimension one, and
\textup{(iii)} $\partial_p\partial_yG(p_0,0)\,y_*\notin L(\mathscr X)$.
Let $\mathscr Z$ be a closed subspace of $\mathscr X$ with $\mathscr X=\R\,y_*\oplus\mathscr Z$.
Then there exist $s_0>0$, a neighborhood $\mathscr U_0$ of $(p_0,0)$ in $\mathscr U$ and smooth maps $p\colon(-s_0,s_0)\to\R$ and $z\colon(-s_0,s_0)\to\mathscr Z$ with $p(0)=p_0$ and $z(0)=0$, such that the zeros of $G$ in $\mathscr U_0$ are exactly the trivial solutions and the points $\bigl(p(s),s\,y_*+s\,z(s)\bigr)$, $|s|<s_0$.
\end{theorem}

Thus, $(p_0,0)$ is a bifurcation point, since $s\,y_*+s\,z(s)\neq0$ for $s\neq0$.

\begin{remark}\label{rem:CR-parameters}
Theorem~\ref{thm:CR} has the following version with a parameter, used in Section~\ref{sec:MT}.
Let $\mathscr X$, $\mathscr Y$ and $\mathscr U$ be as in Definition~\ref{def:bif-point}, $T\subset\R$ an open interval, $t_c\in T$ and $G\colon T\times\mathscr U\to\mathscr Y$ a smooth map with $G(t,p,0)=0$ for every $t\in T$ and $(p,0)\in\mathscr U$.
Assume that $G(t_c,\cdot,\cdot)$ satisfies hypotheses (i), (ii) and (iii) of Theorem~\ref{thm:CR} at $(p_0,0)$, and let $L$, $y_*$ and $\mathscr Z$ be as in that theorem for this map.
Let $\mathscr D$ be the set of the points $(t,s,p,z)\in T\times\R\times\R\times\mathscr Z$ such that $\bigl(p,\tau s(y_*+z)\bigr)\in\mathscr U$ for every $\tau\in[0,1]$, which is open since $[0,1]$ is compact.
As in the proof of \cite[Theorem~1.7]{CR}, we divide the equation by $s$, that is, we consider the map $\Phi\colon\mathscr D\to\mathscr Y$ given by $\Phi(t,s,p,z):=\int_0^1\partial_yG\bigl(t,p,\tau s(y_*+z)\bigr)(y_*+z)\,d\tau$.
By Subsection~\ref{app:calculus}, it is smooth, since so is the integrand as a function of $(\tau,t,s,p,z)$, and the formula for $G(x+u)-G(x)$ and $G(t,p,0)=0$ give $s\,\Phi(t,s,p,z)=G\bigl(t,p,s(y_*+z)\bigr)$.
Moreover, $\Phi(t,0,p,z)=\partial_yG(t,p,0)\,(y_*+z)$.
Hence $\Phi(t_c,0,p_0,0)=L\,y_*=0$, and the differential of $\Phi$ with respect to $(p,z)$ at $(t_c,0,p_0,0)$ is the map $(\alpha,u)\mapsto\alpha\,\partial_p\partial_yG(t_c,p_0,0)\,y_*+L\,u$ from $\R\times\mathscr Z$ into $\mathscr Y$.
This map is a bijection, and therefore an isomorphism, since $L$ restricts to a bijection from $\mathscr Z$ onto $L(\mathscr X)$ by hypothesis (i), and $\mathscr Y=L(\mathscr X)\oplus\R\,\partial_p\partial_yG(t_c,p_0,0)\,y_*$ by hypotheses (ii) and (iii).
Hence Theorem~\ref{thm:IFT} applies to $\Phi$ at $(t_c,0,p_0,0)$ with the parameter $(t,s)$.
It gives $\delta,s_0>0$, a neighborhood $\mathscr W$ of $(p_0,0)$ in $\R\times\mathscr Z$ and smooth maps $p$ and $z$ on $(t_c-\delta,t_c+\delta)\times(-s_0,s_0)$ with $p(t_c,0)=p_0$ and $z(t_c,0)=0$ such that $\bigl(p(t,s),z(t,s)\bigr)$ is the unique zero of $\Phi(t,s,\cdot,\cdot)$ in $\mathscr W$ for all these $(t,s)$, and then $G\bigl(t,p(t,s),s\,y_*+s\,z(t,s)\bigr)=0$.
Since $p$ and $z$ are continuous, $\mathscr W$ can be replaced by any smaller neighborhood of $(p_0,0)$ after reducing $\delta$ and $s_0$.
\end{remark}

\begingroup
\small

\section*{Statements and Declarations}
\noindent\textbf{Funding.} This work was partially supported by the Spanish MICINN and ERDF project PID2024-156031NB-I00.

\smallskip\noindent\textbf{Competing interests.} The author declares no competing interests.

\smallskip\noindent\textbf{Data availability.} Data sharing is not applicable to this article, as no datasets were generated or analyzed during the current study.
\endgroup


\begin{thebibliography}{99}
\setlength{\itemsep}{1pt}\setlength{\parsep}{0pt}

\bibitem{ACR} L.J. Al\'ias, V.L. C\'anovas and M. Rigoli, Codimension two spacelike submanifolds of the Lorentz--Minkowski spacetime into the light cone, \textit{Proc. Roy. Soc. Edinburgh Sect. A} \textbf{149} (2019), 1523--1553. \doi{10.1017/prm.2018.132}.
\bibitem{BdC} J.L. Barbosa and M. do Carmo, Stability of hypersurfaces with constant mean curvature, \textit{Math. Z.} \textbf{185} (1984), 339--353. \doi{10.1007/BF01215045}.
\bibitem{BdCE} J.L. Barbosa, M. do Carmo and J. Eschenburg, Stability of hypersurfaces of constant mean curvature in Riemannian manifolds, \textit{Math. Z.} \textbf{197} (1988), 123--138. \doi{10.1007/BF01161634}.
\bibitem{Beckner} W. Beckner, Sharp Sobolev inequalities on the sphere and the Moser--Trudinger inequality, \textit{Ann. of Math.} (2) \textbf{138} (1993), 213--242. \doi{10.2307/2946638}.
\bibitem{Besse} A.L. Besse, \textit{Einstein Manifolds}, Ergebnisse der Mathematik und ihrer Grenzgebiete (3) 10, Springer, Berlin, 1987.
\bibitem{Brezis} H. Brezis, \textit{Functional Analysis, Sobolev Spaces and Partial Differential Equations}, Universitext, Springer, New York, 2011.
\bibitem{CS} C. Cederbaum and A. Sakovich, On center of mass and foliations by constant spacetime mean curvature surfaces for isolated systems in General Relativity, \textit{Calc. Var. Partial Differential Equations} \textbf{60} (2021), 214. \doi{10.1007/s00526-021-02060-z}.
\bibitem{Chavel} I. Chavel, \textit{Eigenvalues in Riemannian Geometry}, Pure and Applied Mathematics 115, Academic Press, Orlando, 1984.
\bibitem{CW} P.-N. Chen and Y.-K. Wang, Two rigidity results for surfaces in Schwarzschild spacetimes, \textit{Math. Res. Lett.} \textbf{32} (2025), 1373--1397. \doi{10.4310/MRL.251214113954}. \arxiv{2306.07477v1}, whose numbering is used here.
\bibitem{CR} M.G. Crandall and P.H. Rabinowitz, Bifurcation from simple eigenvalues, \textit{J. Funct. Anal.} \textbf{8} (1971), 321--340. \doi{10.1016/0022-1236(71)90015-2}.
\bibitem{Dieudonne} J. Dieudonn\'e, \textit{Foundations of Modern Analysis}, Pure and Applied Mathematics 10, Academic Press, New York, 1960.
\bibitem{GilbargTrudinger} D. Gilbarg and N.S. Trudinger, \textit{Elliptic Partial Differential Equations of Second Order}, Classics in Mathematics, Springer, Berlin, 2001.
\bibitem{HawkingEllis} S.W. Hawking and G.F.R. Ellis, \textit{The Large Scale Structure of Space-Time}, Cambridge Monographs on Mathematical Physics, Cambridge University Press, Cambridge, 1973.
\bibitem{Kielhoefer} H. Kielh\"ofer, \textit{Bifurcation Theory: An Introduction with Applications to PDEs}, Applied Mathematical Sciences 156, Springer, New York, 2004.
\bibitem{KW1} K. Kr\"oncke and M. Wolff, Foliations of asymptotically Schwarzschildean lightcones by surfaces of constant spacetime mean curvature, \textit{Math. Ann.} \textbf{394} (2026), 73. \doi{10.1007/s00208-026-03331-w}.
\bibitem{KW2} K. Kr\"oncke and M. Wolff, On the uniqueness of surfaces of constant spacetime mean curvature in asymptotically Schwarzschildean lightcones, preprint (2026). \arxiv{2607.11411}.
\bibitem{LS} B. Lambert and J. Scheuer, Foliation of null cones by surfaces of constant spacetime mean curvature near MOTS, preprint (2026). \arxiv{2603.23083v1}, whose numbering is used here.
\bibitem{MP} R. Mor\'on and F.J. Palomo, Spacelike immersions in certain Lorentzian manifolds with lightlike foliations, \textit{Results Math.} \textbf{79} (2024), 271. \doi{10.1007/s00025-024-02303-3}.
\bibitem{Obata62} M. Obata, Certain conditions for a Riemannian manifold to be isometric with a sphere, \textit{J. Math. Soc. Japan} \textbf{14} (1962), 333--340.
\bibitem{ONeill} B. O'Neill, \textit{Semi-Riemannian Geometry with Applications to Relativity}, Pure and Applied Mathematics 103, Academic Press, New York, 1983.
\bibitem{Onofri} E. Onofri, On the positivity of the effective action in a theory of random surfaces, \textit{Comm. Math. Phys.} \textbf{86} (1982), 321--326. \doi{10.1007/BF01212171}.
\bibitem{PPR} O. Palmas, F.J. Palomo and A. Romero, On the total mean curvature of a compact space-like submanifold in Lorentz--Minkowski spacetime, \textit{Proc. Roy. Soc. Edinburgh Sect. A} \textbf{148} (2018), 199--210. \doi{10.1017/S0308210517000063}.
\bibitem{PR} F.J. Palomo and A. Romero, On spacelike surfaces in four-dimensional Lorentz--Minkowski spacetime through a light cone, \textit{Proc. Roy. Soc. Edinburgh Sect. A} \textbf{143} (2013), 881--892. \doi{10.1017/S0308210511001119}.
\bibitem{PRPMC} F.J. Palomo and A. Romero, Spacelike submanifolds of codimension two with parallel mean curvature vector field in Lorentz--Minkowski spacetime contained in the light cone, \textit{Calc. Var. Partial Differential Equations} \textbf{65} (2026), 245. \doi{10.1007/s00526-026-03418-x}.
\bibitem{Tod} K.P. Tod, Analogues of the past horizon in the Robinson--Trautman metrics, \textit{Classical Quantum Gravity} \textbf{6} (1989), 1159--1163. \doi{10.1088/0264-9381/6/8/015}.
\bibitem{WolffStability} M. Wolff, A note on the stability of surfaces along null cones under area-preserving variations, \textit{Lett. Math. Phys.} \textbf{116} (2026), 158. \doi{10.1007/s11005-026-02184-3}.
\end{thebibliography}
\end{document}